\documentclass[10pt, reqno]{amsart}
\usepackage[dvipsnames]{xcolor}

\usepackage{tikz}

\usepackage{graphicx} 
\usetikzlibrary{decorations.markings}

\definecolor{mypink}{HTML}{EA909D}
\definecolor{myblue}{HTML}{1D70B8}

\usepackage{relsize}
\usepackage{tabularx}
\usepackage{cancel}
\usepackage{slashed}
\usepackage{amsfonts}
\usepackage{amssymb}
\usepackage{accents}
\usepackage{amsmath}
\usepackage{amsxtra}
\usepackage{epstopdf}
\usepackage{latexsym}
\usepackage{mathrsfs}
\usepackage{leftidx}
\usepackage{tensor}
\usepackage{enumitem}
\usepackage{setspace}
\usepackage[citebordercolor=green]{hyperref}

\usetikzlibrary{calc, arrows.meta, positioning, shapes.geometric, patterns, patterns.meta}

\definecolor{myyellow}{RGB}{245, 218, 55}
\definecolor{myred}{RGB}{215, 48, 62}

\newtheorem{theorem}{Theorem}[section]

\newtheorem{lemma}[theorem]{Lemma}
\newtheorem{corollary}[theorem]{Corollary}
\newtheorem{proposition}[theorem]{Proposition}

\theoremstyle{remark}
\newtheorem{remark}[theorem]{Remark}

\numberwithin{equation}{section}

\usepackage{fancyhdr}

\def\rp#1{^{\!(#1)}}

\def\dn{{\Delta_0}}

\def\bp{\boldsymbol{\partial}}

\def\Y{\mathcal Y}

\def\bb{{\mathbf{b}}}

\def\Er{\mbox{Er}}

\def\sn{{\slashed{\nabla}}}
\def\Q{\mathcal{Q}}
\def\sQ{\mathscr{Q}}

\def\zb{{\underline{\zeta}}}

\def\bT{{\textbf{T}}}

\def\bd{{\textbf{D}}}
\def\ti{\tilde}

\def\bg{\mathbf{g}}

\def\hk{{\hat{k}}}
\def\I{{\mathcal I}}

\def\beaa{\begin{eqnarray*}}
\def\eeaa{\end{eqnarray*}}

\def\ba{\begin{array}}
\def\ea{\end{array}}

\def\be#1{\begin{equation} \label{#1}}
\def \eeq{\end{equation}}

\newcommand{\nn}{\nonumber}

\def\l{\langle}
\def\r{\rangle}

\def\nn{\nonumber}
\def\S{{\mathcal S}}

\def\ud#1{\underline{#1}}

\def\S2{{\mathbb S}^2}

\def\bB{\mathbf{B}}

\def\E{{\mathcal E}}

\def\W{{\mathcal W}}

\def\Lie{{\mathcal L}}

\def\tr{\mbox{tr}}

\def\D{{\mathcal D}}
\def\H{{\mathcal H}}

\def\N{{\mathcal N}}

\def\F{{\mathcal F}}

\def\R{{\mathcal R}}
\def\c{\cdot}

\def\sig{\sigma}

\def\a{\alpha}
\def\b{\beta}

\def\ep{{\epsilon}}
\def\ve{{{\textbf{$\varepsilon$}}}}
\def\l{\langle}
\def\r{\rangle}
\def\ga{\gamma}
\def\Ga{\Gamma}

\def\p{\partial}

\def\nab{\nabla}

\def\F{{\mathcal{F}}}

\def\C{{\mathcal C}}

\def\Lb{{\underline{L}}}

\def\div{\mbox{\,div\,}}
\def\curl{\mbox{\,curl\,}}

\def\tr{\mbox{tr}}
\def\Tr{\mbox{Tr}}

\def\tir{{\tilde r}}

\def\fE{\mathfrak{E}}

\def\wt{\widetilde}
\def\f14{\frac{1}{4}}
\def\f12{{\frac{1}{2}}}

\def\t1a{t^{-\frac{1}{a}}}

\def\bm{{\bf m}}
\def\sl{\slashed}

\def\sn{{\slashed{\nabla}}}

\def\zb{{\underline{\zeta}}}

\def\bT{{\emph{\bf{T}}}}

\def\bd{{\emph{\bf{D}}}}
\def\ti{\tilde}

\def\hk{{\hat{k}}}
\def\I{{\mathcal I}}

\def\beaa{\begin{eqnarray*}}
\def\eeaa{\end{eqnarray*}}

\def\ba{\begin{array}}
\def\ea{\end{array}}
\def\be#1{\begin{equation} \label{#1}}
\def \eeq{\end{equation}}
\def\nn{\nonumber}

\def\l{\langle}
\def\r{\rangle}

\def\nn{\nonumber}
\def\S{{\mathcal S}}

\def\S2{{\mathbb S}^2}

\def\E{{\mathcal E}}

\def\Lb{\underline{L}}
\def\tr{\mbox{tr}}

\def\D{{\mathcal D}}
\def\H{{\mathcal H}}

\def\F{{\mathcal F}}

\def\R{{\mathcal R}}
\def\c{\cdot}

\def\sig{\sigma}

\def\a{\alpha}
\def\b{\beta}

\def\l{\langle}
\def\r{\rangle}
\def\ga{\gamma}

\def\Ga{\Gamma}
\def\la{\lambda}

\def\p{\partial}

\def\nab{\nabla}

\def\F{{\mathcal{F}}}

\def\Lb{{\underline{L}}}

\def\div{\mbox{\,div\,}}
\def\curl{\mbox{\,curl\,}}

\def\tr{\mbox{tr}}
\def\Tr{\mbox{Tr}}

\def\tir{{\tilde r}}

\def\fE{\mathfrak{E}}

\def\f14{\frac{1}{4}}
\def\f12{{\frac{1}{2}}}

\def\t1a{t^{-\frac{1}{a}}}

\def\bm{{\bf m}}
\def\sl{\slashed}

\newcommand{\bea}{\begin{eqnarray}}
\newcommand{\eea}{\end{eqnarray}}

\def\nn{\nonumber}

\def\sga{\sl{\ga}}

\newcommand{\chih}{\hat{\chi}}
\newcommand{\chib}{\underline{\chi}}

\newcommand{\chibh}{\underline{\hat{\chi}}\,}
\newcommand{\les}{\lesssim}
\newcommand{\ges}{\gtrsim}

\def\bN{{\mathbf{N}}}

\def\S{\mathcal{S}}

\def\vs{\varsigma}

\def\sF{\mathscr{F}}

\def\sP{{\mathscr{P}}}

\def\sQ{{\mathscr{Q}}}

\def\str#1#2{\stackrel{\{#1\}}{#2}}

\def\ud#1{\underline{#1}}

\def\be{{(e)}}

\def\min{{min}}

\begin{document}
\title{Inevitable Shock Formation from Nontrivial Pressure Perturbations in 3-D Full Compressible Euler Equations}

\author{Qian Wang}
\address{Mathematical Institute, University of Oxford}
\email{qian.wang@maths.ox.ac.uk}

  \date{\today}
 
\begin{abstract}
We prove that solutions arising from smooth, sufficiently small, compactly supported perturbations of non-vacuum constant states in 3-D full compressible Euler flow must blow up in finite time, provided that the initial pressure perturbation and its time derivative are not both trivial, without any symmetry assumptions or other restrictions on the initial data. Moreover,  we prove that shock inevitably forms at the boundary of the maximal smooth Cauchy development and we give an upper bound for its formation time.  
\end{abstract}
 \maketitle

\section{Introduction}
The formation of shock from smooth initial data is a fundamental phenomenon in the study of compressible Euler flows.
In the recent work of Klainerman-Wang-Yang-Yu \cite{KWYY},  the authors proved that, in $3$-space-dimension, solutions arising from smooth, sufficiently small, compactly supported perturbations of non-vacuum constant states of the isentropic irrotational compressible Euler equations must blow up in finite time. Shock inevitably forms at the boundary of the maximal smooth Cauchy development. The lifespan of the solution and the shock formation time are asymptotically the same and are determined by an analysis of the radiation field of the initial data. In this paper, we extend this blow-up result to the three-dimensional full compressible Euler system for a general polytropic gas, allowing nontrivial vorticity and non-constant entropy.

In one space dimension, finite-time singularity formation for small, compactly supported data is well known for genuinely nonlinear quasilinear hyperbolic equations, with Burgers' equation providing the prototypical example. For scalar conservation laws, Oleinik \cite{Oleinik} developed the theory of discontinuous solutions and entropy admissibility, while Lax \cite{Lax1} established finite-time blow-up of first derivatives for genuinely nonlinear $2\times 2$ systems. 
   General blow--up results for genuinely nonlinear $n\times n$ systems were
   due to John \cite{FJohn}, who showed that the smooth compactly  supported  data of size proportional to
   $\ve$ lead to a shock-wave singularity in time $O(\ve^{-1})$.  Liu \cite{TPLiu} then extended John's result to systems that may also contain linearly degenerate characteristic fields under a suitable structural condition. Klainerman-Majda \cite{K-Ma} established finite-time singularity formation for a broad class of quasilinear wave equations including the nonlinear vibrating string equation, for which the genuine nonlinearity condition fails. 
   
 For a genuinely nonlinear scalar equation, the phenomenon of singularity formation in one space dimension is particularly easy to detect for compactly supported initial data, since such data necessarily contain a compression region, namely, where characteristics of the same family issuing from the initial data point toward one another.
   In higher dimensions, the situation becomes more complicated due to the increased complexity of the equations and, in particular, the dispersive properties of solutions to quasilinear wave equations, including the irrotational isentropic compressible Euler flow. The almost-global existence result of John-Klainerman \cite{John-K} for quasilinear wave equations gives the lower bound of life span $\sim e^{C/\ve}$ for irrotational isentropic compressible flow.   Foundational blow-up results for nonlinear and quasilinear wave equations are due to John \cite{FJohn1}-\cite{FJohn5} and H\"{o}rmander \cite{Hormander_1},
etc. In particular, \cite{FJohn4} and \cite{Hormander_1} give a lower bound for the lifespan in terms of the radiation field associated with the initial data. 
   
  The full compressible Euler system is more complicated because it contains multiple characteristic families. The acoustic dynamics, which may exhibit dispersive behavior or develop shocks, are coupled with entropy and vorticity, which propagate according to  transport-type equations. Understanding the interaction between these different modes presents a substantial challenge. Under the vastly simplifying assumption of symmetry, blow-up and lifespan results were obtained by Alinhac \cite{Alin_4,Alinhac} for the compressible Euler equations with nontrivial vorticity in two dimensions, and by Yin-Qiu \cite{Yin} for the three-dimensional irrotational isentropic case with spherical symmetry. A major challenge is to establish analogous results in the general multidimensional setting without symmetry assumptions.

In the multidimensional setting without symmetry assumptions, results of singularity formation have required a compression-type assumption or some other structural assumption on the initial data. We refer to Sideris \cite{Sideris} for a blow-up result for the three-dimensional compressible Euler equations, and to Alinhac \cite{Alin1,Alin2} for two-dimensional results for quasilinear wave equations, including irrotational isentropic compressible Euler equations, under a nondegeneracy assumption on the initial radiation fields.

A finite-time breakdown theorem does not automatically imply shock formation. The latter, associated with the eventual intersection of neighboring characteristic hypersurfaces, requires a detailed geometric analysis of their evolution. 
In recent years, significant progress has been made in the geometric analysis of quasilinear wave equations, building in particular on the geometric framework developed by Christodoulou and Klainerman in the proof of the global stability of Minkowski space \cite{CK}. In the seminal work \cite{shock_demetrios}, Christodoulou proved that, under a sufficient condition on small, smooth initial data, solutions of the three-dimensional relativistic Euler flow form shocks in finite time. The initial perturbations were constructed in an annular region surrounded by a non-vacuum constant state. A corresponding result for the irrotational isentropic compressible Euler equations was proved by Christodoulou and Miao \cite{Miao_thesis}.

These finite-time shock formation results have been extended to various settings, including shock formation for the geometric wave equation in 3-D by Speck \cite{Spck_shock_1}; shock formation along incoming acoustical cones with short-pulse-type data for certain quasilinear wave equations satisfying the classical null condition by Miao and Yu \cite{Pin-Shuang}; and shock formation for the compressible Euler equations in two and three dimensions by Luk and Speck, including the non-irrotational case in \cite{Spck-luk_2} and the non-isentropic case in \cite{Spck-luk_3}.  Buckmaster, Shkoller, and Vicol constructed shock-forming solutions for compressible Euler flows through perturbations of Burgers-type shock profiles, first in 2-D \cite{Buck_2} and subsequently in 3-D \cite{Buck_3,Buck_4}, with vorticity analysis and nontrivial entropy. 
 
All these works are on providing sufficient conditions on the initial data to form singularity, and the conditions to form shock are related, in some sense, to compression in the Cauchy data.

In contrast to the works described above, in \cite{KWYY} the authors proved finite-time blow-up for the three-dimensional irrotational isentropic compressible Euler equations and confirmed that shock inevitably forms at the boundary of the maximal smooth Cauchy development, without imposing any restriction on nontrivial, smooth, compactly supported data apart from smallness. It was conjectured in \cite{KWYY} that an analogous result holds for more general quasilinear wave equations and, in some form, for equations arising in continuum mechanics, including the full compressible Euler system.

      In this paper,  for the three-dimensional full compressible Euler system, we prove finite-time blow-up of the solution arising from initial data of sufficiently small, smooth, compactly supported perturbations of non-vacuum constant states, if the initial pressure perturbation and its time derivative are not both trivial. We also confirm that shock forms at the boundary of the maximal smooth Cauchy development and obtain an upper bound for the shock formation time in terms of the initial radiation field.

\subsection{Preliminaries}
 We consider the compressible Euler equations of $3$-space dimension for a calorically perfect gas, that is, the pressure $p$ is a function of the density
$\rho:\mathbb R^{1+3}\rightarrow (0,\infty)$
and the specific entropy
$s:\mathbb R^{1+3}\rightarrow\mathbb R$,
\begin{equation}\label{10.12.1.19}
p=p(\rho, s).
\end{equation}
 We fix outside of the Euclidean sphere $\{|x|=1\}$ at $t=0$ a constant  background  density $\bar\rho>0$. Define the normalized density
\begin{equation}\label{10.12.2.19}
\varrho=\ln (\rho/\bar \rho)
\end{equation}
 and the sound speed
 \begin{equation*}
  c=\sqrt{\p_\rho p}.
 \end{equation*}
 For convenience, we assume the pressure function
\begin{equation}\label{7.16.1.26}
p(\rho,s)=A\rho^\ga e^s,
\end{equation}
where the constant $A>0$, and $\ga> 1$. 

Let $v$ be the velocity of the compressible fluid, $v:{\mathbb R}^{3+1}\rightarrow {\mathbb R}^3$. At $t=0$, let $\{|x|\le 1\}$ be surrounded by the constant states $(\bar\rho, \bar v, \bar s)$. Using the Galilean transform of coordinates $x^a\rightarrow x^a-{\bar v}^a t$, $v\rightarrow v-\bar v$, and absorbing $e^{\bar s}$ into the constant $A$, 
 we may assume without loss of generality that
\begin{equation}\label{cst}
\varrho=0=s,\quad c=\bar c=(A\ga)^\f12 (\bar\rho)^{\frac{\ga-1}{2}}>0,  \quad  v=0, \mbox{ for }|x|\ge 1, t=0.
\end{equation}

We define the acoustic metric $\bg$ as
\begin{equation}\label{metric}
\bg:=-c^2 dt\otimes dt+\sum_{a=1}^3(d x^a-v^adt)\otimes (dx^a-v^a dt)
\end{equation}
where, by rescaling, we can assume without loss of generality that the constant sound speed $\bar c=1$. 

 The inverse metric $\bg^{-1}$ can be written as
\begin{equation*}
\bg^{-1}=-\bT\otimes \bT+\Sigma_{a=1}^3 \p_a \otimes \p_a,
\end{equation*}
where $\bT$ is the future directed, time-like unit normal of $\Sigma_t$, i.e. the level set of $t$. And the components of  $\bg^{-1}$ will be denoted by
$\bg^{\a\b}$. \begin{footnote}{We adopt Einstein summation convention in this article. The range of  the indices of Greek letters such as
$\a,\b,\mu,\nu$ is $0,\cdots, 3$, and the range of the Latin letters $i,j,k,l,m,n,a,b$ is $1,2,3$, unless specified differently. We set $x^0=t$ and $\p_0 =\p_t$.}\end{footnote}
 Relative to the Cartesian coordinates, $\bT$ is written as
\begin{equation*}
\bB=c\bT=\p_t+v^a \p_a
\end{equation*}
where $\bB$ is the material derivative.

We write the compressible Euler equations 
\begin{equation}\label{4.23.1.19}
\left\{
\begin{array}{lll}
\bB\varrho=-\div v\\
\bB v^i=-(c^2\delta^{ia} \p_a \varrho+\frac{c^2}{\ga}\p_i s)\\
\bB s=0 
\end{array}
\right.
\end{equation}
with initial data 
\begin{equation}\label{ini}
    \varrho(0,x)=\ve \varrho^\circ(x),\, v(0,x)=\ve v^\circ(x), \, s(0,x)=\ve s^\circ(x). 
\end{equation}
 Let $\tensor{\ud\ep}{_i^j^k}$, $i,j,k=1,2,3$, be the standard volume form on ${\mathbb R}^3$. We define the vorticity to be
$
\varpi_i=\tensor{\ud\ep}{_i^j_k}\p_j v^k.
$  \begin{footnote}{ Here the indices of the tensor fields and differentiation are lifted and lowered by the Euclidean metric.}\end{footnote} 
 By direct calculation, we derive 
\begin{equation}\label{7.15.1.26}
\bB \varpi^i=\varpi^j \p_j v^i-\varpi^i \div v+\frac{c^2}{\ga} \ud \ep^{ijk} \p_j \varrho \p_k s;
\end{equation}
and
\begin{align}
\Box_\bg v&=-\curl \varpi+\nab\log c\c \nab v+c^{-2}\nab v \c \bB v-c^{-2}\div v \bB v-c^{-2}\bB \log c \bB v\label{7.15.3.26}\\
\Box_\bg \varrho&=-c^{-2}\p_a v^b \p_b v^a-c^{-2}\nab\c(\frac{c^2}{\ga}\nab s)+c^{-2}(\bB \varrho)^2+c^{-3}\bB c \bB \varrho-c^{-1}\nab c\c \nab \varrho\label{9.25.1.26}\\
\Box_\bg \hat p&=-\rho \p_a v^b \p_b v^a-c^{-2} \bB \log c \bB \hat p+\p^i \log(\rho c)\p_i \hat p,\label{7.15.2.26}
\end{align}
where $\Box_\bg$ is the Laplace-Beltrami operator of the Lorentzian metric $\bg$, and $\hat p=p-\bar p$ with $\bar p$ the constant state of pressure. (See Section \ref{9.13.7.26} for the derivation.) The proof of Theorem \ref{main_gen} relies crucially on using the equation (\ref{7.15.2.26}).

We usually denote the flow variable $\Phi=(\varrho, v, s)$. In the isentropic region where $s\equiv 0$, we may write $\Phi=(\varrho, v)$ as a short-hand version of $(\varrho, v, 0)$. 

In the isentropic irrotational case, $s, \varpi\equiv 0$. The compressible Euler equations (\ref{4.23.1.19}) can be reduced to
\begin{align}
& \Box_\bg v^i= \sQ^i, \label{4.10.1.19}\\
& \Box_\bg \varrho= \sQ^0,\label{4.10.2.19}
\end{align}
where, with $\wp=\f12(1+\ga)$, the quadratic terms are \begin{footnote}{See the derivation in \cite{KWYY}.}\end{footnote}
\begin{align*}
&\sQ^i:=(\wp-2)\bg^{\a\b}\p_\a\varrho\p_\b v^i, \\
&\sQ^0:=-\wp\bg^{\a\b}\p_\a \varrho \p_\b \varrho-c^{-2}\bg^{\a\b}\p_\a v^i \p_\b v^i.
\end{align*}

We define an acoustical function $\tau$ to be the solution of the Eikonal equation
\begin{equation}\label{optical}
\bg^{\a\b}\p_\a \tau \p_\b \tau=0
\end{equation}
and set 
\begin{equation}\label{9.14.1.26}
\tau= r-t_0,   \mbox{ at } t=t_0=5.
\end{equation}
Let $T_\ve$ be the lifespan of the smooth solution, and define  $$D=\{ r\le r_M=t+1, 0\le t< T_\ve\}.$$

We define the exterior life-span as 
 $$T^e_\ve:=\sup\{t: \mbox{the exterior solution with } \tau\in [-1, 1] \mbox{ is smooth in } [t_0, t)\}.$$
 We fix the convention that 
 \begin{align}\label{9.27.1.26}
 \begin{split}
 D_0&=\{r\le r_M=t+1, 0\le t<t_0\}, \quad \Sigma_t=D\cap\{t'=t\}\\
  D^+&=\{-1\le \tau\le 1,\,  t_0\le t<T^e_\ve\},\quad \Sigma_t^m=D^+\cap\{t'=t\},
  \end{split}
 \end{align}
 where we refer to $D^+$ as the exterior wave zone. 

We fix the convention that $\l t\r=t+1$. Throughout this paper, a universal constant may depend only on $(\varrho^\circ, v^\circ, s^\circ)$ in (\ref{ini}), their derivatives, $\ga$, and the constant density $\bar \rho>0$. The notation $A_1\les B_1$ means $A_1\le C B_1$ with $C>0$ a universal constant; $A_1\ges B_1$ is understood in the similar way; and $A_1\approx B_1$ means both inequalities hold.  We write $A_1=O(B_1)$ means $|A_1|\les |B_1|$, and  $A_1=o(B_1)$ if $|A_1/B_1|\rightarrow 0$ as $B_1\rightarrow 0$. 
\subsection{Main theorem}
Geometrically, shock formation is characterised by the vanishing of the inverse foliation density of characteristic hypersurfaces (see $\kappa$ defined in (\ref{bb1})). In the context of compressible Euler flow, this means the flow variables remain bounded and continuous, while their first derivatives become unbounded.
In this paper, we prove the following main theorem.
\begin{theorem}[Main Theorem]\label{main_gen}
Consider  the full compressible Euler system (\ref{4.23.1.19}) of the ideal gas (\ref{7.16.1.26}) with initial data (\ref{ini}). Let
$(f,g)$ be scalar functions such that
\begin{equation}\label{7.16.2.26}
\hat p(0):=(p-\bar p)(0)=\ve f, \quad \p_t(p-\bar p)(0)=\ve g,
\end{equation}
where $\bar p$ is the constant state of pressure.
Assume that the initial data are smooth and compactly
supported within $\{|x|\le 1\}$, and that $(f,g)$ is
nontrivial\footnote{$f$ is a smooth function of $\ga\varrho^\circ+s^\circ$ and $g$ is a smooth function of the constant $\ga$, $(v^\circ, \varrho^\circ, s^\circ)$ and their first derivatives. $(f,g)=(0,0)$ is equivalent to $\ga\varrho^\circ+s^\circ\equiv 0$ and $\div v^\circ\equiv 0$. We give the derivation in Proposition \ref{12.28.1.26} in Section \ref{Apd}.}. Then there exists $\ve_0>0$, depending on
$(\varrho^\circ,v^\circ,s^\circ)$, their derivatives
and the constant state $\bar\rho>0$, such that for all
$0<\ve\le\ve_0$,
  (\ref{4.23.1.19}) has a unique smooth solution for $0<t<T_\ve<\infty$.  The boundary of the maximal smooth Cauchy development
of the solution contains a shock at $t=T_\ve^e$, where
$T_\ve^e\ge T_\ve$. Along an outgoing null geodesic
$\Upsilon$ approaching the shock, we have
\begin{equation}
    \limsup_{t\to {T_\ve^e}_-}
    |\p\Phi(\Upsilon(t))|=\infty,
\end{equation}
where $\Phi=(\varrho, v)$.
 
 Moreover, $T^e_\ve$ verifies 
\begin{equation}\label{9.7.1.26}
 \limsup_{\ve\rightarrow 0}  \ve \log T^e_\ve\le -(\wp \bar p^{-1} \ga^{-1}\p_q F_0(\omega_*, q_*))^{-1},
 \end{equation}
 where $\wp=\frac{\ga+1}{2}$ and $\ve F_0$ is the
Friedlander radiation field of the associated linear
wave equation for $\hat p$, with initial data
$(\ve f,\ve g)$,
\begin{equation}\label{5.5.2.26}
 F_0(\omega,q)=\frac1{4\pi}\Big(\mathcal Rg(\omega,q)-\partial_q \mathcal Rf(\omega,q)\Big),
 \end{equation}
with $\mathcal R$  the Radon transform
$\mathcal Rh(\omega,q)=\int_{y\cdot\omega=q} h(y)\,dS_y$,
 $\omega\in {\mathbb S}^2$ and $q=r-t$. $(\omega_*, q_*)$ in (\ref{9.7.1.26}) is a point that minimizes $\p_q F_0(\omega,q)$, with the minimal value strictly negative for nontrivial $(f, g)$.
\end{theorem}
\begin{remark}
In the isentropic irrotational case, the nontriviality condition on $(f,g)$ is equivalent to the nontriviality  condition on the velocity-potential Cauchy data in \cite{KWYY}, since both are equivalent to the nontriviality of the underlying fluid initial data $(\varrho^\circ, v^\circ)$. In particular, the upper bound (\ref{9.7.1.26}) agrees with the asymptotic lifespan obtained in \cite{KWYY}. The correspondence between the two formulations is given by Bernoulli's law. 
\end{remark}
\begin{remark}
The result is achieved in part by exploiting the special structure of the geometric wave equation (\ref{7.15.2.26}) for the pressure perturbation, which allows its linear approximation to have sufficient precision.
\end{remark}

\subsection{Strategy of the proof}\label{10.3.5.26}
The proof exploits the uncoupling phenomenon and combines the blow-up mechanism given in  \cite{KWYY} for the $3$-D irrotational isentropic compressible Euler equation, as well as the exterior weighted energy scheme in \cite{Exterior} for the general class of quasilinear wave equations. \begin{footnote}{One can refer to \cite{Sideris2} for a direct first-order isentropic compressible Euler formulation of the vector-field method. The method is adapted from the commuting vector field approach originally developed in \cite{K1} for nonlinear wave equations. In \cite{Sideris2}, Lorentz boost was modified because of the presence of vorticity in the commutator. }\end{footnote}

Recall that the key ingredient of \cite{KWYY} is to show the formation of compression in a moderately long time $t_1\sim 1/\ve$. In \cite{KWYY}, the authors constructed a physical radiation field $\ti z$ (see (\ref{eq:phys.radfield})),  which is close to $\Lb(r\varrho)$, with the normalized density $\varrho$ satisfying the quasilinear wave equation (\ref{4.10.2.19}), and $\Lb=\p_t-\p_r$. Starting from a thin annulus at $t_0=5$, the authors of \cite{KWYY} apply the result of \cite[Theorem 17.1]{Miao_thesis} to obtain the necessary geometric estimates in the exterior wave zone $D^+$, defined in (\ref{9.27.1.26}). They then derive from (\ref{4.10.2.19}) a Riccati equation for $\ti z$  with proper error control in $D^+$. They proved that $\ti z$ verifies a compression condition at $t=t_1$.
Then  starting at $t=t_1$, the solution $\ti z$ of the Riccati equation  must blow up within finite time.
By the result of  \cite[Theorem 17.1]{Miao_thesis}, this implies shock formation in the exterior wave zone and the authors proved that the first derivatives of the solution $\Phi=(\varrho, v)$ blow up when approaching the shock, and also provided the time of the shock formation by the radiation field analysis of the initial data.     

To extend the result of \cite{KWYY} for the irrotational isentropic case to (\ref{4.23.1.19}), the full compressible Euler system  in $3$-D allowing nontrivial vorticity and non-constant entropy, we need to handle the transport-type components of the system, including entropy and vorticity. We draw an analogy with the work of Liu \cite{TPLiu}, which extended that of John \cite{FJohn}. Liu exploited an uncoupling phenomenon in the system: different wave families gradually separate due to their distinct characteristic speeds. Once these families are effectively spatially separated, the evolution of each genuinely nonlinear characteristic family can be analyzed essentially independently. This reduces the dynamics along each genuinely nonlinear characteristic family to an approximate scalar Riccati mechanism.

In contrast to the $1$-D setting, it is less clear what should be regarded as the genuinely nonlinear wave component for the $3$-D full compressible Euler system, since, for instance, the derivatives of the velocity also contain vorticity components, which evolve according to transport-type equations. Nevertheless, an analogous uncoupling phenomenon, by which we mean the spatial separation of initially overlapping characteristic families, is crucial to the proof of Theorem \ref{main_gen}.  

We can show that both the entropy $s$ and the vorticity  $\varpi$ vanish outside of a central bulk region (see Figure \ref{figI}). More importantly,  we observe that the terms on the right-hand side of  the equation (\ref{7.15.2.26}) of $\hat p$ are fully quadratic in terms of $\p\Phi$, in contrast with the wave equations (\ref{7.15.3.26}) and (\ref{9.25.1.26}) for $v$ and $\varrho$, both of which contain a linear higher order term such as  $\curl \varpi$ or $\Delta s$. This makes $\hat p$ a particularly suitable wave variable for the proof of Theorem \ref{main_gen}, which will become clear in the outline of the proof given below.

Now we briefly sketch the idea of proof (see Figure \ref{figI} for illustration). We first prove $s, \varpi\equiv 0$ at $t=t_0=5$, with $q\ge-1.5$. We then set up the standard radial foliation on the annulus $q\in[-1,1]$ at $t=t_0$, as in (\ref{9.14.1.26}). This allows  us to apply \cite[Theorem 17.1]{Miao_thesis} with irrotational isentropic small data. 

We may still rely on the Riccati equation for the physical radiation field $\ti z$ to justify the finite time blowup of the solution, provided that the compression is confirmed to form somewhere in the exterior wave zone $D^+$. 
To achieve this goal, we observe that in $D^+$, since the flow is isentropic therein, $\Lb(r\varrho)$ can be represented in terms of $(\ga\bar p)^{-1}\Lb (r\hat p)$, where $\Lb=\p_t-\p_r$.  At a moderately long time $t_1\sim 1/\ve$, with $\hat p_a$ the linear approximation (defined in (\ref{12.30.2.25})) of $\hat p$, we 
 justify that $\Lb( r(\hat p-\hat p_a))$ is a negligible error, of $O\big(\ve^2\log(1/\ve)\big)$ at $D^+\cap \{t=t_1\}$, and deduce
 \begin{equation}\label{9.27.2.26}
     \Lb(r\hat p)=\Lb(r\hat p_a)+\Lb\left(r(\hat p-\hat p_a)\right)=\Lb(r\hat p_a)+O\big(\ve^2\log(1/\ve)\big).
 \end{equation}
  Then the compression property at $t=t_1$ is determined by the behavior of $\Lb(r\hat p_a)$, which is well predicted by the radiation field associated with the initial data (\ref{7.16.2.26}) for the equation (\ref{7.15.2.26}). 

\begin{figure}[htbp]
    \centering

\scalebox{0.78}{
\begin{tikzpicture}[
    xscale=1.0,
    yscale=1.0,
    dot mark/.style={
        postaction={
            decorate,
            decoration={
                markings,
                mark=at position #1 with {
                    \fill[myblue] (0,0) circle (1.8pt);
                    \coordinate (T1point) at (0,0);
                }
            }
        }
    }
]


\def\H{4}          
\def\E{0.22}       

\def\RinB{0.60}    
\def\RoutB{0.90}   
\def\RYB{1.60}     

\def\RinT{4.60}
\def\RoutT{4.90}
\def\RYT{5.60}

\def\Rbase{0.60}

\def\Yzero{0}

\path[
    decorate,
    decoration={
        markings,
        mark=at position 0.52 with {
            \coordinate (T1point) at (0,0);
        }
    }
]
    (-1.25,\Yzero)
    .. controls (-1.75,1.0)
                and (-3.75,2.8)
    .. (-5.25,\H);


\draw[thick, dash dot, -latex]
    (0,-1.35) -- (0,\H+1.0)
    node[above] {$t$};


\fill[
    cyan!25!white,
    fill opacity=0.85
]
    (0,-1)
        ellipse ({\Rbase} and {\Rbase*\E});

\fill[
    cyan!20!white,
    fill opacity=0.75
]
    (-\Rbase,-1)
    arc (180:360:{\Rbase} and {\Rbase*\E})
    to[out=92,in=-88] (0.57,0.80)
    to[out=92,in=-88] (0.63,2.50)
    to[out=92,in=-88] (\RinB,\H)
    arc (0:180:{\RinB} and {\RinB*\E})
    to[out=-88,in=92] (-0.63,2.50)
    to[out=-88,in=92] (-0.57,0.80)
    to[out=-88,in=92] (-\Rbase,-1)
    -- cycle;


\draw[thick,dashed]
    (\Rbase,-1)
    arc (0:180:{\Rbase} and {\Rbase*\E});


\draw[thick] (-\Rbase,-1) -- (-\RYB,\Yzero);
\draw[thick] ( \Rbase,-1) -- ( \RYB,\Yzero);

\draw[thick]
    (-\Rbase,-1)
    arc (180:360:{\Rbase} and {\Rbase*\E});

\node at (0.35,-0.60) {$D_0$};

\node[below right] at (0.05,-1.05)
    {\footnotesize $R=1$};


\begin{scope}
\clip (-7,-2) rectangle (7,0 |- T1point);
\fill[
    pink!30!white,
    fill opacity=0.35,
    even odd rule
]
    (-\RYB,\Yzero)
    arc (180:0:{\RYB} and {\RYB*\E})
    -- (\RYT,\H)
    arc (0:180:{\RYT} and {\RYT*\E})
    -- cycle
    (-\RoutB,\Yzero)
    arc (180:0:{\RoutB} and {\RoutB*\E})
    to[out=55,in=-135] (\RoutT,\H)
    arc (0:180:{\RoutT} and {\RoutT*\E})
    to[out=-45,in=125] (-\RoutB,\Yzero);
\end{scope}

\fill[
    pattern={Lines[angle=45,distance=3.5pt]},
    pattern color=black!40,
    even odd rule
]
    (-\RYB,\Yzero)
    arc (180:0:{\RYB} and {\RYB*\E})
    -- (\RYT,\H)
    arc (0:180:{\RYT} and {\RYT*\E})
    -- cycle
    (-\RoutB,\Yzero)
    arc (180:0:{\RoutB} and {\RoutB*\E})
    to[out=55,in=-135] (\RoutT,\H)
    arc (0:180:{\RoutT} and {\RoutT*\E})
    to[out=-45,in=125] (-\RoutB,\Yzero);


\begin{scope}
\clip (-7,-2) rectangle (7,0 |- T1point);
\fill[
    pink!45!white,
    fill opacity=0.75
]
    (\RinB,\Yzero)
    to[out=55,in=-135]
    (\RinT,\H)
    --
    (\RYT,\H)
    --
    (\RYB,\Yzero)
    -- cycle;

\fill[
    pink!45!white,
    fill opacity=0.75
]
    (-\RinB,\Yzero)
    to[out=125,in=-45]
    (-\RinT,\H)
    --
    (-\RYT,\H)
    --
    (-\RYB,\Yzero)
    -- cycle;
\end{scope}


\begin{scope}
\clip (-7,-2) rectangle (7,0 |- T1point);
\fill[
    pink!25!white,
    fill opacity=0.45,
    even odd rule
]
    (-\RYB,\Yzero)
    arc (180:360:{\RYB} and {\RYB*\E})
    -- (\RYT,\H)
    arc (360:180:{\RYT} and {\RYT*\E})
    -- cycle
    (-\RoutB,\Yzero)
    arc (180:360:{\RoutB} and {\RoutB*\E})
    to[out=55,in=-135] coordinate[pos=0.45] (u0right) (\RoutT,\H)
    arc (360:180:{\RoutT} and {\RoutT*\E})
    to[out=-45,in=125] coordinate[pos=0.55] (u0left) (-\RoutB,\Yzero);
\end{scope}

\fill[
    pattern={Lines[angle=45,distance=3.5pt]},
    pattern color=black!50,
    even odd rule
]
    (-\RYB,\Yzero)
    arc (180:360:{\RYB} and {\RYB*\E})
    -- (\RYT,\H)
    arc (360:180:{\RYT} and {\RYT*\E})
    -- cycle
    (-\RoutB,\Yzero)
    arc (180:360:{\RoutB} and {\RoutB*\E})
    to[out=55,in=-135] (\RoutT,\H)
    arc (360:180:{\RoutT} and {\RoutT*\E})
    to[out=-45,in=125] (-\RoutB,\Yzero);


\draw[thick]
    (-\RYB,\Yzero) -- (-\RYT,\H);

\draw[thick]
    (\RYB,\Yzero) -- (\RYT,\H);


\draw[thick]
    (-\RoutB,\Yzero)
    to[out=125,in=-45]
    (-\RoutT,\H);

\draw[thick]
    (\RoutB,\Yzero)
    to[out=55,in=-135]
    node[pos=0.35, sloped, below, inner sep=1pt, font=\scriptsize] {$\tau=-1$}
    (\RoutT,\H);


\draw[thick]
    (-\RinB,\Yzero)
    to[out=125,in=-45]
    (-\RinT,\H);

\draw[thick]
    (\RinB,\Yzero)
    to[out=55,in=-135]
    (\RinT,\H);


\draw[thick] (-\Rbase,-1)
    to[out=92,in=-88] (-0.57,0.80)
    to[out=92,in=-88] (-0.63,2.50)
    to[out=92,in=-88] (-\RinB,\H);

\draw[thick] (\Rbase,-1)
    to[out=92,in=-88] (0.57,0.80)
    to[out=92,in=-88] (0.63,2.50)
    to[out=92,in=-88] (\RinB,\H);


\fill[
    pink!50!white,
    fill opacity=0.75,
    even odd rule
]
    (0,\Yzero)
        ellipse ({\RYB} and {\RYB*\E})
    (0,\Yzero)
        ellipse ({\RinB} and {\RinB*\E});

\fill[
    pattern={Lines[angle=45,distance=3.5pt]},
    pattern color=black!50,
    even odd rule
]
    (0,\Yzero)
        ellipse ({\RYB} and {\RYB*\E})
    (0,\Yzero)
        ellipse ({\RoutB} and {\RoutB*\E});

\fill[
    cyan!25!white,
    fill opacity=0.85
]
    (0,\Yzero)
        ellipse ({\RinB} and {\RinB*\E});

\draw[thick]
    (0,\Yzero)
        ellipse ({\RYB} and {\RYB*\E});

\draw[thick]
    (0,\Yzero)
        ellipse ({\RoutB} and {\RoutB*\E});

\draw[thick]
    (0,\Yzero)
        ellipse ({\RinB} and {\RinB*\E});


\draw[myred,line width=1.5pt]
    (-\RYB,\Yzero)
    arc (180:360:{\RYB} and {\RYB*\E});

\draw[myred,line width=1.2pt,dashed]
    (\RYB,\Yzero)
    arc (0:180:{\RYB} and {\RYB*\E});

\node[right,black] at
    ({\RYB+0.15},\Yzero)
    {$t=t_0$};


\fill[
    pattern={Lines[angle=45,distance=3.5pt]},
    pattern color=black!40,
    even odd rule
]
    (0,\H)
        ellipse ({\RYT} and {\RYT*\E})
    (0,\H)
        ellipse ({\RoutT} and {\RoutT*\E});

\fill[
    white,
    even odd rule
]
    (0,\H)
        ellipse ({\RinT} and {\RinT*\E})
    (0,\H)
        ellipse ({\RinB} and {\RinB*\E});

\fill[
    cyan!25!white,
    fill opacity=0.85
]
    (0,\H)
        ellipse ({\RinB} and {\RinB*\E});

\draw[thick,dashed,gray]
    (0,\H)
    ellipse ({\RYT} and {\RYT*\E});

\draw[thick,dashed]
    (0,\H)
    ellipse ({\RoutT} and {\RoutT*\E});

\draw[thick]
    (0,\H)
    ellipse ({\RinT} and {\RinT*\E});

\draw[thick]
    (0,\H)
    ellipse ({\RinB} and {\RinB*\E});


\node[right=3pt] at (u0left)
    {$u=u_0$};

\node[left=3pt] at (u0right)
    {$u=u_0$};


\draw[
    myblue,
    thick,
    dot mark=0.52
]
    (-1.25,\Yzero)
    .. controls (-1.75,1.0)
                and (-3.75,2.8)
    .. (-5.25,\H);

\fill[myblue]
    (-1.25,\Yzero)
    circle (1.8pt);

\node[
    left=5pt,
    myblue
] at (T1point)
    {$t=t_1$};

\node[left] at (-4.15,1.45)
    {$\gamma_*(t)$};

\draw[->,thin]
    (-3.85,1.45)
    -- (-2.55,1.50);


\node[right] at (6.05,3.20)
    {Blue bulk region: $(t, X(t, B_1))$};

\node[right] at (6.05,2.65)
    {Shaded region: $D^+$};

\node[right] at (6.05,2.10)
    {pink region: $\mathcal I\cap \{r\le t+1\}$};

\node[
    right,
    align=left
] at (6.05,1.15)
    {$\{u=u_0\}$ -- close to\\
     null, spacelike};


\draw[
    <-,
    >=stealth,
    thin
]
    (-1.25,-0.22)
    -- (-3.20,-0.75)
    node[
        left,
        align=right,
        font=\footnotesize
    ]
    {Shaded annuli $-\Sigma_{t_0}^{m}$};

\draw[
    <-,
    >=stealth,
    thin
]
    (-0.78,-0.10)
    -- (-3.20,-1.20)
    node[
        left,
        align=right,
        font=\footnotesize
    ]
    {pink annuli $-\Sigma_{t_0}^{u_0}$};

\end{tikzpicture}
}

\caption{Set-up}
\label{figI}

\end{figure}

To be more precise, we give the steps of the proof below. 

{\it Step 1: Preliminary energy estimates for (\ref{4.23.1.19}).} We first extend the solution beyond a moderately long time $t_1\sim 1/\ve$ by establishing preliminary energy estimates in  Proposition \ref{8.20.1.26}. For this purpose we construct energy $E_n(t)$ in (\ref{9.25.2.26}), which allows us to  take advantage of an important cancellation due to (\ref{4.23.1.19}) by virtue of divergence theorem. As a result, we obtain Proposition \ref{8.20.1.26}, which implies $v$ is sufficiently small in $D\cap \{t\le t_1\}$.  This property is crucial to prove the uncoupling property in an exterior region $\I$ that will be specified in Step 2. 

The other important consequence of the preliminary energy control in Proposition \ref{8.20.1.26} is the important local energy control (\ref{7.17.3.26}) of $\hat p-\hat p_a$ in the region $D_0$ (defined in (\ref{9.27.1.26})), which, thanks to the equation (\ref{7.15.2.26}), verifies the stronger smallness property, i.e. of $O(\ve^2)$.

However, Proposition \ref{8.20.1.26} does not directly provide us with the desired decay property of $\hat p-{\hat p}_a$ up to $t=t_1$ in the region $D^+$. This  will be achieved by bounding weighted energies in Step 2. 

{\it  Step 2: Weighted energy control in the exterior region $\I$.} We first construct an exterior region $\I$, which will be shown to contain $D^+\cap \{t_0\le t\le t_1\}$. For this purpose, we define 
$$
u=r_*-t  
$$
where, as given in (\ref{5.2.3.18}), with $M_0>0$ some small constant,
$$
r_*=r_*(M_0,r):=r-2M_0 \ln \frac{r+M_0}{1+M_0}. 
$$
Denote by $\H_u$ the level sets of $u$, which is a family of almost-null, spacelike hypersurfaces in terms of the Minkowski metric.

We fix $M_0=\ti C \ve$, with the constant $\ti C>0$ to be specified (a universal constant given in the proof of Theorem \ref{6.30.5.18} in Section \ref{9.16.3.26}). 
With $r_0=3.5$ and $t_0=5$, let $u_0:=u(M_0, t_0, r_0)$, $u_M(t):=u(M_0, t, r_M)$  where $r_M(t)=t+1$, and let $u_M=u_M(t_0)$. We then define 
\begin{equation}\label{9.27.4.26}
    \I=\{(t,x), u_0\le u\le u_M, t_0\le t\le t_1\}.
\end{equation}

We confirm the uncoupling property in Lemma \ref{7.17.2.26} that  $$s, \varpi\equiv 0, \mbox{ in }\I$$
by using the smallness of $v$ proved in  Proposition \ref{8.20.1.26}.

For the purpose of deriving the energy estimates, we write the irrotational, isentropic compressible Euler system in the following schematic quasilinear wave form for $\Phi=(\varrho, v)$:   
\begin{equation}\label{9.28.1.26}
\left\{\begin{array}{lll}
\bg^{\a\b}(\Phi) \p_\a \p_\b \Phi=\aleph^{\a\b}(\Phi) \p_\a \Phi \p_\b \Phi\\
\Phi|_{t_0}=\Phi_0, \quad \p_t \Phi|_{t_0}=\Phi_1
\end{array}\right.
\end{equation}
where $t_0=5,$ $\bg(y)$ is a Lorentzian metric that depends smoothly on $y$,  $\aleph(y)$ is a smooth map of $y\in {\mathbb R}^4$. We have $\bg^{\a\b}(0)=\bm^{\a\b}$,
where $\bm$ denotes the Minkowski metric. 
Here $(\Phi_0,\Phi_1)$ are the Cauchy data induced by the initial data of the Euler system on $\Sigma_{t_0}$. In particular, by finite speed of propagation, \(\Phi_0\) and \(\Phi_1\) vanish for \(r\ge t_0+1\).

For the above equation system, we establish the exterior energy bounds in Theorem \ref{6.30.5.18} following the approach developed in \cite{Exterior}. The proof of this theorem is the main building block of the paper. We will sketch the idea of the proof in Section \ref{Exterior_1}.

As a consequence, we control the decay of derivatives of $\fE=\hat p-\hat p_a$ and  the energy of $\fE$ up to the third order, as stated in Proposition \ref{9.5.7.26} in $\I$.   

{\it Step 3: Shock formation in $D^+$.} Due to Lemma \ref{7.17.2.26}, we apply \cite[Theorem 17.1]{Miao_thesis} to obtain in Proposition \ref{decay_ricci_coef}  important geometric estimates and properties in $D^+$. This allows us to conclude in Lemma \ref{9.5.8.26} that 
\begin{equation}\label{9.29.1.26}
D^+\cap \{t_0\le t\le t_1\}\subset \I. 
\end{equation}
Then both  Theorem \ref{6.30.5.18}  and Proposition \ref{9.5.7.26} hold in the region $D^+\cap \{t_0\le t \le t_1\}$. Hence the proof of  Proposition \ref{7.16.3.26} is completed, which confirms (\ref{9.27.2.26}) holds. 

  Using the approximation property by initial radiation field for the linear solution $\hat p_a$ of (\ref{7.15.2.26}) in Lemma \ref{apx_prop}, and using (\ref{9.27.2.26}) and Lemma \ref{4.17.1.26},  we prove in Proposition \ref{9.6.2.26} that 
\begin{equation}\label{9.27.3.26}
    \p_q(r\hat p)(\Upsilon_*(t_1)) =\ve \p_q F_0(\omega_*, q_*)+\mbox{ error}
\end{equation}
where $(\omega_*, q_*)$ at $\Sigma_{t_0}^m:=D^+\cap \Sigma_{t_0}$ is the point that minimizes $\p_q F_0(\omega, q)$ with $F_0(\omega, q)$ given in (\ref{5.5.2.26}) for $(f, g)$ in (\ref{7.16.2.26}), and the outgoing null geodesic 
\begin{equation}\label{10.13.1.26}
\Upsilon_*(t) 
\mbox{ starts from }(\omega_*, q_*)\mbox{ at } \Sigma_{t_0}^m.
\end{equation}

Meanwhile, in Lemma \ref{9.6.1.26}, we represent $\p_q(r\varrho)$ in terms of $(\ga\bar p)^{-1}\p_q(r\hat p)$ with proper control on the error.
Using Proposition \ref{9.6.2.26} and Lemma \ref{9.6.1.26}, we conclude the result in  Corollary \ref{9.6.5.26} that
    \begin{equation*}
        \p_q(r\varrho)\big(\Upsilon_*(t_1)\big)=\frac{1}{\ga\bar p}\ve \p_q F_0(\omega_*, q_*)+O(\ve^2(\log(1/\ve))^2)
    \end{equation*}
with the leading term on the right-hand side negative if $(f, g)$ is non-trivial.  This confirms that the compression occurs at $\Upsilon_*(t_1)$.

We then repeat the argument in \cite[Section 5]{KWYY} to show that the compression formed at $\Upsilon_*(t_1)$ leads to the blow-up of the physical radiation field $\ti z$ in finite time, with the upper bound of the blow-up time given by the radiation field analysis. In view of \cite[Theorem 17.1]{Miao_thesis}, this implies shock forms in $D^+$, and we can prove $\p\Phi$ blows up along the outgoing null geodesic starting from $\Sigma_{t_0}^m$ approaching the shock and prove the upper bound of the time of the shock formation in (\ref{9.7.1.26}). The proof of Theorem \ref{main_gen} is therefore completed.  
\subsubsection*{Novelties in the proof}
We highlight two major novelties in our proof. 
\begin{enumerate}
\item  We identify $\hat p$ as the key quantity, playing the role of $\varrho$ for the irrotational isentropic case,  due to the special structure of its geometric wave equation (\ref{7.15.2.26}).
If we directly approximate  $\Lb(r\varrho)$ by its linear approximation defined by using  (\ref{9.25.1.26}), the error is of $O(\ve)$ at $t=t_0$, due to the $\Delta s$ term on the right-hand side of (\ref{9.25.1.26}). Thus the error is at best of  $O(\ve)$ when $t=t_1$ with the wave propagation, which is not sufficiently small for our purpose. 
Instead, we observe that  $\hat p$ verifies a better wave equation (\ref{7.15.2.26}) with the right-hand side fully quadratic. This enables us to obtain the crucial better approximation that  
\begin{equation}\label{10.20.1.26}
\Lb(r(\hat p-\hat p_a))=O(\ve^2),\quad  \mbox{ at } t=t_0.
\end{equation}

\item
 We establish the exterior energy control in the exterior region $\I$, which contains $D^+\cap \{t_0\le t\le t_1\}$.  
 With (\ref{10.20.1.26}) established, the key analysis then is to show the good decay property of $\Lb( r(\hat p-\hat p_a))$ in  Proposition \ref{7.16.3.26}, in the exterior wave zone $D^+$ for $t_0<t\le t_1$. With $\fE=\hat p-\hat p_a$, to achieve the goal, we need (weighted) energy estimates  of the compressible Euler flow and for $\fE$ in $D^+$ up to $t=t_1$. This would require us to derive the energy control on $\Phi=(\varrho, v)$ in $D^+\cap \{t_0\le t\le t_1\}$ by using (\ref{9.28.1.26}) where we can prove $s, \varpi$ both vanish; and in the same region to derive the (weighted) energy control on $\fE$
 by using \begin{equation*}
    \Box_\bg\fE= -H^{\a\b} \p_{\a\b}^2 \hat p_a+\mbox{ quadratic terms}
\end{equation*}
where $H^{\a\b}=\bg^{\a\b}-\bm^{\a\b}.$

A straightforward approach would be to apply the standard energy method associated with the acoustical metric, using the divergence theorem in $D^+\cap \{t_0\le t\le t_1\}$. Consistent with this intrinsic approach, higher order (weighted) energy estimates require commuting the acoustical wave operator $\Box_\bg$ with the suitably   constructed geometric vector fields. The complexity and workload of this approach (see e.g, \cite{shock_demetrios}, \cite{Miao_thesis} and \cite{Wang2024}, etc) are substantially greater than those of the standard commuting vector field approach in Minkowski space. 

If one adopts the latter approach instead, the equations can be written with the standard D’Alembertian as the leading operator on the left-hand side, while treating the remaining terms as errors; c.f. (\ref{7.17.4.26}). However, applying the divergence theorem for the Minkowski wave operator in $D^+$ does not necessarily yield a non-negative flux through the inner boundary of $D^+$ (i.e.$\{\tau=-1\}$ in Figure \ref{figI}), since this boundary is null with respect to the acoustical metric rather than the Minkowski metric. Consequently, the standard Minkowski energy method cannot be applied directly.

To solve this issue, one option is to run the energy estimates in the entire domain of influence of the initial data. However, since the vorticity $\varpi$ and the entropy $s$ verify transport equations, they are not expected to decay throughout the domain of influence, which would lead to a loss of decay in the nonlinear analysis. Instead, we first establish the uncoupling phenomenon outside a central bulk region $X(t,B_1)$ (see the definition in (\ref{10.1.1.26})). Following the approach in \cite{Exterior}\begin{footnote}{For general quasilinear wave equations \eqref{9.28.1.26},  which do not necessarily satisfy the null condition, we can construct exterior solutions in a region $\I$ extending to arbitrarily large $t$, when the data are not compactly supported. For smooth initial data supported in $\{|x|\leq1\}$, only the range $t\lesssim\ve^{-1}$ is relevant to our purpose. In this range, we show that $\I$ contains $D^+\cap\{t_0\leq t\leq t_1\}$ in Lemma \ref{9.5.8.26}.}\end{footnote} we construct the exterior region $\I$ in (\ref{9.27.4.26}), which lies outside the central bulk region. In particular, $s, \varpi$ vanish throughout $\I$. Moreover, $\I$ contains $D^+$ for $t_0\le t\le t_1$ where $t_1\sim 1/\ve$. Along the inner boundary $\H_{u_0}$ of $\I$, the energy fluxes are positive. This allows us to  establish a full set of exterior energy estimates in  $\I$,  using the Minkowski commuting vector fields.
\end{enumerate}

\section{The preliminary energy estimates}
\subsubsection{Preliminary energy estimate }
 Define the total energy of $f$ at $\Sigma_t$ by
$$E[f](t) =\int_{\Sigma_t} |\p f |^2 dx.$$ We first prove the following energy estimates in $D$, which gives a lower bound of lifespan. 
\begin{proposition}[Preliminary energy estimates]\label{8.20.1.26} Let $
\Phi=(\varrho, v, s)$. 
There exists a sufficiently small $\ve_0>0$ such that for $\ve$ in (\ref{ini}) satisfying $0<\ve\le \ve_0$, there is a universal constant $C>0$, independent of $\ve$ and $n$, such that  for $0<t\le (C\ve)^{-1}$
\begin{equation}\label{9.8.5.26}
E[\p^\a \Phi](t)\les \ve^2, \quad |\a|\le n,
\end{equation}
where $n\in \mathbb N$ and $n\ge 3$.  Thus the lifespan of the smooth solution satisfies $T_\ve> t_1:=(C \ve)^{-1}$. 
We also have the decay property that 
\begin{equation}\label{9.8.7.26}
    |\p^\a \Phi|\les \ve,  \mbox{ if } |\a|\le n-1, \quad \forall\, 0<t\le t_1.
\end{equation}
\end{proposition}
\begin{proof}
We first make an auxiliary bootstrap assumption that in $[0,T]$, 
\begin{equation}\label{ABA_1}
    \f12 \le c\le 2.
\end{equation}

Let
\begin{equation}\label{9.25.2.26}
 E_n(t):=\f12 \sum_{1\le |\a|\le n}\int_{\Sigma_t}\{ |\p^\a v|^2+ c^2 
(\p^\a \varrho+\frac{1}{\ga}\p^\a s)^2+\frac{c^2}{\ga}(1-\frac{1}{\ga}) |\p^\a s|^2 \}dx;
\end{equation}
and 
\begin{equation}\label{10.3.1.26}
    E_0(t)=\f12 \int_{\Sigma_t}\{ |v|^2+ c^2 
(\varrho+\frac{1}{\ga}s)^2+\frac{c^2}{\ga}(1-\frac{1}{\ga})  s^2 \}dx.
\end{equation}
Since $\ga>1$, using (\ref{ABA_1}) we have
\begin{equation}\label{9.8.3.26}
    E_n(t)\approx \sum_{0\le |\a|\le n-1}E[\p^\a \Phi](t),\quad n\in {\mathbb N}; \quad E_0(t)\approx \|\Phi\|^2_{L^2(\Sigma_t)}
\end{equation}
where the constant depends on $\ga$.
Noting that, for either scalar or the component of $3$-vector field $f$,
\begin{equation*}
    \int_{\Sigma_t} f(v \c\nab f)dx=-\f12 \int_{\Sigma_t} (\div v) |f|^2 dx
\end{equation*}
we have by direct calculation that 
\begin{align}
\frac{d}{dt} E_n(t)&= \sum_{1\le |\a|\le n}\int_{\Sigma_t}[c^2 (\p^\a \varrho+\frac{1}{\ga}\p^\a s) \bB(\p^\a\varrho+\frac{1}{\ga}\p^\a s)+\p^\a v \c \bB(\p^\a v)\label{9.8.1.26}\\
&\quad\qquad\quad+\frac{c^2}{\ga}(1-\frac{1}{\ga})\p^\a s\c \bB(\p^\a s)] dx\nn\\
&+\f12\sum_{1\le |\a|\le n}\int_{\Sigma_t}\{(\div v)(c^2 (\p^\a \varrho+\frac{1}{\ga} \p^\a s)^2+|\p^\a v|^2+\frac{c^2}{\ga}(1-\frac{1}{\ga})|\p^\a s|^2)\nn\\
&\quad\quad\qquad+\bB(c^2)((\p^\a \varrho+\frac{1}{\ga}\p^\a s)^2+\ga^{-1}(1-\frac{1}{\ga})|\p^\a s|^2)\} dx.
\nn
\end{align}
Moreover, 
\begin{align}\label{9.8.2.26}
\begin{split}
&\bB(\p^\a \varrho)+\div(\p^\a v)=R_\varrho^\a\\
&\bB(\p^\a v^i)+c^2 \p_i(\p^\a \varrho)+\frac{c^2}{\ga}\p_i \p^\a s=R_v^\a\\
&\bB(\p^\a s)=R_s^\a
\end{split}
\end{align}
where 
\begin{align*}
R_\varrho^\a&=-[\p^\a, v \c\nab ]\varrho, \\
R_v^\a&=[-\p^\a, v\c\nab]v-[\p^\a, c^2]\nab \varrho-[\p^\a, \frac{c^2}{\ga}]\nab s,\\
R_s^\a&=-[\p^\a, v\c\nab ]s.
\end{align*}
Symbolically, with $\p^l$ a short hand notation for $\p^\a$ for all $|\a|=l$, we recast the above commutators as 
\begin{equation}\label{9.14.4.26}
    R^\a=\sum_{1\le a\le n}(\p^a v+\p^a(c^2))\c \p^{n-a}\nab \Phi,\quad \mbox{ if } |\a|=n
\end{equation}
where $\nab$ is the spatial gradient in ${\mathbb R}^3.$ 

Recall the following interpolation estimate for smooth functions $f$ which vanish at the boundary of $\Sigma_t$, 
\begin{equation*}
\|\nab f\|^2_{L^4(\Sigma_t)}\les \|\nab^2 f\|_{L^2(\Sigma_t)}\|f\|_{L^\infty(\Sigma_t)}. 
\end{equation*}
With $\Phi=(\varrho, v, s)$, by direct calculation, using (\ref{9.14.4.26}), (\ref{9.8.3.26}), the above interpolation inequality and Sobolev embedding, we derive
\begin{equation}\label{9.8.2.26+}
\|R^\a\|_{L^2(\Sigma_t)}\les (\|\p v, \p\log c, \nab \Phi\|_{L^\infty_x}+ \|\p \Phi\|^\f12_{L^\infty_x}E_2^\frac{1}{4}(t))E_3^\f12(t),\quad 1\le |\a|\le 3.
\end{equation}
In the first two terms of the right-hand side of (\ref{9.8.1.26}), we have the important cancellation due to (\ref{9.8.2.26}), 
\begin{align}\label{10.3.2.26}
\begin{split}
    \sum_{1\le |\a|\le n}&\int_{\Sigma_t}[c^2 (\p^\a \varrho+\frac{1}{\ga}\p^\a s) \bB(\p^\a\varrho+\frac{1}{\ga}\p^\a s)+\p^\a v \c \bB(\p^\a v)] dx\\
    &= \sum_{1\le |\a|\le n}\int_{\Sigma_t}[c^2 (\p^\a \varrho+\frac{1}{\ga}\p^\a s) (-\div\p^\a v)-\p^\a v\c c^2(\p_i(\p^\a \varrho+\frac{1}{\ga}\p^\a s) ] dx\\
    &+\sum_{1\le |\a|\le n}\int_{\Sigma_t} [\p^\a v \c R_v^\a +c^2(\p^\a \varrho+\frac{1}{\ga}\p^\a s)(R_\varrho^\a+\frac{1}{\ga}R_s^\a)]dx\\
    &=\sum_{1\le |\a|\le n}\int_{\Sigma_t}\p^\a v\c( \p_i(c^2)(\p^\a \varrho+\frac{1}{\ga}\p^\a s)+R_v^\a) dx\\
    &+\sum_{1\le |\a|\le n}\int_{\Sigma_t} c^2(\p^\a \varrho+\frac{1}{\ga}\p^\a s)(R_\varrho^\a+\frac{1}{\ga}R_s^\a)dx.
    \end{split}
\end{align} 
Hence, with $\bp$ denoting $\bT$ and $\nab$,
\begin{align}\label{9.8.4.26}
  |\frac{d}{dt} E_n(t)|
    &\les  E_n(t)\|\p v, \bp\log c\|_{L^\infty_x} +\int_{\Sigma_t}|R^\a\c \p^\a \Phi|dx.
    \end{align}
    In view of (\ref{4.23.1.19}) and (\ref{7.16.1.26}), we derive
    \begin{equation}\label{10.3.3.26}
        \bB \log c=\f12 \bB s+(\wp-1)\bB \varrho=-(\wp-1)\div v;\, \p_i \log c=\f12 \p_i s+(\wp-1) \p_i \varrho. 
    \end{equation}
    Using the above identity, (\ref{9.8.4.26}),  (\ref{9.8.2.26+}), Sobolev embedding and (\ref{9.8.3.26}), we bound
\begin{equation*}
    |\frac{d}{dt} E_3(t)|\les E_3^\frac{3}{2}(t). 
\end{equation*}
Integrating from $t=0$, there is a universal constant $C_0>0$ such that 
\begin{equation*}
     E_3^{-\f12}(t)\ge  E_3^{-\f12}(0)-C_0 t.
    \end{equation*}
This gives 
\begin{equation*}
    E_3(t)\le \frac{1}{( E_3^{-\f12}(0)-C_0 t)^2}.
\end{equation*}
Thus there is a constant $C>0$ such that for  $t_1=\frac{1}{C\ve}$, 
\begin{equation*}
 E_3(t)\les \ve^2,\quad \forall\, 0\le t\le t_1. 
\end{equation*}
By Sobolev embedding, this implies 
\begin{equation}\label{9.8.6.26}
    |\p\Phi|\les \ve, \quad \forall\, 0\le t\le t_1. 
\end{equation}
Next we derive the estimate of $E_0(t)$. Similar to (\ref{9.8.1.26}) and (\ref{10.3.2.26}), we deduce
\begin{align*}
\frac{d}{dt}E_0(t)&=\f12 \int_{\Sigma_t}\{(3-2\wp)\div v (c^2(\varrho+\frac{1}{\ga}s)^2+\frac{c^2}{\ga}(1-\frac{1}{\ga})s^2)+\div v |v|^2\} dx\\
&+2\int_{\Sigma_t} c^2\nab \log c (\varrho+\frac{1}{\ga}s) v dx.
\end{align*}
In view of the second identity in  (\ref{10.3.3.26}), we have
\begin{align*}
|E_0'(t)|&\les \|\div v, \nab \varrho, \nab s\|_{L^\infty(\Sigma_t)}E_0(t).
\end{align*}
Using (\ref{9.8.6.26}) and Gronwall's inequality, we obtain 
\begin{equation*}
    E_0(t)\les E_0(0)\approx \ve^2, \quad \forall \,0\le t\le t_1.
\end{equation*}
Hence, using Sobolev embedding, we have 
\begin{equation}\label{10.3.4.26}
  |\Phi|\les \ve, \, \, \forall\, 0\le t\le t_1.   
\end{equation}
Due to (\ref{10.3.4.26}), by Taylor expansion, we have
$$
c-1=\bar \rho \p_\rho c(\bar \rho, 0)\varrho+\p_s c(\bar \rho,0)s+O(\ve^2).
$$
This gives  $|c-1|\les \ve$. Thus as long as $\ve>0$ is sufficiently small, we can improve (\ref{ABA_1}) to be 
\begin{equation*}
    | c-1|\le\frac{1}{3}.  
\end{equation*}
Thus the assumption (\ref{ABA_1}) is improved.
The proof for $|\a|\le 2$ in (\ref{9.8.5.26}) is complete. 

Next  we consider $|\a|=3$ case in (\ref{9.8.5.26}). This corresponds to $|\a|\le 4$ in (\ref{9.8.1.26}).
Using (\ref{9.8.5.26}) with $|\a|\le 2$,  for $t\in(0, t_1]$, by (\ref{10.3.3.26}), $c\approx 1$, and Sobolev embedding and (\ref{9.8.3.26}), we derive  for $|\a|=4$ 
 \begin{align*}
\|R^\a\|_{L^2(\Sigma_t)}&\les (\|\p v\|_{L^\infty_x}+\|\p\log(c^2)\|_{L^\infty_x}+\|\p \Phi\|_{L^\infty_x}) E^\f12_4(t)+\|\p^2 \Phi\|_{L^\infty_x}E_3^\f12(t)\\
&\les \ve ( E^\f12_4(t)+\ve).
\end{align*}
Substituting the above estimate into (\ref{9.8.4.26}), use the $|\a|\le 2$ case in (\ref{9.8.5.26}), (\ref{9.8.3.26}) and (\ref{9.8.6.26}), we obtain 
\begin{equation*}
    |\frac{d}{dt}E_4(t)|\les \ve E_4(t)+\ve^2  E_4^\f12(t)
\end{equation*}
and the fact that $t_1\les 1/\ve$, we can derive by Gronwall's inequality that 
\begin{equation}\label{9.13.2.26}
    E_4(t)\les E_4(0)+\ve^2, \quad \forall\, 0<t\le t_1. 
\end{equation}
Thus the proof for the case $|\a|=3$ in (\ref{9.8.5.26}) is complete. By Sobolev embedding, this gives 
\begin{equation}\label{9.13.1.26}
    \|\p^2\Phi\|_{L^\infty_x}\les \ve.
\end{equation}

Moreover generally, in order to  bound $E_n(t)$, we deduce with $|\a|=n$, $n\ge 4$,  using (\ref{9.13.2.26}), (\ref{9.13.1.26}), (\ref{10.3.3.26}), Sobolev embedding and the lower order energy bound, for all $ 0<t\le t_1$,
\begin{align*}
 \|R^\a\|_{L^2(\Sigma_t)}&\les \sum_{1\le a \le n}\|(\p^a v+\p^a \log (c^2))\c \p^{n-a} \nab \Phi\|_{L^2(\Sigma_t)}\\
 &\les \|\p v, \p \log c\|_{L^\infty_x}\|\p^{n-1}\nab \Phi\|_{L^2(\Sigma_t)}+\sum_{2\le a \le n-2}\|\p^a v, \p^a \log c\|_{L^3(\Sigma_t)}\|\p^{n-a}\nab \Phi\|_{L^6(\Sigma_t)}\\
 &+\sum_{n-1\le a\le n}\|\p^a v, \p^a \log c\|_{L^2(\Sigma_t)}\|\p^{n-a}\nab \Phi\|_{L^\infty_x}\\
 &\les \ve (E^\f12_n(t)+\ve).
\end{align*}
By using the above estimate, (\ref{9.8.4.26}) and Gronwall's inequality, we can obtain (\ref{9.8.5.26}) holds for general $n\in \mathbb N$. 

Finally, (\ref{9.8.7.26}) follows as a consequence by Sobolev embedding. 
\end{proof}
\subsubsection{Local energy control on the error of the approximation of pressure}

Consider the linear wave equation 
\begin{equation}\label{lwv}
    (\p_t^2 - \Delta) W(t,x)=0, W(0,x)=f, \p_t W(0, x)=g.
\end{equation}
 For $0\le t\le t_1=\frac{1}{C\ve}$, 
we construct the approximate solution
\begin{equation}\label{12.30.2.25}
\hat p_a(t,x)=\ve W(t,x).
\end{equation}
Similar to \cite[Lemma 3.4]{KWYY}, by a straightforward calculation, 
\begin{equation*}
-\bg^{\a\b}\Ga_{\a\b}^\la \p_\la f=\p_i(\log c+\varrho+\ga^{-1}s)\p_i f+\bT(\log c+\varrho)\bT f.
\end{equation*}
Then 
 for scalar functions $f$ we derive
\begin{equation*}
\Box_\bg f=\bg^{\a\b}\p_\a \p_\b f-\bg^{\a\b}\Ga^\la_{\a\b}(\bg)\p_\la f=\bg^{\a\b}\p_\a \p_\b f+\p_j(\log c +\varrho+\ga^{-1}s) \p_j f+\bT(\log c+\varrho)\bT f,
\end{equation*}
where $\Ga^\la_{\a\b}(\bg)$ denotes the Christoffel symbol of the metric $\bg$.

Let $\hat p-\hat p_a=\fE$. Applying the above identity to $f=\fE$,  
 it is direct to derive from (\ref{7.15.2.26})  that
\begin{align}\label{7.17.4.26}
\Box \fE=-H^{\a\b}\p_\a \p_\b(\fE+\hat p_a)-\rho\p_a v^b\p_b v^a-\ga\bT\hat p \bT\varrho-\ga^{-1}\p_j s \p_j \hat p.
\end{align}
To prove Theorem \ref{main_gen}, it is crucial to establish the following result.
\begin{proposition}\label{7.16.3.26}
Let $\hat p_a$ be the linear wave approximation of $\hat p$ defined in (\ref{12.30.2.25}). With $\ve>0$ sufficiently small, in the region $\{-1\le \tau\le 1, t_0<t\le t_1=\frac{1}{C\ve}\}$, we have 
\begin{align*}
    |\p\rp{\le 2}(\hat p-\hat p_a)|&\les\ve^2\log(1/\ve)(1+t)^{-1}\\
    \sum_{|\a|\le 4}\|\p^\a(\hat p-\hat p_a)\|_{L^2(\Sigma^m_t)}&\les \ve^2\log(1/\ve),
\end{align*}
and it holds in $D_0$ that
\begin{equation}\label{7.17.3.26}
\sum_{ |\a|\le 4}\|\p^\a(\hat p-\hat p_a)\|_{L^2(\Sigma_t)}+|\p\rp{\le 2}(\hat p-\hat p_a)|\les \ve^2,\quad \forall\, 0<t\le t_0.
\end{equation}
\end{proposition}

In the sequel, we will prove (\ref{7.17.3.26}). The proof of the first two estimates will be completed by Proposition \ref{9.5.7.26} together with the help of Lemma \ref{9.5.8.26}.
\begin{proof}
We first prove (\ref{7.17.3.26}) with the help of Proposition \ref{8.20.1.26}. 
By running energy estimate for  (\ref{7.17.4.26}), we deduce in $D_0$ that
\begin{align*}
E[\p^\sig \fE](t)\le E[\p^\sig \fE](0)+2|\int_0^t\int_{\Sigma_{t'}}\p^\sig \Box \fE\c \p_t \p^\sig \fE dx dt'|. 
\end{align*} 
Treating the leading term on the right-hand side of (\ref{7.17.4.26}), we write, with $\sig$ a multi-index, and $\a, \b=0,\cdots,3$ following Einstein summation convention
\begin{align}
H^{\a\b}\p^2_{\a\b}\p^\sig \fE \p_t \p^\sig \fE &=\p_\a(H^{\a\b} \p_\b\p^\sig\fE \p_t \p^\sig \fE)-\p_\a H^{\a\b} \p_\b \p^\sig \fE \p_t \p^\sig \fE-H^{\a\b} \p_\b \p^\sig \fE \p^\sig\p_\a \p_t \fE\nn\\
&=  \p_\a(H^{\a\b} \p_\b\p^\sig\fE \p_t \p^\sig \fE)-\p_\a H^{\a\b} \p_\b \p^\sig \fE\p_t \p^\sig \fE-\f12 \p_t(H^{\a\b} \p_\b \p^\sigma \fE \p_\a \p^\sig \fE)\nn\\
&+\f12 \p_t H^{\a\b} \p_\b \p^\sig \fE \p_\a \p^\sig \fE.\label{10.28.1.26}
\end{align}
Noting that $\fE(0)=0=\p_t \fE(0)$, then 
\begin{equation}\label{12.18.1.26}
\p_x^\a\p_t^{m}\fE(0,x)=0,  \quad m=0,1
\end{equation}
where $\a$ is any multi-index for spatial derivative. With $\p^\sigma$ containing at least one time derivative, rewriting $\p^\sig=\p^{\sig-1}\p_0$ and noting
\begin{equation*}
    \p^{\sigma-1}\p_0\p_0\fE(0)=-\p^{\sigma-1} (\Box-\Delta) \fE(0),
\end{equation*}
in view of (\ref{7.17.4.26}), (\ref{12.18.1.26}) and Proposition \ref{8.20.1.26}, the right-hand side is of $O(\ve^2)$, by induction on the order of time derivatives. Therefore, 
\begin{equation}\label{12.18.3.26}
H^{\a\b}\p_\b \p^\sigma\fE \p_\a \p^\sigma \fE(0)=O(\ve^5),
\end{equation}
and similarly, 
\begin{equation}\label{12.18.2.26}
E[\p^\sigma \fE](0)=O(\ve^4).
\end{equation}
Using (\ref{12.18.3.26}),  integrating  (\ref{10.28.1.26}) by parts in $D_0$, 
we derive
\begin{align*}
\iint_{D_0\cap \{t'\le t\} }H^{\a\b}\p^2_{\a\b} \p^\sig \fE \p_t \p^\sig \fE&= \int_{\Sigma_t}\{-\f12 H^{\a\b} \p_\b \p^\sig \fE \p_\a \p^\sig \fE+H^{0\b}\p_\b \p^\sig \fE \p_t \p^\sig \fE\} dx\\
& +\iint_{D_0 \cap \{t'\le t\}} \p H (\p \p^\sig \fE)^2 dx dt'+O(\ve^5)\\
&=O(\ve)(\ve^4+ \|\p \p^\sig\fE\|^2_{L^2(\Sigma_t)})+\iint_{D_0\cap\{t'\le t\}} \p H (\p \p^\sig \fE)^2 dx dt',
\end{align*}
where $H, \p H=O(\ve)$ in $D_0$ which is obtained from Proposition \ref{8.20.1.26}\begin{footnote}{By $Z^\a\sqcup Z^\b=Z^\sigma$, or $\a\sqcup \b=\sigma$, we denote a decomposition of  $Z^\sigma$ into  $Z^\a$ and $Z^\b$.}\end{footnote}
\begin{align*}
\p^\sig( H^{\a\b} \p_\a \p_\b\fE) \p_t \p^\sig \fE=(H^{\a\b}\p_\a\p_\b \p^\sig \fE +\sum_{\b_1\sqcup \b_2=\sig, |\b_1|>0}\p^{\b_1} H \p^{\b_2} \p^2 \fE)\p_t \p^\sig \fE.  
\end{align*}
Hence, using Proposition \ref{8.20.1.26} and Sobolev embedding, 
\begin{align*}
|\iint_{D_0\cap \{t'\le t\}}&\p^\sig( H^{\a\b} \p_\a \p_\b\fE) \p_t \p^\sig \fE|\\
&\les O(\ve)(\|\bp \p^\sig \fE\|_{L^2(\Sigma_t)}^2+\ve^4)+\ve\sum_{|\ga|\le |\sig|}\int_0^t \|\p \p^\ga \fE\|^2_{L^2(\Sigma_{t'})} dt' \\
&+\sum_{\b_1\sqcup \b_2=\sigma, |\b_1|= 3}\iint_{D_0\cap\{t'\le t\}}|\p^{\b_1} H \p^{\b_2} \p^2 \fE \p_t \p^\sig\fE| dx dt'\\
& \les O(\ve)(\|\bp \p^\sig \fE\|_{L^2(\Sigma_t)}^2+\ve^4)+\ve\sum_{|\ga|\le |\sig|}\int_0^t \|\p \p^\ga \fE\|^2_{L^2(\Sigma_{t'})} dt'. 
\end{align*} 

In view of the above error estimate and (\ref{7.17.4.26}), applying divergence theorem in $D_0\cap \{t'\le t\}$ to $\Box\p^\sig \fE \p_t \p^\sig \fE$  with $\sig$ exhausting all the cases such that $|\sigma|\le 3$, using (\ref{9.8.7.26}),  we have
\begin{align}\label{9.15.1.26}
\begin{split}
\sum_{n\le 3}E[\p^n\fE](t)&\les\ve^4+ \ve \sum_{n\le 3}\int_0^t E[\p^n\fE](t') dt'
+\sum_{n\le 3}\int_0^t\{ \|\p^n(H \p^2 \hat p_a)\|_{L^2(\Sigma_{t'})} \\
&+\|\p^n\{\rho (\p v)^2+\bT\hat p \bT \varrho+\p_j s \p_j \hat p\}\|_{L^2(\Sigma_{t'})}\} E[\p^n \fE]^\f12(t') dt',
\end{split}
\end{align}
where we used (\ref{12.18.2.26}) and  the term $O(\ve) \sum_{|\sig|\le 3}\|\p \p^\sig \fE\|^2
_{L^2(\Sigma_t)}$ is absorbed by the left-hand side. 

For the error terms on the right-hand side of (\ref{9.15.1.26}),  by Proposition \ref{8.20.1.26} and the standard energy estimate for linear wave, we have
\begin{align*}
 \|\p^n(H \p^2 \hat p_a)\|_{L_t^1 L_x^2(D_0)}&\les \sum_{k=0}^n\|\p^k H \p^{n-k+2} \hat p_a\|_{L_t^1 L_x^2(D_0)}\les \ve^2, \quad 0\le n\le 3.
\end{align*}
By Proposition \ref{8.20.1.26}, we bound
\begin{align*}
\|\p^n\{\rho (\p v)^2+\bT\hat p \bT\varrho+\p_j s \p_j \hat p\}\|_{L_t^1 L_x^2(D_0)}\les \ve^2, \quad 0\le n\le 3.
\end{align*}
Hence we conclude
\begin{equation*}
\sum_{n\le 3}E[\p^n \fE](t)\les \ve^4+  \sum_{n\le 3}\int_0^t (\ve E[\p^n \fE]^\f12(t')+\ve^2) E[\p^n \fE]^\f12(t') dt'.
\end{equation*}
By using Gronwall's inequality, we conclude (\ref{7.17.3.26}) except the lowest order $L^2$ estimate.  
The case $\|\hat p-\hat p_a\|_{L^2(\Sigma_t)}\les \ve^2$ can be derived by the derivative estimates and $r\le t+1\le t_0+1$. The decay estimate follows by Sobolev embedding. 
\end{proof}
To prove the first two estimates in Proposition \ref{7.16.3.26}, we need the following important energy estimate.\begin{footnote}{Throughout the paper,   let $Z\rp{n}$ be the $n$-th order differential operator $Z_1\cdots Z_l$, with
each $Z_m\in \{\p, \Omega_{ij}, 1\le i<j\le 3\}$.}\end{footnote}
\begin{proposition}[Exterior energy control]\label{7.17.1.26}
In the region $-1\le \tau\le 1$ and $t_0\le t\le t_1$, with $\ve>0$ sufficiently small, we have
\begin{equation*}
E[Z\rp{n}\Phi](\Sigma_t^m)\les \ve^2, n=0,\cdots, 3
\end{equation*}
where $Z$ denotes the commuting vector fields $\p_i, \p_t$ and $\Omega=\tensor{\ud\ep}{^a_{ij}} x^i \p_j$, and $\varpi, s\equiv 0$ in this region.  
\end{proposition}
 Proposition \ref{7.17.1.26} will be proved by establishing  Theorem \ref{6.30.5.18} and Lemma \ref{9.5.8.26}.
 
\section{Exterior energy estimates}\label{Exterior_1}
To establish the exterior energy estimates in  Proposition \ref{7.17.1.26}, as discussed at the end of Section \ref{10.3.5.26}, working directly in $D^+\cap\{t_0\le t\le t_1\}$ would require using the full set of geometric analysis based on intrinsic geometry, which is technically rather complicated. Instead, we resort to the exterior energy scheme established in \cite{Exterior}. The key idea is to use a slightly spacelike, almost-null cone $\H_{u_0}$ to separate the exterior region from the interior. This allows the exterior energy estimates to be carried out using Minkowskian geometry and the standard commuting vector fields. More precisely, we establish the exterior energy control in the region $\I$ (introduced in (\ref{9.27.4.26})). We will prove $\I$ contains $D^+\cap \{t_0\le t\le t_1\}$ and $s, \varpi\equiv 0$ therein. 


We now give the geometric set-up for the exterior energy scheme in the region $\I$. As will be proved shortly, $s,\varpi\equiv 0$ in $\I$. The compressible Euler equations (\ref{4.10.1.19}) and (\ref{4.10.2.19}) can be written as the quasilinear wave equations (first given in (\ref{9.28.1.26}))  for $\Phi=(\varrho, v)$ in ${\mathbb R}^{3+1}$  of the following form
\begin{equation}\label{eqn_1}
\left\{\begin{array}{lll}
\bg^{\a\b}(\Phi) \p_\a \p_\b \Phi=\aleph^{\a\b}(\Phi) \p_\a \Phi \p_\b \Phi\\
\Phi|_{t_0}=\Phi_0, \quad \p_t \Phi|_{t_0}=\Phi_1
\end{array}\right.
\end{equation}
where $t_0=5,$ $\bg(\Phi)$ is a Lorentzian metric, smooth on its variables, and $\bg^{\a\b}(0)=\bm^{\a\b}$.
Here $\bm$ denotes the Minkowski metric. The functions   $\aleph^{\a\b}(y)$   are  smooth  for $y\in {\mathbb R^4}$. $(\Phi_0, \Phi_1)$ vanish identically for $r\ge t_0+1$.  

Throughout this paper we set $H^{\a\b}=\bg^{\a\b}-\bm^{\a\b}$ and define $\bg^{\a\b}\p_\a \p_\b=\widetilde \Box_\bg$.
In the sequel, we first give the geometric set-up for the exterior region $\I$ and introduce notations and conventions for the exterior energy scheme.  
\subsection{Set-up}
 We consider the metric
\begin{equation}\label{metric1}
\mathfrak{g}=-\frac{r+M_0}{r-M_0}dt^2+\frac{r-M_0}{r+M_0} dr^2+ r^2 (d\theta^2+\sin ^2\theta d\phi^2),
\end{equation}
where $M_0=\ti C\ve$ with the constant $\ti C>1$ to be further specified.

Let
\begin{equation}\label{5.2.3.18}
r_*=r_*(M_0,r):=r-2M_0 \ln \frac{r+M_0}{1+M_0}. 
\end{equation}

It is easy to see that
$$
u=r_*-t  \quad 
$$
is an optical function of $\mathfrak{g}$, i.e. $\mathfrak{g}^{\a\b}\p_\a u\p_\b u=0$. 

Let $r_0=3.5$ be fixed and $t_0=5$. We set
\begin{equation}\label{7.17.2.18}
u_0(M_0):=u(M_0, t_0, r_0)=r_*(M_0,r_0)-t_0,
\end{equation}
which can be written as $u_0$ for short. 

Let $t\ge t_0=5$.  We set
$$
h=M_0/r, \qquad  L'=L-h \Lb,  \quad \forall\,  r\ge r_0,
$$
where $L = \p_t + \p_r$ and $\Lb = \p_t - \p_r$. Recall $\H_u$ denotes the level set of $u$.
Direct calculation shows that the generator of the outgoing null geodesics is given by
\begin{equation}\label{7.15.1.18}
\mathfrak{g}^{\a\b}\p_\a u\p_\b=(1+h)^{-1} L'
\end{equation}
which is tangent to $\H_u$. We denote by $\N$ the surface normal of $\H_u$ in terms of the Minkowski metric, which is normalized  in terms of  $\l \N, \p_t\r=-1$.  In view of (\ref{7.15.1.18}), it is easy to compute that
\begin{equation}\label{7.11.3.18}
\N=(1+h)^{-1} (L+h\Lb).
\end{equation}

By setting  $1+\bb^{-1}=-\Lb (u)$, we can easily calculate the lapse function
 \begin{equation}\label{6.28.2.18}
\bb^{-1} =\frac{1-h}{1+h}.
 \end{equation}
It is straightforward to compute
 \begin{eqnarray*}
-Lu =\frac{2M_0}{r+M_0}=1-\bb^{-1};&&-\Lb u = 2-\frac{2M_0}{r+M_0}=1+\bb^{-1}.
\end{eqnarray*}
Thus we can obtain for $ u\ge u_0(M_0)$  that
\begin{equation}\label{4.30.3.18}
\frac{d}{dt}= \frac{1}{1-h} L' \mbox{ on } \H_{u}
\end{equation}
and
\begin{equation}\label{7.19.3.18}
\p_t  r=\bb\mbox{ on } \H_{u}.
\end{equation}
By using the level sets of $u$ and $t$ to foliate the spacetime, the standard area element is
$$
d xdt= \bb r^2 du d\omega dt$$
where $d\omega$ denotes the standard surface measure on the unit sphere ${\mathbb S}^2$.

Let  the integral curve of $\bB$ be $\Ga(t, a)=(t, X(t,a))$, where 
\begin{equation}\label{10.1.1.26}
\frac{d}{dt}X(t,a)=v(t,X(t,a)),\, X(0, a)=a, a\in {\mathbb R}^3.
\end{equation}
Due to (\ref{7.15.1.26}) and the last equation in (\ref{4.23.1.19}), 
\begin{equation*}
    s\equiv0, \varpi\equiv 0, \quad{\mathbb R}^3\backslash X(t, B_1).
\end{equation*}
Recall that 
$
q=r-t$. Due to
\begin{equation*}
\bB q=v^i \p_i r-1, 
\end{equation*}
along the integral curve $\Ga(t,a)$ with $|a|\le 1$
\begin{equation*}
    q-|a|=\int_0^t (v(\p_r)-1) dt'.
\end{equation*}
Due to the smallness of $v$ from Proposition \ref{8.20.1.26},  such that $v(\p_r)-1<-\f12$
we have 
\begin{equation}\label{9.15.2.26}
    q-1<-\f12 t, \quad \mbox{ in } (t, X(t, B_1)),\, 0< t\le t_1.  
\end{equation}

At $t=t_0=5$, if $r\ge 3.5$, then $q\ge -1.5$ and  $u_0(M_0):=u(t_0,3.5)\approx -1.5$. 
Clearly, if $u\ge u_0(M_0)$ and $t>5$, we can show that $r> 3.5$ and $q> -1.5$. 

Indeed, from $u\ge u_0(M_0)$, we derive
\begin{equation*}
    F(r)=r-2M_0\ln \frac{r+M_0}{3.5+M_0}\ge t-1.5.
\end{equation*}
Since $F'(r)=1-2\frac{M_0}{r+M_0}$, and $F(3.5)=3.5$, 
\begin{equation*}
F(r)\ge t-1.5> 3.5=F(3.5) \mbox{ if } t> 5. 
\end{equation*}
Since $F$ is strictly increasing (due to the smallness of $M_0$), which implies $r>3.5$ for $t>5$. 
Moreover, we derive from $u\ge u_0(M_0)$ that 
\begin{equation*}
    q\ge -1.5+2M_0\ln \frac{r+M_0}{3.5+M_0}>-1.5 \mbox{ if } t>5. 
\end{equation*}

If $5\le t\le t_1$, the region where $u\ge u_0(M_0)$ is in ${\mathbb R}^3\backslash X(t, B_1)$, since, in view of (\ref{9.15.2.26}), we have $q<-1.5$ in $X(t,B_1)$ if $t\ge 5$. 

For convenience, we fix $u_M:=u(M_0,t_0,r_M(t_0))$.
Since $u(M_0,t,r_M(t))$ is decreasing in $t$ and
the flow perturbations vanish for $r\ge t+1$,
we may take $u_M$ as the fixed upper integration
limit throughout Section \ref{Exterior_1}.

Denoting $u_0(M_0)$ by $u_0$ for short, we define
$$\I=\{(t,x):  u_0\le u\le u_M, t_0\le t\le t_1 \}.$$ We may drop the upper bound of $u$ if it is $u_M$.

For $(t,u)\in\I$, we use $\H_u^t$ and $\Sigma_t^u$
to denote the truncated level set of $u$ and an annular
region in the level set of $t$, respectively.    More precisely, 
\begin{equation}\label{7.30.1.18}
\begin{split}
\H_u^t&:=\{(t',x):u'=u,\ t_0\le t'\le t\},\\
\Sigma_t^u&:=\{(t',x):u\le u'\le u_M,\ t'=t\},\\
\D_u^t&:=\{(t',x):u\le u'\le u_M,\ t_0\le t'\le t\}.
\end{split}
\end{equation}

We denote by  $E[f](\Sigma)$ and $\W_1[f](\Sigma)$  the   energy (flux) and weighted energy (flux) of the smooth function $f$ on the hypersurface $\Sigma$.   For the hypersurfaces  of interest to us,
\begin{equation}\label{3.19.1}
\begin{split}
E[f](\Sigma_t^u) & =\int_{\Sigma_t^u} |\p f |^2 dx,  \\
E[f](\H_u^t) & =\int_{\H_u^t}\f12 r^2 \left(|L f|^2+\frac{M_0}{r} |\Lb f|^2+|\sn f|^2\right) dt' d\omega ,\\
\W_1[f](\H_u^t) & =\int_{\H_u^t} \f12 \left(r(L(r f))^2+r^3 \frac{M_0}{r}(|\sn f|^2)\right)  d t' d\omega,\\
\W_1[f](\D_u^t) & =\int_{\D_u^t} \left(r^{-2}|L(r f)|^2+|\sn f|^2\right) dx dt',\\
\W_1[f](\Sigma_t^u) & =\int_{\Sigma_t^u} \left(r^{-1} (L(r f))^2 + r|\sn f|^2\right) dx,
\end{split}
\end{equation}
where $\sn$ denotes the Levi-Civita connection of the round metric (induced by the Euclidean metric in ${\mathbb R^3}$) on $S_{t,u}$.

We now summarize the above derivation together with the consequence of Proposition \ref{8.20.1.26} into the following result
\begin{lemma}\label{7.17.2.26}
 In the region $\I\cap\{r\le t+1\}$, we have
$-1.5\le q\le 1$. Moreover, throughout $\I$,
\begin{equation}\label{9.9.1.26}
\varpi\equiv 0,\quad s\equiv 0.
\end{equation}
and with $\Phi=(\varrho, v)$ the following energy estimate holds for all  $t_0\le t\le t_1$ 
\begin{equation*}
\sum_{|\a|\le n}E[\p^\a \Phi](\Sigma_{t}^{u_0})\les \ve^2, 
\end{equation*}
where $n\ge 3$ and $n\in \mathbb N$. In $\I$, clearly
\begin{equation}\label{7.3.1.18}
  1 \les r_{\min}(\H^t_u), \qquad t \approx r\approx r_*(r).
\end{equation}
\end{lemma}
Next, we state one of the main results of this section. 
\begin{theorem}[Boundedness of energies]\label{6.30.5.18}
 If $\ve>0$ is sufficiently small, for $n=0, 1, 2, 3$ we have for $(u, t)\in \I$ that
\begin{align}
&E[Z\rp{n} \Phi](\H_u^t)+E[Z\rp{n}\Phi](\Sigma_t^u)
\les \ve^2  \label{6.30.2.18+}\\
 &\W_1[Z\rp{n} \Phi](\H_{u}^t)
+\W_1[Z\rp{n}\Phi](\Sigma_t^{u})+\W_1[Z\rp{n} \Phi](\D_{u}^t)
\les \ve^2.\label{6.30.3.18+}
\end{align}
\end{theorem}
The proof of this result dominates the rest of the paper. The fact that the time range of $\I$ is only up to $\frac{1}{C\ve}$ indeed simplifies the approach originally developed in \cite{Exterior}. Nevertheless, the core difficulty arising from the quasilinear term remains.  The region $\I$ and the $\H_u$-foliation are carefully constructed  to solve this difficulty, in particular by ensuring the positivity of  the energy fluxes.

Schematically, we rely on a bootstrap argument to prove Theorem \ref{6.30.5.18}.  We make the bootstrap assumptions on two types of  energies in (\ref{4.25.1.18}) and (\ref{4.25.2.18}), together with (\ref{6.10.4.18}). Using the bootstrap energy bounds, in  various directions, we derive strong or sharp decay for derivatives of $\Phi$ (see, for instance, Proposition \ref{5.20.1.18}). We then use these decay estimates to improve (\ref{6.10.4.18}) to (\ref{10.4.1.26}) and the energy bounds in (\ref{4.25.1.18}) and (\ref{4.25.2.18}) to (\ref{6.30.2.18}) and (\ref{6.30.3.18}), thereby closing the bootstrap argument and completing the proof of Theorem \ref{6.30.5.18}.

 Note that, to handle the difficulty arising from the quasilinear terms of the equations (\ref{eqn_1}),   
\begin{enumerate}
\item
in addition to the standard bootstrap assumptions (\ref{4.25.1.18}) and (\ref{4.25.2.18}), we impose the additional bootstrap assumption (\ref{6.10.4.18}).
\item to control the weighted energies (\ref{6.30.3.18+}), we choose the multiplier $X=r(L-H^{\Lb\Lb}\Lb)$ instead of the canonical multiplier $rL$. We also modify the standard  energy momentum tensor $\sQ_{\a\b}[\varphi]$  to  $\wt \sQ_{\a\b}[\varphi]$ (see Section \ref{eng})
\begin{equation*}
    \wt \sQ_{\a\b}[\varphi]=\sQ_{\a\b}[\varphi]+H_\a^\ga\p_\ga \varphi \p_\b \varphi.
\end{equation*}
\end{enumerate}

In the sequel, we first present the necessary Sobolev, trace inequalities and $L^4$ inequalities in Section \ref{9.16.1.26} and Section \ref{9.16.2.26}. In Section \ref{eng} and Section \ref{BA}, we make bootstrap assumptions, derive the required decay properties, and establish the fundamental energy inequality used to prove (\ref{6.30.2.18+}). In Section \ref{weng}, we establish the weighted energy inequality,  which is crucial for proving (\ref{6.30.3.18+}), and provide error estimates. Finally, in Section \ref{9.16.3.26}, we prove Theorem \ref{6.30.5.18} and establish the other main result of this section, Proposition \ref{9.5.7.26}, which controls the energy of $\fE$. The latter is a crucial ingredient in deriving the first two estimates in Proposition \ref{7.16.3.26}.

\subsection{Sobolev and trace inequalities}\label{9.16.1.26}
With the help of (\ref{4.30.3.18}) and $0<M_0\ll 1$, we adapt from \cite[Section 2.1]{mMaxwell} to obtain the
following Sobolev inequalities.

\begin{lemma}[Sobolev inequalities]\cite[Lemma 3.1]{Exterior}\label{8.31.1.26}
For any smooth function $f$ and constants verifying the relation $2\ga_1=\ga_0'+2\ga_2$, we have, for all $(u,t)\in \I$,
\begin{align}
\sup_{S_{t,u}}|r^{\ga_1} f|^4
&\les \sum_{l\leq 1} \int_{S_{t_0, u}}|r^{\ga_1} \Omega\rp{l} f|^4 r^{-2} \nn\\
& \quad \, +\sum_{k\leq 2}\int_{\H_u^t}r^{2\ga_2} |\Omega\rp{k} f|^2 r^{-2}
\cdot \sum_{l\leq 1}\int_{\H_u^t} r^{\ga_0'}|L' \Omega\rp{l}(r^{\ga_1} f)|^2 r^{-2},\label{6.24.11.18}\\
\int_{S_{t, u}}|r^{\ga_1} f|^4 r^{-2}
&\les \int_{S_{t_0, u}}|r^{\ga_1} f|^4 r^{-2} \nn \\
& \quad \, + \int_{\H_u^t}r^{\ga_0'}|L'(r^{\ga_1} f)|^2 r^{-2} \cdot \sum_{l\le 1}\int_{\H_u^t}r^{2\ga_2}|\Omega\rp{l}  f|^2r^{-2}.\label{6.24.12.18}
\end{align}
Adapting (\ref{6.24.11.18}) and (\ref{6.24.12.18}) to $\Sigma_t^u$ yields
\begin{align}
\sup_{S_{t,u}} |r^{\ga_1} f|^4
&\les  \int_{S_{t, u_M}} |r^{\ga_1} \Omega\rp{\le 1} f|^4 r^{-2} \label{8.27.1.26}\\
\displaybreak[0]
& +\sum_{k\le 2}\int_{\Sigma_t^u} r^{2\ga_2}|\Omega\rp{k} f|^2 r^{-2}
\cdot \sum_{l\le 1}\int_{\Sigma_t^u} r^{\ga_0'}|\p_r\Omega\rp{l} (r^{\ga_1} f)|^2 r^{-2},\nn \\
\int_{S_{t, u}}|r^{\ga_1} f|^4 r^{-2}
&\les \int_{S_{t, u_M}}|r^{\ga_1} f|^4 r^{-2} \label{6.24.12.18+}\\
& \quad \, + \int_{\Sigma_t^u}r^{\ga_0'}|\p_r(r^{\ga_1} f)|^2 r^{-2} \cdot \sum_{l\le 1}\int_{\Sigma_t^u}r^{2\ga_2}|\Omega\rp{l}  f|^2r^{-2}.\nn
\end{align}
\end{lemma}
We frequently need $L^2$ norms of a smooth function 
$\varphi$ itself. These can be derived from the energies defined in (\ref{3.19.1}) by applying the following result.

\begin{lemma}
Let $(u, t)\in \I$ be fixed. For  a smooth function $\varphi$ which vanishes at $u=u_M$, we have the following estimates
\begin{align}
\int_{\Sigma_t^u} r\varphi^2 du' d\omega
&+\int_{\D_u^t} r^2 (L\varphi)^2 du' dt' d\omega\nn\\
&\les \W_1[\varphi](\D_u^t)+M_0\int_{u}^{u_M} E[\varphi](\H_{u'}^t) du'+\int_{\Sigma^u_{t_0}} r \varphi^2  du' d\omega,\label{3.23.2.18}\\
\int_{S_{t, u}} r \varphi^2 d\omega&+ \int_{\Sigma_t^u} \varphi^2 du' d\omega\les  E[\varphi](\Sigma_t^u),\label{4.29.6.18}\\
\int_{\H_u^t} \varphi^2 dt' d\omega
&\les  E[\varphi](\H_u^t)+E[\varphi](\Sigma_t^u).\label{5.1.1.18}
\end{align}
\end{lemma}
\begin{proof}

We first prove
\begin{align}
\int_{\Sigma_t^u }r \varphi^2 du' d\omega
&+\int_{\D_u^t} r^2 (L'\varphi)^2 du' d t' d\omega\les \int_{\D_u^t} |L'(r\varphi)|^2 du'd t' d\omega+\int_{\Sigma^{u}_{t_0}} r \varphi^2  du' d\omega\label{3.23.3.18}.
\end{align}
Due to $L'r=1+h$, (\ref{4.30.3.18}) and (\ref{7.19.3.18}),  by directly computing   $|L'(r\varphi)|^2$, we obtain
\begin{align*}
 \frac{(L'(r\varphi))^2 }{2(1-h)(1+h)}& =\frac{r^2(L' \varphi)^2 }{2(1-h)(1+h)}+ \f12 r \p_t(\varphi^2)+\frac{1+h}{2(1-h)}\varphi^2\\
 &=\frac{r^2(L' \varphi)^2 }{2(1-h)(1+h)}+ \f12\p_t(r \varphi^2).
\end{align*}
Integrating the above identity in $\D_u^t$  and  using the  smallness of $|h|$ imply (\ref{3.23.3.18}).

Next we derive (\ref{3.23.2.18}) by using (\ref{3.23.3.18}).   Note that $L'(r\varphi) =L(r \varphi)-h \Lb(r \varphi)$.
We have
\begin{align*}
\int_{\D_u^t} |L'(r\varphi)-L(r\varphi)|^2 du' dt' d\omega
& = \int_{\D_u^t} |h \Lb(r \varphi)|^2 du' dt' d\omega\\
& \les \int_{\D_u^t} |rh\Lb \varphi-h\varphi|^2 du' dt' d\omega.
\end{align*}
Due to (\ref{7.3.1.18}) and $h=M_0/r$, we have
\begin{align*}
\int_{\D_u^t} r^2 h^2 (\Lb \varphi)^2 du'dt' d\omega\les M_0^2\int_{\D_u^t} r^{-1} (\Lb \varphi)^2 r  du' dt' d\omega
\les M_0\int_u^{u_M} E[\varphi](\H^t_{u'}) du'.
\end{align*}
By $h=M_0/r$, we have
$
\int_{\D_u^t} h^2 \varphi^2 d u dt' d\omega\les \int_{\D_u^t} M_0^2 {r}^{-3} r\varphi^2 du' dt' d\omega.
$
Using (\ref{7.3.1.18}), this term can be absorbed by the first term on the left of  (\ref{3.23.3.18}) by using the Gronwall's inequality.
Thus  (\ref{3.23.2.18}) is proved.


Next we prove (\ref{4.29.6.18}). We first derive on $\Sigma_t^u$ that
$
\p_r (r \varphi^2)=r\p_r (\varphi^2)+\varphi^2.
$
By integrating  this identity along $\Sigma_t^u$ with area element $ d u' d\omega$ and by using $\p_r u=\bb^{-1}$,
we can obtain
\begin{align*}
-\int_{S_{t, u}} r\varphi^2 d\omega&= \int_{\Sigma_t^u}\{ \varphi^2+2r \p_r \varphi\c \varphi\} \bb d\omega d u'.
\end{align*}
By using Cauchy-Schwarz inequality,  we have
\begin{align*}
\int_{S_{t,u}} r\varphi^2 d\omega + \int_{\Sigma_t^u} \varphi^2 d\omega du' \les  E[\varphi](\Sigma_t^u).
\end{align*}
This proves (\ref{4.29.6.18}).

Next, we prove (\ref{5.1.1.18}) in the same fashion.  Using (\ref{7.19.3.18}), it is direct to derive along $\H_u$ that
$
\p_t (r \varphi^2) = r \p_t(\varphi^2) +\bb \varphi^2.
$
Thus, by using  (\ref{4.30.3.18}), we may integrate along $\H_u^t$ with the area element $ dt' d\omega$ to derive that
\begin{align*}
\int_{\H_u^t}\bb\varphi^2 d\omega dt'&= \int_{S_{t, u}} r \varphi^2 d\omega-\int_{S_{t_0,u}} r\varphi^2 d\omega-\int_{\H_u^t} \frac{r^2}{r-M_0} 2 L' \varphi \c \varphi dt' d\omega .
\end{align*}
Noting $\bb\approx 1$, we then combine the estimate of (\ref{4.29.6.18}) and Cauchy-Schwarz inequality  to derive
\begin{align*}
\int_{\H_u^t} \varphi^2 d\omega dt'
&\les  E[\varphi](\H_u^t)+E[\varphi](\Sigma_t^u)
\end{align*}
as desired in  (\ref{5.1.1.18}).
\end{proof}

\subsection{$L^4$ type estimates}\label{9.16.2.26}
In order to give the product estimates for the nonlinear terms of (\ref{eqn_1}), we will rely on $L^4$-type estimates.
They can be  derived by using the Sobolev inequalities in Lemma \ref{8.31.1.26} and the energies in (\ref{3.19.1}).

\begin{lemma}\label{6.25.2.18}
Let $(u_1, t_1) \in \I$.  For smooth functions $\psi$ and $F$, where $F$ vanishes at $u=u_M$, the following estimates hold
\begin{align}
& \|r^\f12 F\|^2_{L_u^2 L_\omega^4(\Sigma_{t_1}^{u_1})}
\les \W_1[ F](\Sigma_{t_1}^{u_1})+\W_1[F](\D_{u_1}^{t_1})+\| r^{-\f12} F \|^2_{L^2(\Sigma_{t_0}^{u_1})}\nn\\
&\qquad \qquad \qquad \qquad +M_0 \int_{u_1}^{u_M}  E [F](\H_u^{t_1}) du,  \label{6.3.9.18}\displaybreak[0]\\
%
%
& \| r^\f12\p \psi\|^2_{L_u^2 L_t^2 L_\omega^4(\D_{u_1}^{t_1})}
\les \log(1/\ve) \sup_{t_0\le t'\le t_1}  E[\Omega\rp{\le 1}  \psi] (\Sigma_{t'}^{u_1}), \label{6.14.1.18} \displaybreak[0]\\
%
%
%
&\int_{S_{t_1, u_1}}|r \p \psi|^4 d\omega
\les \int_{S_{t_1, u_M}}|r \p \psi|^4 d\omega  +E[\p\rp{\le 1} \psi](\Sigma_{t_1}^{u_1})\c E[\Omega\rp{\le 1}\psi](\Sigma_{t_1}^{u_1}),\label{6.27.1.18} \displaybreak[0]\\
%
%
&\| r\p \psi\|_{L_u^2 L_\omega^4(\Sigma_{t_1}^{u_1})}^2\les E[\Omega\rp{\le 1} \psi](\Sigma_{t_1}^{u_1}).\label{6.13.1.18} \displaybreak[0]
%
\end{align}
\end{lemma}
\begin{proof}
We first derive directly from the Sobolev inequality on unit sphere in $ \I$,
\begin{align}\label{2018.10.25.1}
\|r^\f12 F\|_{L_\omega^4(S_{t, u})}&\les \|r^\f12\sn F\|_{L^2(S_{t, u})}+\|r^{-1/2} F\|_{L^2(S_{t, u})}.
\end{align}
Integrating the above inequality in $u$ variable implies
\begin{equation*}
\|r^\f12 F\|_{L_u^2 L_\omega^4(\Sigma_{t_1}^{u_1})}\les \W_1[F]^\f12(\Sigma_{t_1}^{u_1})+\|r^{-\f12} F\|_{L^2(\Sigma_{t_1}^{u_1})}.
\end{equation*}
We then use (\ref{3.23.2.18}) to obtain (\ref{6.3.9.18}).


By using the Sobolev inequality that
\begin{equation*}
\| r^\f12\p \psi\|_{L_u^2 L_t^2 L_\omega^4(\D_{u_1}^{t_1})}\les \|r^\f12 \sn \p \psi\|_{L^2(\D_{u_1}^{t_1})}+\|r^{-\f12}\p \psi \|_{L^2(\D_{u_1}^{t_1})},
\end{equation*}
 $|\sn f|\approx  r^{-1}|\Omega f| $ and (\ref{6.2.9.18}), we can obtain (\ref{6.14.1.18}).

$
$


 (\ref{6.27.1.18}) can be proved by using (\ref{6.24.12.18+})
for $\p \psi$ along $\Sigma^{u_1}_{t_1}$ with $\ga'_0=0, \ga_2=\ga_1=1$, by using (\ref{6.2.9.18}).


The Sobolev embedding on ${\mathbb S}^2$ gives
\begin{align*}
\| r\p \psi\|_{L_u^2 L_\omega^4(\Sigma_{t_1}^{u_1})}&\les\| r\Omega\p \psi\|_{L_u^2 L_\omega^2(\Sigma_{t_1}^{u_1})}+ \| r \p \psi\|_{L_u^2 L_\omega^2(\Sigma_{t_1}^{u_1})}.
\end{align*}
Then with a direct substitution of (\ref{6.2.9.18}), we can obtain (\ref{6.13.1.18}).

\end{proof}

\subsection{Fundamental energy identities}\label{eng}
In this subsection, we derive the fundamental energy identities in $\I$ for smooth $\varphi$ vanishing identically for $r\ge t+1$ and satisfying
\begin{equation*}
    \wt \Box_\bg \varphi=\sF
\end{equation*}
where $\widetilde \Box_{\bg} := \bg^{\a\b} \p_\a\p_\b$.

We will always use the Minkowski metric to lift and lower the indices. For example $H_\a^\b:=\bm_{\a\a'}H^{\a'\b}$.
We define the following  $(0,2)$ tensor, which is not necessarily symmetric,
$$
\widetilde \sQ_{\a\b}[\varphi]=\sQ_{\a\b}[\varphi]+H_\a^\ga \p_\ga \varphi \p_\b \varphi,
$$
where
\begin{equation*}
\sQ_{\a\b}[\varphi]=\p_\a\varphi\p_\b \varphi-\f12 \bm_{\a\b} \bg^{\rho \sigma} \p_\rho \varphi \p_\sigma \varphi.
\end{equation*}

\begin{lemma}\label{6.10.7.18}
Let $X$ be a smooth vector field. We have
\begin{align}
\p^\a (\widetilde\sQ_{\a\b}X^\b)
&=X^\b\left\{(\widetilde \Box_\bg \varphi+\p^\a H_\a^\ga \p_\ga \varphi)
\c \p_\b \varphi-\f12\p_\b H_\a^\ga \p_\ga \varphi \c \p^\a \varphi \right\} \nn \\
& \quad \, +\sQ_{\a\b}{}\rp{X}\!\pi^{\a\b}+H_\a^\ga \p_\ga \varphi \p_\b \varphi \p^\a X^\b,\label{4.10.1.18}
\end{align}
where $\widetilde \Box_{\bg} := \bg^{\a\b} \p_\a\p_\b$.
\end{lemma}

\begin{proof}
 By direct calculation we have
\begin{align*}
\p^\a(\widetilde \sQ_{\a\b} X^\b)
=\p^\a \widetilde \sQ_{\a\b} X^\b+\sQ_{\a\b} {}\rp{X}\!\pi^{\a\b}+H_\a^\ga \p_\ga \varphi\p_\b \varphi\p^\a X^\b,
\end{align*}
where ${}\rp{X}\pi^{\a\b}=\f12(\p^\a X^\b+\p^\b X^\a)$, 
and 
\begin{align*}
\p^\a \widetilde \sQ_{\a\b}X^\b
&= \left(\Box_\bm \varphi\c \p_\b \varphi-\f12 \p_\b(H^{\rho\sigma} \p_\rho \varphi \p_\sigma\varphi)
+\p^\a (H_\a^\ga \p_\ga \varphi \p_\b \varphi)\right)X^\b\\
&=X^\b\left\{\left(\Box_\bm\varphi+H_\a^\ga \p^\a\p_\ga \varphi+\p^\a H_\a^\ga \p_\ga \varphi\right)\p_\b \varphi
-\f12 \p_\b H_\a^\ga \p_\ga \varphi \p^\a \varphi\right\}.
\end{align*}
The desired identity thus follows.
\end{proof}
For further deriving energy identities, we need to choose a proper multiplier vector $X$, and apply the above identity in the region $\D_u^t$ with $(u,t)\in\I$ by divergence theorem. The energy density integrated along the boundary surfaces yield the desired energy or energy flux. 

With $X=\p_t$,  we derive the energy density on $\H_u^t$ and $\Sigma_t^u$ below.
\begin{lemma}\label{6.10.6.18}
We have the following identities for energy densities:
\begin{equation}\label{4.10.2.18}
\begin{split}
\widetilde \sQ_{\a\b}\p_t^\b (L^\a+h\Lb^\a) &=\f12(\Lb \varphi)^2 \left( h +(h-1) H^{\Lb \Lb } -2h \tensor{H}{^{L\Lb}}\right)\\
&+\f12 \left((L \varphi)^2+(1+h)|\sn \varphi|^2 \right)+(H+h H) \p \varphi \bar \p \varphi,
\end{split}
\end{equation}
and
\begin{equation}\label{4.24.2.18}
\widetilde \sQ_{\a\b}\p_t^\a \p_t^\b= \f12\left\{-\bg^{00}(\p_t\varphi)^2+\bg^{ij}\p_i \varphi\p_j \varphi\right\},
\end{equation}
where $\bar \p =(L,  \sn)$.
\end{lemma}

\begin{proof}
For the energy density on $\H_u^t$, we derive
\begin{align*}
&\widetilde \sQ_{\a\b} \p_t^\b (L^\a+h\Lb^\a)\\
&=\f12 (L \varphi+h\Lb\varphi)(L \varphi+\Lb \varphi)+\f12 (h+1)\left(-\Lb \varphi L\varphi+|\sn \varphi|^2
+H^{\Lb \Lb} (\Lb \varphi)^2+H \p \varphi \c \bar\p\varphi\right)\\
& \quad \, -2H^{\Lb \ga} \p_\ga \varphi \c \p_t \varphi+h H_\Lb ^\ga\p_\ga \varphi \p_t\varphi\\
\displaybreak[0]
&=\f12 \left((L \varphi)^2+h (\Lb\varphi)^2\right)
+\f12 (h+1) \left(|\sn \varphi|^2+H^{\Lb \Lb } (\Lb \varphi)^2+H\p \varphi \bar \p \varphi\right)\\
& \quad \, -\left(H^{\Lb \Lb }(\Lb \varphi)^2 +H \p \varphi \bar \p \varphi\right)
+ h \left(\f12\tensor{H}{_\Lb^\Lb} (\p_\Lb \varphi)^2+H \bar\p \varphi \p \varphi\right).
\end{align*}
Thus,  (\ref{4.10.2.18}) is proved.  

The energy density on  $\Sigma_t^u$ can be derived by
\begin{align*}
\widetilde \sQ_{\a\b}\p_t^\a \p_t^\b
&= (\p_t \varphi)^2+\f12 \bg^{\rho \sigma}\p_\rho \varphi \p_\sigma\varphi+H_0^\ga\p_\ga \varphi \p_t \varphi\\
&=\f12 \left\{-\bg^{00}(\p_t\varphi)^2+\bg^{ij}\p_i \varphi\p_j \varphi\right\},
\end{align*}
where all other terms have been cancelled. This gives (\ref{4.24.2.18}).
\end{proof}

\subsection{Bootstrap assumptions}\label{BA} The proof of Theorem \ref{6.30.5.18} is based on a bootstrap argument, which is set up in this subsection. 

Let the constant
\begin{equation}\label{9.17.1.26}
M_0=\ti C \ve
\end{equation}
be fixed, with the constant $\ti C>1$  to be chosen. 
Recall that  
$
u_0=u_0(M_0).
$ 

We also recall that $H^{\a\b}:= \bg^{\a\b}-\bm^{\a\b}$. By  using
$H^{\a\b}(\mathbf{0})=0$ and the fact that $H^{\a\b}(y)$ are smooth functions of the variables $y\in{\mathbb R}^4$, we have, for $\Phi=(\varrho, v)$, that
\begin{equation*}
\sup_{0\le \a, \b\le 3 } \left|H^{\a\b}(\Phi)\right|\les|\Phi|. 
\end{equation*}
From the above estimate, Lemma \ref{7.17.2.26} and Sobolev embedding, it follows that
\begin{equation}\label{7.23.4.18}
\sup_{\a, \b}r |H^{\a\b}|\le C \ve \quad \mbox{ on } \Sigma_{t_0}^{u_0},
\end{equation}
where $C>1$ is a universal constant. 

We choose $\ti C= 3C$ in (\ref{9.17.1.26}),  where $C$ in (\ref{7.23.4.18}) can be further specified. Noting that $h=\frac{M_0}{r}$, we have  
\begin{equation}\label{6.30.4.18}
\inf_{\a, \b}r (h-H^{\a\b})\ge 2 C\ve, \mbox{ on } \Sigma_{t_0}^{u_0}.
\end{equation}

We assume that the following estimate holds on $\I$ 
\begin{equation}\label{6.10.4.18}\tag{A1}
r\left(h-H^{\Lb \Lb}\right)\ge\frac{M_0}{3}
\end{equation}
and that for any $(u_1, t_1)\in \I$ and $n=0, \cdots, 3$,
\begin{align}
E[Z\rp{n} \Phi](\H_{u_1}^{t_1})+E[Z\rp{n} \Phi](\Sigma_{t_1}^{u_1})
& \le 2\dn ,\label{4.25.1.18}\\
\W_1[Z\rp{n} \Phi](\H_{u_1}^{t_1})+\W_1[Z\rp{n} \Phi](\Sigma_{t_1}^{u_1})+\W_1[Z\rp{n}\Phi](\D_{u_1}^{t_1})
&\le 2\dn,\label{4.25.2.18}
\end{align}
where $\dn = C_1 \ve^2$ with $C_1>1$ to be chosen later and $Z\in\{\Omega_{ij}, \p\}$.

 We first prove the decay property.
\begin{proposition}\label{5.20.1.18}
Let the assumptions (\ref{4.25.1.18}) and (\ref{4.25.2.18}) hold and $n=3$.

(1) For any point $(u, t)\in \I$, 
we have for $0\le l\le n-2$ that
\begin{align}
&r^3 |\sn Z\rp{l}\Phi|^2+ r^2 |\p Z\rp{l} \Phi|^2\les \Delta_0,\,\, r^3 |LZ\rp{l} \Phi|^2\les \ve^2+\dn,\label{3.24.18.18}\\
& |r Z\rp{l}\Phi(t, u, \omega)|^2\les \dn. \label{3.24.11.18}
\end{align}

(2) Let $(u_1, t_1)\in \I $. For $0\le a\le n$ and $0\le l\le n-2$, we have
\begin{align}
&\| r^{-\f12} Z\rp{a}\Phi\|_{L^2(\H_{u_1}^{t_1})}^2 \les \dn \log(1/\ve).\label{6.17.1.18}
\end{align}
For $0\le a\le n$ and $0\le b\le n-1$, we have 
\begin{align}
&\| r^{-\f12} Z\rp{a} \Phi\|^2_{L^2(\D_{u_1}^{t_1})}
\les \dn \log(1/\ve),\label{6.17.2.18}\\
&\left\|r^\f12 Z\rp{b}\Phi \right\|^2_{L^2_u L_t^2 L_\omega^4(\D_{u_1}^{t_1})}+\left\|r^\f12\p Z\rp{b}\Phi \right\|^2_{L^2_u L_t^2 L_\omega^4(\D_{u_1}^{t_1})}
\les\dn\log(1/\ve)\label{6.5.7.18}
\end{align}
and  
\begin{align}
&\left\| r^{-\f12} \p Z\rp{a} \Phi\right\|_{L^2(\D_{u_1}^{t_1})}\les \dn^\f12 \log(1/\ve)^\f12,\label{7.5.4.18}\\
&\left\|r \p Z\rp{b} \Phi\right\|_{L_\omega^4(S_{t_1, u_1})}
\les  \dn^\f12,\label{6.17.3.18}\\
& \left\|r^\f12 Z\rp{a} \Phi \right\|_{ L_u^2 L_\omega^4(\Sigma^{u_1}_{t_1})}
\les\dn^\f12+\ve. \label{6.14.10.18}
\end{align}

\end{proposition}
\begin{proof}
Let $\phi=v$ or $\varrho$ in the whole proof. 
Applying (\ref{8.27.1.26}) to $f=\p Z\rp{l}\phi$ with $(\ga_1, \ga_2, \ga_0')=(1, 1, 0)$
\begin{align*}
\sup_{S_{t,u}}|r f|^4&\les \int_{S_{t, u_M}}|r \Omega\rp{\le 1}f|^4 r^{-2}+\int_{\Sigma_t^u}r^2|\Omega\rp{\le 2}f|^2 r^{-2}\int_{\Sigma_t^u}|\p_r\left(\Omega\rp{\le 1}(r f)\right)|^2 r^{-2}\\
&\les E[\Omega\rp{\le 2}Z\rp{l}\phi](\Sigma_t^u)E[\p\Omega^{\le 1} Z\rp{l}\phi](\Sigma_t^u)\les \Delta_0^2,
\end{align*}
where we used (\ref{8.1.1.18}) and used the fact that $\Omega\rp{\le 1}f$ vanishes at $S_{t, u_M}$.

Applying (\ref{8.27.1.26}) along $\Sigma_t^u$ with $\ga_2=\ga_1=\frac{3}{2}$ and $\ga_0'=0$ to $f= \sn Z\rp{l}\phi$ implies that
\begin{align}\label{3.24.6.18}
\sup_{S_{t, u}} |r^\frac{3}{2} \sn Z\rp{l}\phi|^4
&\les \int_{S_{t, u_M}} |r^\frac{3}{2} \sn_\Omega\rp{\le 1}\sn Z\rp{l} \phi|^4r^{-2} \nn \\
&+\left(\int_{\Sigma_t^u} r^3 |\sn_\Omega\rp{\le 2} \sn Z\rp{l}\phi|^2 r^{-2}\right)
\left(\int_{\Sigma_t^u} |\sn_{\p_r}(r^{\frac{3}{2}}\sn_\Omega\rp{\le 1}\sn Z\rp{l} \phi)|^2 r^{-2}\right).
\end{align}
By using (\ref{3.24.3.18}), 
for $m=0,1$ we have symbolically that
\begin{align*}
|\sn_{\p_r}(r^\frac{3}{2} \sn_\Omega\rp{m}\sn f)|
&\les r^\frac{1}{2} |\sn \Omega\rp{\le m} f|+r^\frac{3}{2}|\sn_{\p_r}(\sn \Omega\rp{m} f+[\Omega\rp{m}, \sn ]f)|\\
&\les r^\f12|\sn \Omega\rp{\le m} f|+r^\frac{1}{2}|\p \Omega\rp{\le m+1} f|.
\end{align*}
By using the above calculation for $f=Z\rp{l}\phi$ and  (\ref{3.24.3.18}), we deduce from  (\ref{3.24.6.18}) that
\begin{align*}
\sup_{S_{t,u}} |r^\frac{3}{2} \sn Z\rp{l}\phi|^4
&\les \int_{S_{t, u_M}} |r^\frac{3}{2} \sn\Omega\rp{\le 1}Z\rp{l}\phi|^4r^{-2} \\
& + \W_1[\Omega\rp{\le 2}  Z\rp{l}\phi](\Sigma_t^u)E[\Omega\rp{\le 2} Z\rp{l}\phi](\Sigma_t^u)\les \dn^2.
\end{align*}
Thus the first two estimates in (\ref{3.24.18.18}) are proved.

To prove the third one, we first  prove
\begin{equation}\label{7.20.3.18}
\sup_{S_{t, u}}r | L(r Z\rp{l}\phi)|^2 \les \ve^2+\dn,\quad  0\le l\le n-2.
\end{equation}
To achieve it, we apply (\ref{6.24.11.18}) to $f=r^{-1} L(r Z\rp{l}\phi)$ with
$\ga_2=\ga_1=\frac{3}{2}$ and $\ga_0'=0$ to obtain
\begin{align}
& \sup_{S_{t, u}} |r^\frac{3}{2}\c r^{-1}L(rZ\rp{l}\phi) |^4
\les \int_{S_{t_0, u}} |r^\f12\Omega\rp{\le 1} L(r Z\rp{l} \phi)|^4 r^{-2} \nn\\
& \qquad \quad +\left(\int_{\H_u^t}  r |\Omega\rp{\le 2}\big( r^{-1}L(r Z\rp{l}\phi)\big)|^2\right)
\left(\int_{\H_u^t} |L'\Omega\rp{\le 1} (r^\frac{1}{2}L(r Z\rp{l}\phi))|^2 r^{-2}\right). \label{3.24.16.18}
\end{align}
Note that, due to (\ref{3.24.1.18}) and the smallness of $|h|$,
\begin{equation}\label{3.24.15.18}
|L'(\Omega_{ij}(r^\f12 L(r Z\rp{l}\phi)))|
\les r^{-\f12} |L(r\Omega_{ij} Z\rp{l}\phi)|+r^\f12 |L'(L(r\Omega_{ij}Z\rp{l}\phi))|.
\end{equation}
By using (\ref{3.24.14.18}), we have
\begin{align*}
|L(L(r\Omega_{ij} Z\rp{l}\phi))|&\les |L\Omega_{ij}Z\rp{l}\phi|
+|L(rL\Omega_{ij}Z\rp{l}\phi)|
\les |L(r \p \Omega_{ij} Z\rp{l}\phi)|+|L\Omega_{ij} Z\rp{l}\phi|,
\end{align*}
and, due to $[L, \Lb]=0$ and (\ref{3.24.14.18}),
\begin{align*}
& |h| |\Lb  L(r \Omega_{ij}Z\rp{l}\phi)|\\
& \le |h| \left(|L \Omega_{ij} Z\rp{l}\phi|+|L( r\Lb\Omega_{ij} Z\rp{l}\phi)|\right)
\les |h| \left(|L (r \p \Omega_{ij} Z\rp{l}\phi)|+|L \Omega_{ij}Z\rp{l}\phi|\right).
\end{align*}
In view of the above two inequalities, the smallness of $|h|$,  (\ref{3.24.15.18}) and (\ref{7.3.1.18}) we have
\begin{align*}
\int_{\H_u^t} |L'\Omega\rp{\le 1} (r^\frac{1}{2}L(r Z\rp{l}\phi))|^2 r^{-2}
&\les \W_1[\p\rp{\le 1} \Omega Z\rp{l} \phi](\H_u^t) +E[\Omega Z\rp{l}\phi](\H_u^t)\les \dn. 
\end{align*}
Thus we can derive from (\ref{3.24.16.18}), trace inequality and Lemma \ref{7.17.2.26}  that
\begin{align*}
\sup_{S_{t, u}} |r^\frac{3}{2}\c r^{-1}L(r Z\rp{l}\phi) |^4
&\les \int_{S_{t_0, u}} |r^\f12 \Omega\rp{\le 1}L(r Z\rp{l}\phi)|^4 r^{-2}
+\W_1[\Omega\rp{\le 2} Z\rp{l}\phi](\H_u^t)\c \dn\\
&\les \ve^4+\dn^2,
\end{align*}
as desired in (\ref{7.20.3.18}).

Next we prove   (\ref{3.24.11.18}).  For any fixed point $(u,t,\omega)$, we integrate the estimate of $\p_r Z\rp{l}\phi$
in (\ref{3.24.18.18})  along $\Sigma_t^u$.  For $0\le l\le n-2$, we derive that
\begin{align*}
& |r Z\rp{l}\phi(t, u,\omega)- r Z\rp{l}\phi(t, u_M, \omega)|
\les \int_u^{u_M} |r\p_r Z\rp{l} \phi+Z\rp{l}\phi|(t, u',\omega) \bb d u'.
\end{align*}
Note $ Z\rp{l}\phi(t, u_M, \omega)=0$ and 
the last term on the right can be treated by using the Gronwall's inequality, and $\bb\approx 1$.
By (\ref{4.25.1.18}) and H\"{o}lder's inequality, the integration of the first term on the right-hand side is bounded by $\dn^\f12$.
The proof of  (\ref{3.24.11.18}) is thus completed. 

The last estimate in (\ref{3.24.18.18}) follows by combining (\ref{3.24.11.18}) with (\ref{7.20.3.18}).

By direct integration, we have
\begin{align}\label{7.4.1.18}
\begin{split}
\int_{\H_{u_1}^{t_1}}&r |Z\rp{a}\phi|^2 (t', \omega) dt' d\omega\\
&\les
\int_{u_1}^{u_M} \{\|r^{-1}Z\rp{a}\phi\|^2_{L^2(\H_{u'}^{t_1})}+ \|r^{-\f12}\p_r Z\rp{a}\phi\|_{L^2(\H_{u'}^{t_1}) } \|r^{-\f12 }Z\rp{a}\phi\|_{L^2(\H_{u'}^{t_1})}\} du'\\
&+\int_{\H_{u_M}^{t_1}} r |Z\rp{a}\phi|^2(t', \omega) dt' d\omega.
\end{split}
\end{align}
The last term on the right-hand side vanishes. Also using Gronwall's inequality and (\ref{4.25.1.18}), we have 
\begin{equation*}
\int_{\H_{u_1}^{t_1}}r |Z\rp{a}\phi|^2 (t', \omega) dt' d\omega\les \int_{u_1}^{u_M}\|r^{-\f12}\p_r Z\rp{a}\phi\|^2_{L^2(\H_{u'}^{t_1})} du'\les \Delta_0 \log(1/\ve).
\end{equation*}
This implies (\ref{6.17.1.18}).

(\ref{6.17.2.18}) is a consequence by integrating (\ref{6.17.1.18}) with $u\in [u_1, u_M]$. The first estimate in (\ref{6.5.7.18}) is a consequence of (\ref{6.17.2.18}) by combining with the Sobolev embedding on spheres. We can derive  the estimate of $\p Z\rp{b}\Phi$  in (\ref{6.5.7.18}) by using (\ref{6.14.1.18}) and (\ref{4.25.1.18}). 

(\ref{7.5.4.18}) follows 
    by using (\ref{4.25.1.18}), for $0\le a\le n$, since
\begin{align*}
\left\| r^{-\f12} \p Z\rp{a} \Phi \right\|_{L^2(\D_{u_1}^{t_1})}
&\les \left(\int_{t_0}^{t_1}\l t\r^{-1} E[Z^a \Phi](\Sigma_{t'}^{u_1}) dt'\right)^\f12
\les  \dn^\f12 (\log(1/\ve))^\f12.
\end{align*}

Applying (\ref{6.27.1.18}) to $\psi=Z\rp{b}\Phi$, using (\ref{4.25.1.18}) and noting that the term $\p Z\rp{b}\Phi$ vanishes at $u=u_M$,  we have (\ref{6.17.3.18}).

Using (\ref{4.25.1.18}), (\ref{4.25.2.18}) and trace inequality, applying (\ref{6.3.9.18}) to $F=Z\rp{a}\Phi$, we can obtain (\ref{6.14.10.18}).
\end{proof}

\begin{corollary}Let $(u_1, t_1)\in \I$.
We have  the following decay estimates on $\I$ \begin{footnote}{$Z\rp{n}H$ is understood as $Z\rp{n}(H(\Phi)).$ }\end{footnote}
\begin{align}
&r^2 \left|Z\rp{\le 1}H\right|^2 \les \dn, \label{4.25.3.18} \\
&r^3 \left|\bar \p H\right|^2+ r^2\left|\Lb H\right|^2\les \dn.\label{7.23.2.18} 
\end{align}
\end{corollary}
\begin{proof}
(\ref{3.24.18.18}) and (\ref{3.24.11.18}) give the two estimates.
\end{proof}

With the help of Lemma \ref{6.10.7.18} and Lemma \ref{6.10.6.18}, we prove the fundamental energy estimates below.

\begin{proposition}[Energy inequality]\label{4.29.4.18}
Suppose that on $\I$ the assumptions (\ref{6.10.4.18}), (\ref{4.25.1.18}) and (\ref{4.25.2.18}) hold. 
Let  $(u, t)\in \I$. We have
the energy inequality
\begin{align*}
E[\varphi](\H_u^t)+ E[\varphi](\Sigma^u_t) \les \|r\sF\|_{L_t^1 L_u^2 L_\omega^2(\D_{u}^t)}^2+  E[\varphi](\Sigma_{t_0}^{u}),
\end{align*}
where $\widetilde{\Box}_\bg\varphi=\sF$ and
$\varphi$ vanishes identically for $r\ge t+1$.
\end{proposition}

\begin{proof}
Let $(u_2, t)\in \I$ be fixed. 
 We first show the following estimate holds 
in $\D_u^t$ with $(u, t)\in \I$ and $u\ge u_2$, 
\begin{align}
& E[\varphi](\H_{u}^t)+E[\varphi](\Sigma_t^u) \nn\\
& \qquad \les E[\varphi](\Sigma_{t_0}^u)+\int_{\D_{u}^t} \left|(\sF+\p^\a\tensor{H}{_\a^\ga} \p_\ga \varphi) \p_t \varphi
-\f12 \p_t \tensor{H}{_\a^\ga}\p_\ga \varphi \p^\a \varphi\right| .\label{6.10.2.18}
\end{align}
If $X=\p_t$ in  (\ref{4.10.1.18}), the last two terms  vanish due to  $\p^\a {\p_t}^\b=0 $. By the divergence theorem, we have
\begin{align*}
\int_{\D_u^t} \p^\a (\widetilde \sQ_{\a\b}\p_t^\b)
=\int_{\Sigma_{t_0}^u} \widetilde \sQ_{\a\b}\p_t^\b \p_t^\a
- \left(\int_{\H_u^t} \widetilde \sQ_{\a\b}\p_t^\b \N^\a+\int_{\Sigma_t^u}\wt \sQ_{\a\b}\p_t^\b \p_t^\a\right).
\end{align*}
Recall that the area element on $\D_u^t$ is $r^2\bb du d\omega dt'$. Recall also that $d\mu_\H=\bb r^2 dt d\omega$ and $d\mu_{\Sigma_t^u}=\bb r^2 du' d\omega$ 
are the standard area elements on $\H^t_u$ and $\Sigma_t^u$.  We may drop the standard area
element for the integral on the corresponding hypersurfaces or domains for convenience.

Combining the above identity with Lemma \ref{6.10.7.18} and Lemma \ref{6.10.6.18} we obtain
\begin{align*}
&\int_{\H_u^t} \f12 \left\{(L \varphi)^2+(\Lb \varphi)^2(h-H^{\Lb \Lb}+h H)+(1+h)|\sn \varphi|^2
+(H+hH) \p\varphi \bar \p \varphi \right\}(1+h)^{-1}d\mu_\H\\
&+\f12\int_{\Sigma_t^u} \left(-\bg^{00}(\p_t\varphi)^2+\bg^{ij} \p_i \varphi \p_j \varphi\right) dx \\
&=\f12\int_{\Sigma_{t_0}^u} \left(-\bg^{00}(\p_t\varphi)^2+\bg^{ij} \p_i \varphi \p_j \varphi\right) dx  -\int_{\D_u^t} \left\{(\sF +\p^\a \tensor{H}{_\a^\ga} \p_\ga \varphi)\p_\b \varphi
-\f12 \p_\b\tensor{H}{_\a^\ga} \p_\ga \varphi \p^\a \varphi \right\}\p_t^\b.
\end{align*}
Note that by (\ref{4.25.3.18}) and the smallness of $|h|$ we have
\begin{equation}\label{9.18.1.26}
\int_{\H_u^t} \left|(H+hH) \p \varphi \bar \p \varphi+h H (\Lb\varphi)^2\right| (1+h)^{-1} d\mu_\H
\les\dn^\f12 \left(M_0^{-\f12}+1 \right)  E[\varphi](\H_u^t).
\end{equation}
Since $\dn^\f12 M_0^{-\f12}\les\ve^\f12 $, the coefficient can be sufficiently small.  Due to (\ref{6.10.4.18}),
 $$\int_{\H_u^t} (\Lb\varphi)^2(h-H^{\Lb\Lb}) d\mu_\H\ge\frac{M_0}{3}\int_{\H_u^t} (\Lb\varphi)^2 r^{-1} d\mu_\H.$$ Then the error term  (\ref{9.18.1.26}) can be absorbed by the leading positive terms on the left-hand side.

With the help of  (\ref{4.25.3.18}),  we can derive that
\begin{align*}
\int_{\Sigma_t^u} \left(-\bg^{00} (\p_t \varphi)^2+\bg^{ij} \p_i \varphi \p_j \varphi\right) dx
\approx E[\varphi](\Sigma_t^u).
\end{align*}
Therefore, we conclude
\begin{equation}\label{7.11.1.18}
\begin{split}
\int_{\H_u^t}& \left((L \varphi)^2+|\sn \varphi|^2+\frac{M_0}{r}(\Lb \varphi)^2\right)
+E[\varphi](\Sigma_t^u)\\
&\les E[\varphi](\Sigma_{t_0}^u) +\int_{\D_u^t} \left|(\sF+\p^\a\tensor{H}{_\a^\ga} \p_\ga \varphi) \p_t \varphi-\f12 \p_t \tensor{H}{_\a^\ga}\p_\ga \varphi \p^\a \varphi \right|.
\end{split}
\end{equation}
Thus, in view of $\bb\approx 1$, (\ref{6.10.2.18}) is proved.

Let $(u_2, t)\in \I$ be fixed. Applying (\ref{7.11.1.18}) to $(t', u_2)$ followed taking supremum in $t'\in [t_0, t]$, 
\begin{align}\label{11.1.1.26}
\sup_{t'}E[\varphi](\Sigma_{t'}^{u_2})\les E[\varphi](\Sigma_{t_0}^{u_2})+\int_{\D_{u_2}^t}\left|(\sF+\p^\a\tensor{H}{_\a^\ga} \p_\ga \varphi) \p_t \varphi-\f12 \p_t \tensor{H}{_\a^\ga}\p_\ga \varphi \p^\a \varphi \right|
\end{align}
For  $(u_2, t)\in \I$ we calculate via (\ref{7.23.2.18}) to obtain
\begin{align*}
\int_{\D_{u_2}^t} \left|\p H\c \p \varphi\c \p \varphi\right| 
&\le C_4\Delta_0^\f12 \int_{t_0}^{t} \l t'\r^{-1}  E[\varphi] (\Sigma_{t'}^{u_2}) dt',
\end{align*}
where $C_4>0$ is a universal constant. 
Thus by Cauchy-Schwarz inequality, we derive
\begin{align*}
& \int_{\D_{u_2}^t} \left(|\sF\c \p_t \varphi|+|\p H \c\p \varphi\c \p \varphi|\right) \nn\\
&\le C (\ep_1)  \|r\sF\|_{L_t^1 L_u^2 L_\omega^2(\D_{u_2}^t)}^2 +\left(\ep_1+ C_4\Delta_0^\f12 \log (1/\ve) \right)\sup_{t_0\le t'\le t} E[\varphi](\Sigma_{t'}^{u_2}).
\end{align*}
 By choosing $\ep_1$
sufficiently small,  
the last term on the right-hand side of the above inequality can be absorbed by the left-hand side of (\ref{11.1.1.26}). 
Hence 
\begin{align*}
\sup_{t'\in [t_0, t]}E[\varphi](\Sigma_{t'}^{u_2})\les E[\varphi](\Sigma_{t_0}^{u_2})+\|r \sF\|^2_{L_t^1 L_u^2 L_\omega^2(\D_{u_2}^t)}.
\end{align*}
Substituting the above two estimates into (\ref{7.11.1.18}) implies, for $u\ge u_2$
\begin{align*}
E[\varphi](\H_u^t)+ E[\varphi](\Sigma^u_t) \les \|r\sF\|_{L_t^1 L_u^2 L_\omega^2(\D_{u_2}^t)}^2+  E[\varphi](\Sigma_{t_0}^{u_2}).
\end{align*}
This certainly holds for $u=u_2$ on the left-hand side. Since $u_2\ge u_0$ is arbitrary, 
the proof of Proposition \ref{4.29.4.18} is completed. 
\end{proof}
\subsection{Weighted energy estimates in the region $\I$.}\label{weng}
In this subsection, we derive  $r$-weighted energy estimate for (\ref{eqn_1}). We first establish the following error estimate needed for the application of the divergence theorem.
\begin{lemma}\label{4.15.1.18}
Let $(u_1, t_1)\in \I$. For $\varphi$ which vanishes at $u=u_M$, under the assumptions (\ref{6.10.4.18}), (\ref{4.25.1.18}) and (\ref{4.25.2.18}), the following estimate holds
\begin{align}\label{5.5.2.18}
&\int_{\D_{u_1}^{t_1}} \left|\widetilde \Box_\bg \varphi(X\varphi+\varphi)
+\f12 \left(r^{-2} (L(r\varphi))^2+|\sn \varphi|^2\right)-\p^\a\, {}\rp{X}\!\!\sP_\a \right| \nn\\
&\les(\dn \log(1/\ve))^\f12\left\{ \sup_{t_0\le t'\le t_1} E[\varphi](\Sigma_{t'}^{u_1})+\int_{u_1}^{u_M} (\W_1[\varphi](\H_u^{t_1})+E[\varphi](\H_u^{t_1}))du\right\},
\end{align}
where
the energy current is defined by
\begin{equation}\label{4.14.1.18}
{}\rp{X}\!\!\sP_\a =\widetilde \sQ_{\a\b} X^\b +\f12 \bm_{\a \a'} \bg^{\a'\ga} \p_\ga (\varphi^2)+Y_\a
\end{equation}
with
\begin{equation*}
X= r(L-H^{\Lb\Lb} \Lb) \quad \mbox{and} \quad Y=\frac{1}{2} r^{-1} \varphi^2 L.
\end{equation*}
\end{lemma}
\begin{proof} 
    The proof is based on the following identity  on $\D_{u_1}^{t_1}$, with the detailed calculation given in \cite[Proof of Lemma 6.5]{Exterior}:
\begin{equation}\label{7.11.2.18}
\begin{split}
\p^\a  {}\rp{X}\!\!\sP_\a &=\widetilde \Box_\bg\varphi(X\varphi+\varphi)
+\f12 \left(r^{-2} (L(r\varphi))^2+|\sn \varphi|^2\right)\\
&\quad \, +I+II+III,
\end{split}
\end{equation}
where the error terms $I$, $II$ and $III$ are
\begin{align*}
I & =\p^\a \tensor{H}{_\a^\ga}\p_\ga \varphi( X \varphi+\varphi)-\f12 X\tensor{H}{_\a^\ga}\p_\ga \varphi\c \p^\a \varphi+\f12 r L H^{\Lb \Lb}(\Lb \varphi)^2,\nn\\
II &=\f12 \Lb(r H^{\Lb\Lb}) |\sn \varphi|^2+H \p \varphi \bar \p \varphi,\nn\\
III &=\tensor{H}{_\a^\ga} \p_\ga \varphi \p_\b \varphi \p^\a X^\b+(H +r\p H) H^{\rho \sigma}\p_\rho\varphi \p_\sigma\varphi.
\end{align*}
With further reductions (see \cite[Proof of Lemma 6.5]{Exterior}), we have
\begin{equation*}
\begin{split}
I&=r L H\p \varphi\c \bar\p \varphi+ \p H\c \p\varphi\c L(r\varphi)+r H\c \p H\c (\p \varphi)^2, \\
 II&=r \p H |\bar \p \varphi|^2+ H\p \varphi \bar\p \varphi,
 \end{split}
\end{equation*}
and
\begin{equation*}
|III|\les |H\p \varphi \c \bar \p \varphi|+\left(r|\p H|+|H|\right)  |H|(\p \varphi)^2.
\end{equation*}
This implies
\begin{align*}
|I|+|II|+|III|&\les (r|\bar \p H|+|H|)|\p\varphi \bar\p\varphi|+(|H|+r|\p H|)(|H|(\p \varphi)^2+|\bar\p\varphi|^2)\\
&+|\p H||\p \varphi\c L(r \varphi)|
\end{align*}
where it is important to note that the bad term $r\p H (\p\varphi)^2$ is absent. 

By using (\ref{4.25.3.18}) we have
\begin{align*}
 \int_{\D_{u_1}^{t_1}}(| r\p H|+|H|) (|H| |\p \varphi|^2+|\bar\p \varphi|^2) &\les \log(1/\ve) \dn
\sup_{t_0\le t \le t_1}E[\varphi](\Sigma_t^{u_1})\\
&+\Delta_0^\f12\int_{u_1}^{u_M} E[\varphi](\H_u^{t_1}) du;
\end{align*}
\begin{align*}
\int_{\D_{u_1}^{t_1}}|\p H||\p \varphi\c L(r\varphi)|&\les \|r\p H\|_{L^\infty} \|r^{-\f12}\p \varphi\|_{L^2(\D_{u_1}^{t_1})}\|r^{-\f12} L(r\varphi)\|_{L^2(\D_{u_1}^{t_1})}\\
&\les (\Delta_0\log(1/\ve))^\f12 \left(\int_{u_1}^{u_M} \W_1[\varphi](\H_u^{t_1}) du+\sup_{t_0\le t\le t_1}E[\varphi](\Sigma_t^{u_1})\right).
\end{align*}
Also using (\ref{7.23.2.18}), we deduce
\begin{align*}
 \int_{\D_{u_1}^{t_1}} (|H|+r|\bar\p H|)|\p\varphi \bar\p\varphi|&\les\Delta_0^\f12 \|\bar\p \varphi\|_{L^2(\D_{u_1}^{t_1})}\|r^{-\f12}\p \varphi\|_{L^2(\D_{u_1}^{t_1})}\\
 &\les (\Delta_0\log (1/\ve))^\f12(\int_{u_1}^{u_M}E[\varphi](\H_u^{t_1}) du+\sup_{t_0\le t\le t_1 }E[\varphi](\Sigma_t^{u_1})).
\end{align*}
Hence we conclude
\begin{align*}
 &\int_{\D_{u_1}^{t_1}}\left(|I|+|II|+|III|\right) \\
&\les (\dn\log(1/\ve))^\f12  \left(
\sup_{t_0\le t \le t_1} E[\varphi](\Sigma_{t}^{u_1})+\int_{u_1}^{u_M} (\W_1[\varphi](\H_{u}^{t_1})+E[\varphi](\H_u^{t_1})) du\right).\nn
\end{align*}
This gives the result in (\ref{5.5.2.18}).
\end{proof}

Next, we give the $r$-weighted energy estimate.

\begin{proposition}\label{4.29.5.18}
Under the assumptions (\ref{4.25.1.18}), (\ref{4.25.2.18}) and (\ref{6.10.4.18}), with $(u_1, t_1)\in \I$,  for smooth $\varphi$ satisfying $\widetilde{\Box}_\bg \varphi=\sF$  and vanishing identically for $r\ge t+1$, we have the following weighted energy estimate
\begin{align*}
&\W_1[\varphi](\D_{u_1}^{t_1})+\W_1[\varphi](\H_{u_1}^{t_1})+\W_1[\varphi](\Sigma_{t_1}^{u_1})\\
&\les \left\|r^\frac{3}{2} \sF\right\|_{L_u^1 L_t^2L_\omega^2(\D_{u_1}^{t_1})}^2
+ (\Delta_0\log(1/\ve))^\f12(\sup_{ u\ge u_1}   E[\varphi](\H_u^{t_1})+\sup_{t_0\le t'\le t_1} E[\varphi](\Sigma_{t'}^{u_1})) \\
&\quad \,+E[\varphi](\H_{u_1}^{t_1})\Delta_0^\frac{1}{4}+ E[\varphi](\Sigma_{t_0}^{u_1}).
\end{align*}
\end{proposition}
\begin{proof}
In view of the definition of ${}\rp{X}\!\!\sP^\a$ in (\ref{4.14.1.18}), we can derive  the energy density on $\H_u^t$ (see detailed derivation in \cite[Proposition 6.6]{Exterior})
 \begin{align}
&r^2  (1+h) \N^\a  {}\rp{X}\!\!\sP_\a \label{4.30.2.18}\\
&= r \Big\{\left(L(r\varphi)-r H^{\Lb \Lb} \Lb \varphi\right)^2+r^2(h-H^{\Lb \Lb})|\sn \varphi|^2
-r^{-1}\f12 L (r^2 \varphi^2)\nn\\
&+r\left[-2h H^{L \Lb} \varphi \Lb \varphi-2(H^{\Lb \ga}+h H^{L \ga}) \varphi \bar\p\varphi+r^{-1}h\varphi \Lb (r\varphi)\right]\nn\\
&+r^2\left[(L \varphi- H^{\Lb \Lb}\Lb \varphi) \left(-2h H^{\Lb \Lb} \Lb \varphi+(H+hH) \bar\p \varphi\right)
+(h-H^{\Lb \Lb})H \p \varphi \bar \p \varphi\right] \Big\}\nn.
\end{align}

In the sequel, we will constantly use the fact that $|h|+|H|\le 1$ to shorten the symbolic formula.
By (\ref{4.30.2.18}) we have
\begin{align}
I&=\int_{\H_{u_1}^{t_1}}(1+h) \N^\a {}\rp{X}\!\!\sP_\a  \frac{r^2}{1-h} dt d\omega \nn\\
&=\int_{\H_{u_1}^{t_1}} \Big\{ r (L(r\varphi)-r H^{\Lb \Lb } \Lb \varphi)^2+r^3 (h-H^{\Lb \Lb})|\sn \varphi|^2\nn\\
&\qquad -\f12 (L-h\Lb) (r^2 \varphi^2)\Big\}\frac{r}{r-M_0} d\omega dt\nn+\Er_1,\\
\displaybreak[0]
\Er_1&=\int_{\H_{u_1}^{t_1}}\Big\{r^2 (L (r\varphi )-r H^{\Lb \Lb} \Lb \varphi)\cdot (H\bar \p \varphi+ hH \p\varphi)+r^3 (h-H^{\Lb \Lb}) H \p \varphi \bar \p \varphi \nn\\
&\qquad +r^2\varphi H(\bar \p \varphi+h \p \varphi) \Big\}\frac{r}{r-M_0}d\omega dt.\label{4.30.6.18}
\end{align}

In $I$, the coefficients of leading terms are precise, while $\Er_1$ is a symbolic formula for
the error terms. By applying the divergence theorem  over the region $\D_{u_1}^{t_1}$ it follows that
\begin{equation*}
I+\int_{\Sigma_{t_1}^{u_1}}{}\rp{X}\!\!\sP_\a \p_t^\a r^2 d\omega dr-\int_{\Sigma_{t_0}^{u_1}} {}\rp{X}\!\!\sP_\a {\p_t}^\a dx =-\int_{\D_{u_1}^{t_1}}\p^\a {}\rp{X}\!\!\sP_\a.
\end{equation*}
For convenience, we set
\begin{align*}
\ti I &= I+\int_{\H_{u_1}^{t_1}}\f12 (L-h\Lb) (r^2 \varphi^2)\frac{r}{r-M_0}d\omega d t,  \\
\widetilde{II} &=\int_{\Sigma_{t_1}^{u_1}} \left({}\rp{X}\!\!\sP_\a \p_t^\a r^2+\f12\p_r (r^2 \varphi^2) \right) d\omega dr,\\
\widetilde{III} &=\int_{\Sigma_{t_0}^{u_1}} \left({}\rp{X}\!\!\sP_\a \p_t^\a r^2+\f12\p_r (r^2 \varphi^2) \right) d\omega dr.
\end{align*}
Note that, for $(u_1, t_1)\in \I$, 
\begin{align}
\int_{\H_{u_1}^{t_1}}\frac{d}{dt} (r^2 \varphi^2) d\omega dt+\int_{\Sigma_{t_1}^{u_1}} \p_r (r^2 \varphi^2) d\omega dr
-\int_{\Sigma_{t_0}^{u_1}} \p_r (r^2 \varphi^2) d\omega dr =0.\label{6.21.1.18}
\end{align}
Then, in view of (\ref{6.21.1.18}) and (\ref{4.30.3.18}), we have
\begin{equation*}
\ti I+\widetilde{II}-\widetilde{III}=-\int_{\D_{u_1}^{t_1}}\p^\a {}\rp{X}\!\!\sP_\a.
\end{equation*}
It is straightforward to derive
\begin{equation}\label{9.4.1.26}
r^2{}\rp{X}\!\!\sP_\a \p_t^\a+\f12 \p_r(r^2 \varphi^2) =\f12\left( r(L(r\varphi))^2+ r^3|\sn \varphi|^2 \right)
+r^3 H\left((\p \varphi)^2+r^{-1}\p \varphi\c \varphi \right).
\end{equation}
Indeed, 
\begin{align*}
{}\rp{X}\!\!\sP_\a \p_t^\a&=\widetilde \sQ_{\a\b} X^\b \p_t^\a+\f12 m_{0\a'}\bg^{\a'\ga}\p_\ga(\varphi^2)+\f12 r^{-1}\varphi^2(L, \p_t)\\
  &=\sQ_{\a\b}X^\b \p_t^\a+H_\a^\ga \p_\ga \varphi \p_\b \varphi X^\b \p_t^\a-\f12 \bg^{0\ga}\p_\ga(\varphi^2)-\f12 r^{-1}\varphi^2\\
  \displaybreak[0]
   &=\f12 r(L+\Lb)\varphi (L\varphi-H^{\Lb\Lb}\Lb\varphi)+\f12 r(1-H^{\Lb\Lb})\bg^{\rho\sig}\p_\rho\varphi \p_\sigma \varphi+r H_0^\ga \p_\ga \varphi(L\varphi-H^{\Lb\Lb}\Lb\varphi)\\
   &-\f12 \bg^{0\ga}\p_\ga(\varphi^2)-\f12 r^{-1}\varphi^2\\
   &=\f12\left((L\varphi)^2 r+r\Lb\varphi L\varphi-r H^{\Lb\Lb}(\p \varphi)^2\right)+\f12 r \bg^{\rho\sigma}\p_\rho\varphi\p_\sigma\varphi+\f12 r H(1+H) (\p\varphi)^2\\
   &-\f12 \bg^{0\ga}\p_\ga(\varphi^2)-\f12 r^{-1}\varphi^2\\
   \displaybreak[0]
   &=\f12( r (L\varphi)^2+r|\sn\varphi|^2)+\f12 rH(1+H)(\p\varphi)^2+\p_t \varphi\c \varphi-\f12 r^{-1}\varphi^2+H\p\varphi\c \varphi.
\end{align*}
Multiplying the above identity by $r^2$ and adding the term $\f12 \p_r(r^2\varphi^2)$, we can obtain (\ref{9.4.1.26}), where we only keep the leading term for the error $r^3 H(1+H)(\p \varphi)^2$.

Using (\ref{4.25.3.18}) and (\ref{4.29.6.18}), we bound the error by 
\begin{align*}
\int_{\Sigma_t^{u_1}}r^3 |H|(|\p\varphi|^2+r^{-1}|\p \varphi\c \varphi|) d\omega dr& \les \Delta_0^\f12\left( E[\varphi](\Sigma_t^{u_1})+ \|r^{-1}\varphi\|^2_{L^2(\Sigma_t^{u_1})}\right)\\
&\les \Delta_0^\f12 E[\varphi](\Sigma_t^{u_1}).
\end{align*}
Combining (\ref{5.5.2.18}) with the above identity and in view of  the definitions of $\ti I, \widetilde{II}$, we can
derive that
\begin{align}\label{6.22.1.18}
&\int_{\D_{u_1}^{t_1}} \f12 \left(r^{-2}| L(r\varphi)|^2+|\sn \varphi|^2\right) \nn\\
&\quad \, + \int_{\H_{u_1}^{t_1}} \left\{r\left(L(r \varphi)- r H^{\Lb \Lb}\Lb \varphi\right)^2
+r^3 (h-H^{\Lb \Lb}) |\sn \varphi|^2\right\} \frac{r}{r-M_0} d\omega dt \nn\\
&\quad \, +\int_{\Sigma_{t_1}^{u_1}} \f12\left( r(L(r\varphi))^2+ r^3|\sn \varphi|^2 \right)
\bb d\omega du\nn\\
&\les |\widetilde{III}|+|\Er_1|+\int_{\D_{u_1}^{t_1}} |\sF (X\varphi+\varphi)|\nn\\
&+(\dn \log(1/\ve))^\f12\left\{ \sup_{t_0\le t'\le t_1} E[\varphi](\Sigma_{t'}^{u_1})+\int_{u_1}^{u_M} (\W_1[\varphi](\H_u^{t_1})+E[\varphi](\H_u^{t_1}))du\right\}.
\end{align}
Moreover, by using (\ref{4.25.3.18}), it is straightforward to obtain
\begin{equation*}
\int_{\H_{u_1}^{t_1}} r^3 |H|^2 (\Lb  \varphi)^2 dt d\omega \les E[\varphi](\H_ {u_1}^{t_1})  \dn M_0^{-1},
\end{equation*}
which leads to
\begin{align}\label{5.4.1.18}
& \left|\int_{\H_{u_1}^{t_1}} r \left(L (r\varphi)-r H^{\Lb \Lb} \Lb \varphi\right)^2\frac{r}{r-M_0}d\omega dt
-\int_{\H_{u_1}^{t_1}}r |L (r\varphi)|^2\frac{r}{r-M_0} d\omega dt \right| \nn \\
&\les \left(E[\varphi](\H_{u_1}^{t_1})+\int_{\H_{u_1}^{t_1}} r(L(r\varphi))^2  dt d\omega\right) \dn^\f12 M_0^{-\f12}\nn\\
&\les \Delta_0^\frac{1}{4} \left(E[\varphi](\H_{u_1}^{t_1})+\int_{\H_{u_1}^{t_1}} r(L(r\varphi))^2  dt d\omega\right)
\end{align}
where we used $\Delta_0 M_0^{-1}\les \Delta_0^\f12$.

Hence by using (\ref{6.10.4.18}), we obtain that
\begin{align}\label{6.22.2.18}
&\int_{\D_{u_1}^{t_1}} \f12 \left(r^{-2}| L(r\varphi)|^2+|\sn \varphi|^2\right)
+ \int_{\H_{u_1}^{t_1}} \left\{ r(L(r \varphi))^2+\frac{1}{3}r^2 M_0 |\sn \varphi|^2 \right\} \frac{r}{r-M_0} d\omega d t \nn \displaybreak[0]\\
& \qquad +\int_{\Sigma_{t_1}^{u_1}} \f12\left( r(L(r\varphi))^2+ r^3|\sn \varphi|^2 \right) \bb d\omega du \nn \displaybreak[0]\\
&\les |\widetilde{III}|+|\Er_1|+\int_{\D_{u_1}^{t_1}} \left|\sF (X\varphi+\varphi)\right|+\dn^\frac{1}{4}(E[\varphi](\H_{u_1}^{t_1})+\int_{\H_{u_1}^{t_1}} r(L(r\varphi))^2  dt d\omega) \nn
\displaybreak[0]   \\
& +(\dn \log(1/\ve))^\f12\left\{ \sup_{t_0\le t'\le t_1} E[\varphi](\Sigma_{t'}^{u_1})+\int_{u_1}^{u_M} (\W_1[\varphi](\H_u^{t_1})+E[\varphi](\H_u^{t_1}))du\right\}.
\end{align}
where the term $\Delta_0^\frac{1}{4}\int_{\H_{u_1}^{t_1}} r(L(r\varphi))^2  dt d\omega$ in (\ref{5.4.1.18}) is absorbed by the left-hand side of (\ref{6.22.2.18}), due to the smallness of $\Delta_0$.

Note that  with the help of (\ref{7.23.4.18}), $r\approx 1$ on $\Sigma_{t_0}^{u_1}$ and (\ref{4.29.6.18})
\begin{equation}\label{5.4.3.18}
|\widetilde{III}|
 \les \left\|r^\f12 \p\varphi\right\|^2_{L^2(\Sigma_{t_0}^{u_1})}
 +\left\|r^{-\f12}\varphi\right\|^2_{L^2(\Sigma_{t_0}^{u_1})}\les E[\varphi](\Sigma_{t_0}^{u_1}).
\end{equation}

It remains to estimate $\Er_1$. We first  estimate $\Er_1$ in view of
\begin{align*}
\left|r^\frac{3}{2}( H \bar\p \varphi + h H\p\varphi)\right|
& \les \left(|r h \p \varphi|  +r |\bar \p \varphi|\right)\left|r^\f12 H\right|, \\
r^3\left|(h-H)H \p \varphi \bar \p \varphi\right|
& \les \left|r \bar\p \varphi\right|\left|r^\f12 \p \varphi\right| \left|r(h-H)||r^\f12 H\right|, \\
r^2\left|\varphi H (\bar \p \varphi+h  \p \varphi)\right|
& \les \left(\left|r \bar \p \varphi\right|+\left|r h  \p \varphi\right|\right)|\varphi| r|H|.
\end{align*}
By  H\"{o}lder's inequality, (\ref{4.25.3.18}) and  $h=M_0/r$,  we have
\begin{align*}
\left\|r^\frac{3}{2}(H \bar\p \varphi + h H\p \varphi)\right\|_{L^2_\omega L_t^2(\H_{u_1}^{t_1})}
&\les   \dn^\f12 E[ \varphi]^\f12(\H_{u_1}^{t_1}),\\
 \int_{\H_{u_1}^{t_1}} r^3 \left|(h-H)H \p \varphi \bar \p \varphi\right| d t d\omega
&\les E[\varphi](\H_{u_1}^{t_1}) \dn^\f12\left(M_0^{-\f12}\dn^\f12+M_0^\f12\right),\\
\int_{\H_{u_1}^{t_1}} r^2 |\varphi H |\left(|\bar \p \varphi|+ |h \p \varphi|\right)dt d\omega
&\les E[\varphi]^\f12(\H_{u_1}^{t_1}) \Big(E[\varphi](\H_{u_1}^{t_1})+E[\varphi](\Sigma_{t_1}^{u_1}) \Big)^\f12
\dn^\f12,
\end{align*}
where we employed  (\ref{5.1.1.18}) to derive the last inequality.
Thus, noting that $\frac{r}{r-M_0}\approx 1$ and $\dn M_0^{-1}\les 1$, we conclude that
\begin{align}\label{6.22.3.18}
|\Er_1|&\les  \dn ^\f12 \{\left(
\int_{\H_{u_1}^{t_1}} r(L(r\varphi)-rH^{\Lb\Lb} \Lb \varphi)^2  dt d\omega\right)^\f12  E[\varphi]^\f12(\H_{u_1}^{t_1}) \nn \\
& \left. \quad \, +E[\varphi](\H_{u_1}^{t_1})+E[\varphi](\Sigma_{t_1}^{u_1})\right\} \nn\\
&\les  \dn ^\f12 \left\{\int_{\H_{u_1}^{t_1}} r(L(r\varphi))^2  dt d\omega+E[\varphi](\H_{u_1}^{t_1})+E[\varphi](\Sigma_{t_1}^{u_1})\right\},
\end{align}
where we employed (\ref{5.4.1.18})  to derive the last inequality.  We remark that the term of $L(r\varphi)$ can
be absorbed when $\Er_1$ is substituted back into (\ref{6.22.2.18}).

Finally
\begin{align*}
\int_{\D_{u_1}^{t_1}}|\sF(X\varphi+\varphi)|\les \|r^\frac{3}{2}\sF\|_{L_u^1 L_t^2 L_\omega^2}\sup_{ u\ge u_1}(\int_{\H_{u}^{t_1}}r|X\varphi+\varphi|^2 dt d\omega)^\f12.
\end{align*}
where   to treat the term $X\varphi+\varphi$ on the right-hand side of (\ref{6.22.2.18}), we use (\ref{5.4.1.18}). Taking the supremum in $u$, using also Young's inequality
and using the smallness of
$(\Delta_0\log(1/\ve))^{1/2}$,
we obtain the desired weighted energy estimate in  Proposition \ref{4.29.5.18}.

\end{proof}

Using (\ref{3.24.11.18}), it follows directly that 
\begin{lemma}
 For $0\le n\le 3$ we have
\begin{equation}\label{6.2.1.18}
\left|Z\rp{n}(H(\Phi))\right| \les \sum_{0\le l\le n} \left|Z\rp{l}\Phi\right|.
\end{equation}
\end{lemma}

\begin{lemma}\label{6.3.1.18}\cite[Proposition 6.8]{Exterior}
For $1\le n\le 3$ it holds that
\begin{align}\label{7.6.1.18}
\left|\left[\widetilde \Box_\bg, Z\rp{n}\right]\varphi\right|
&\les \left| Z\rp{\le 1} H\right| \left|\p^2 Z\rp{n-1}\varphi\right| + \underset{0\le b\le n-2}{\sum_{0\le a+b\le n}}  \left|Z\rp{a} H\right| \left| \p^2 Z\rp{b}\varphi\right|,
\end{align}
where the last term on the right-hand side vanishes if $n=1$.
\end{lemma}

\begin{lemma}\label{6.3.5.18}\cite[Lemma 5.10, Proposition 5.12]{Exterior}
Let $\F=\aleph(\Phi) \p \Phi \c \p \Phi $,  $\str{n}\F=Z\rp{n}\F$ and $\str{0}\F=\F$.
For $n=0, \cdots,  3$, we have
\begin{equation}\label{6.3.6.18}
\left|\str{n} \F\right|\les \str{n} \F_\Q+\str{n}\F_\C
\end{equation}
where the quadratic part and the cubic part  are
\begin{equation*}
\begin{split}
\str{n}\F_\Q&= \sum_{0\le a+b\le n}  \left|\p Z\rp{a} \Phi\right|\left|\p Z\rp{b}\Phi\right|,\\
\str{n}\F_\C &=\sum_{0\le a+b+c\le n, 1\le a\le n } \left|Z\rp{a} \Phi\right|
\left|\p Z\rp{b} \Phi\right| \left|\p Z\rp{c} \Phi\right|.
\end{split}
\end{equation*}
We further decompose $\str{n}\F_\Q$  as below
\begin{equation}\label{6.7.3.18}
\begin{split}
\str{n}\F_{\Q,1}&=\sum_{0\le a+b\le n, b=0}  \left|\p Z\rp{a}\Phi\right| \left|\p Z\rp{b}\Phi\right|,\\
\str{n}\F_{\Q,2}&=\sum_{0\le a+b\le n, b\ge 1}  \left|\p Z\rp{a} \Phi\right| \left|\p Z\rp{b}\Phi\right|.
\end{split}
\end{equation}
where we assume $b\le a$ without loss of generality.
\end{lemma}

In view of Lemma \ref{6.3.1.18} and Lemma \ref{6.3.5.18}, we will prove the following result.
\begin{proposition}\label{6.17.4.18}
Let the bootstrap assumptions (\ref{6.10.4.18}), \ref{4.25.1.18} and (\ref{4.25.2.18}) hold. For $0\le n\le 3$, we have for $(u_1, t_1)\in \I$ that
\begin{align}
\left\|r^\f12 \left[\widetilde{\Box}_\bg, Z\rp{n}\right] \Phi\right\|_{L^2(\D_{u_1}^{t_1})}
&\les \dn (\log(1/\ve))^\f12,\label{6.5.8.18}\\
\left\|r^\frac{3}{2} \left[\widetilde{\Box}_\bg, Z\rp{n}\right]\Phi\right\|_{L_u^1 L_t^2 L_\omega^2(\D_{u_1}^{t_1})}
&\les \dn (\log(1/\ve))^\f12,\label{6.9.3.18}\\
 \left\|r^\f12 \str{n}\F_\Q\right\|_{L^2(\D_{u_1}^{t_1})}
&\les \dn (\log(1/\ve))^\f12,\label{6.8.2.18}\\
 \left\|r^\frac{3}{2} \str{n}\F_\Q\right\|_{L_u^1 L_t^2 L_\omega^2(\D_{u_1}^{t_1})}
&\les \dn (\log(1/\ve))^\f12,\label{6.9.5.18}\\
\left\|r^\f12 \str{n}\F_\C\right\|_{L^2(\D_{u_1}^{t_1})}
&\les \dn^\frac{3}{2}, \label{6.7.2.18}\\
 \left\|r^\frac{3}{2} \str{n}\F_\C\right\|_{L_u^1 L_t^2 L_\omega^2(\D_{u_1}^{t_1})}
&\les \dn^\frac{3}{2}.\label{6.9.9.18}
\end{align}
\end{proposition}
\begin{proof}
If $n=0$, the commutator is identically $0$. Thus the corresponding  estimates  are trivially true.  Therefore
for the commutator estimates (\ref{6.5.8.18}) and (\ref{6.9.3.18}), we only need to consider the cases $1\le n\le 3$.
We first prove (\ref{6.5.8.18}). Denote by $I_n$ and $II_n$ the terms on the right of (\ref{7.6.1.18}) respectively.

We apply (\ref{4.25.3.18}) to $ Z\rp{i} H$ with $i\le 1$ and bound $\p^2 Z\rp{n-1}\Phi$ by using (\ref{7.5.4.18}). Thus
\begin{align*}
\left\|r^\f12 I_n\right\|_{L^2(\D_{u_1}^{t_1})}
&\les \|rZ\rp{\le 1} H\|_{L^\infty(\D_{u_1}^{t_1})}
\left\|r^{-\f12} \p^2 Z\rp{n-1}\Phi\right\|_{L^2(\D_{u_1}^{t_1})}\les \dn(\log(1/\ve))^\f12.
\end{align*}
For the term
$
II_n=\sum_{0\le a+b\le n,  0\le b\le  n-2} |Z\rp{a} \Phi|  |\p^2 Z\rp{b}\Phi|,
$
we first derive that
\begin{align*}
\left\|r^\f12 II_n\right\|_{L^2(\D_{u_1}^{t_1})}
&\les \underset{1\le b\le n-2}{\sum_{0\le a+b\le n}}
\left\| r^\f12 Z\rp{a} \Phi\right\|_{L_t^2 L_u^2 L_\omega^4(\D_{u_1}^{t_1})}
\left\|r \p^2 Z\rp{b}\Phi\right\|_{L^\infty L_\omega^4(\D_{u_1}^{t_1})}\\
&+\sum_{0\le a\le n} 
\left\| r^{-\f12} Z\rp{a} \Phi\right\|_{L^2(\D_{u_1}^{t_1})}
\left\|r \p^2 \Phi\right\|_{L^\infty(\D_{u_1}^{t_1})}.
\end{align*}
In view of (\ref{6.17.3.18}) and (\ref{3.24.18.18}), together with using (\ref{6.17.2.18}) and (\ref{6.5.7.18}), we can directly obtain that 
\begin{equation*}
\left\|r^\f12 II_n\right\|_{L^2(\D_{u_1}^{t_1})}\les \dn (\log(1/\ve))^\f12.
\end{equation*}

By combining the estimates of $I_n$ and $II_n$, we have therefore proved (\ref{6.5.8.18}). 

We now consider $\str{n}\F_\Q$.  Recall from (\ref{6.7.3.18}) that
$\str{n}\F_\Q= \str{n}\F_{\Q,1}+\str{n}\F_{\Q,2}$.

Similar to the estimate of $I_n$, by using (\ref{3.24.18.18}), (\ref{7.5.4.18}) and $0\le a\le n$, we can obtain
\begin{align*}
\left\|r^\f12 \str{n}\F_{\Q, 1}\right\|_{L^2(\D_{u_1}^{t_1})}
&\les \left\|r\p  \Phi \right\|_{L^\infty(\D_{u_1}^{t_1})}\sum_{ 0\le a\le n} 
\left\| r^{-\f12}\p Z\rp{a}\Phi \right\|_{L^2(\D_{u_1}^{t_1})}\les  \dn (\log(1/\ve))^\f12.
\end{align*}
Note that  $1 \le b \le  a\le n-1$ in $\str{n}\F_{\Q, 2}$. We employ (\ref{6.5.7.18}) for the term $\p Z\rp{b}\Phi$
and apply (\ref{6.17.3.18}) to $\p Z\rp{a}\Phi$ to derive that
\begin{align*}
\left\|r^\f12\str{n} \F_{\Q,2}\right\|_{L^2(\D_{u_1}^{t_1})}
&\les \sum_{0\le a+b\le n, 1 \le b \le  a\le n-1} \left\|r^\f12 \p Z\rp{b}\Phi\right\|_{L_t^2 L_u^2 L_\omega^4(\D_{u_1}^{t_1})}
\left\|r\p Z\rp{a}\Phi\right\|_{L^\infty  L_\omega^4(\D_{u_1}^{t_1})}\\
&\les  \dn (\log(1/\ve))^\f12.
\end{align*}
By combining the above two estimates, we obtain (\ref{6.8.2.18}). 

Finally we consider the term $\str{n}\F_\C$. Recall the definition of $\str{n}\F_\C$ from Lemma \ref{6.3.5.18},
we first show (\ref{6.7.2.18}). Note that  at least one of $b$ or $c$ is $\le 1$. Assume, without loss of generality, $b\le c$. Since $a\ge 1$ in  $\str{n}\F_\C$, $0\le b+c\le n-1$. Thus $ 0\le b\le c\le n-1$ and $b\le 1$.
In view of (\ref{6.17.3.18}), (\ref{6.14.10.18}) and (\ref{3.24.18.18}), 
we have
\begin{align*}
\left\|r^\f12\str{n }\F_\C\right\|_{L^2(\D_{u_1}^{t_1})}
&\les\underset{ a\ge 1, 0\le b\le c}{\sum_{0\le a+b+c\le n}}
\left\|r\p Z\rp{b}\Phi\right\|_{L^\infty(\D_{u_1}^{t_1})} \\
& \quad \, \times \left\|\p Z\rp{c}\Phi \right\|_{L_t^2 L_u^\infty L_\omega^4(\D_{u_1}^{t_1})}
\left\|r^{\f12} Z\rp{a} \Phi\right\|_{L^\infty_t L_u^2 L_\omega^4(\D_{u_1}^{t_1})}  \les \dn^{\frac{3}{2}} ,
\end{align*}
which gives (\ref{6.7.2.18}). 

(\ref{6.9.3.18}), (\ref{6.9.5.18}) and (\ref{6.9.9.18}) follow by using (\ref{6.5.8.18}), (\ref{6.8.2.18}) and (\ref{6.7.2.18}) respectively by the standard H\"{o}lder's inequality in $u$-variable. 
\end{proof}
\subsection{Boundedness of energies and the energy control of $\fE$}\label{9.16.3.26}
In this subsection, we prove the main results of this section, which are Theorem \ref{6.30.5.18} and Proposition \ref{9.5.7.26}. They are the key results required for completing the proofs of Proposition \ref{7.16.3.26} and Proposition \ref{7.17.1.26}.

\begin{proof}[Proof of Theorem \ref{6.30.5.18}]
We claim that  for $n\le 3$, under the assumptions (\ref{6.10.4.18}),  (\ref{4.25.1.18}) and (\ref{4.25.2.18}), with $C_3>1$ a universal constant,  the following estimates hold for $(u, t)\in \I$ that
\begin{align}
&E[Z\rp{n} \Phi](\H_u^t)+E[Z\rp{n}\Phi](\Sigma_t^u)
\le C_3 (\ve^2+\dn^2(\log(1/\ve))^2),  \label{6.30.2.18}\\
 &\W_1[Z\rp{n} \Phi](\H_{u}^t)
+\W_1[Z\rp{n}\Phi](\Sigma_t^{u})+\W_1[Z\rp{n} \Phi](\D_{u}^t)
\le C_3(\dn^2 \log(1/\ve)+\ve^2).\label{6.30.3.18}
\end{align}
Assuming the above two estimates, with $\Delta_0=C_1 \ve^2$, with $C_1=C_3>1$ a universal constant,  we have
\begin{equation*}
    C_3(\ve^2+\dn^2(\log(1/\ve))^2)\le \frac{3}{2}\Delta_0
\end{equation*}
as long as $\ve>0$ is sufficiently small. This improves the right-hand side of (\ref{4.25.1.18}) and (\ref{4.25.2.18}) to be $\frac{3}{2}\Delta_0$. Thus we can obtain (\ref{6.30.2.18+}) and (\ref{6.30.3.18+}).
 As a consequence, (\ref{4.25.3.18}) holds with $\Delta_0$ replaced by $\ve^2$, 
 \begin{equation*}
 r|H|< C_2 \ve
 \end{equation*}
 where the universal constant $C_2\ge C$ with the constant $C$ in (\ref{7.23.4.18}).
 
 Now let $M_0=\ti C\ve$ with $\ti C=3 C_2$, 
 \begin{equation}\label{10.4.1.26}
 r(h-H^{\Lb\Lb})>M_0-C_2\ve=2 C_2 \ve>\frac{M_0}{3}
 \end{equation}
 This improves (\ref{6.10.4.18}). 

Therefore to complete the proof of Theorem \ref{6.30.5.18}, it suffices to prove (\ref{6.30.2.18}) and (\ref{6.30.3.18}). 
To see it, let $\phi=\varrho$ or $ v$.
We first consider (\ref{6.30.2.18}). It is direct to derive
$\widetilde{\Box}_{\bg}Z\rp{n}\phi=\sF$, where
\begin{equation*}
|\sF|\les |\left[\widetilde{\Box}_\bg, Z\rp{n}\right]\phi|+\str{n} \F_\C+\str{n}\F_\Q.
\end{equation*}
We may apply Proposition \ref{4.29.4.18} to treat $\sF$, and apply (\ref{6.5.8.18}), (\ref{6.8.2.18})
and (\ref{6.7.2.18}). This leads to 
\begin{align*}
E[Z\rp{n}\phi](\H_u^t)+ E[Z\rp{n}\phi](\Sigma^u_t)& \les \|r\sF\|_{L_t^1 L_u^2 L_\omega^2(\D_{u}^t)}^2+  E[Z\rp{n}\phi](\Sigma_{t_0}^{u})\\
&\les \ve^2 +\Delta_0^2 (\log (1/\ve))^2
\end{align*}
which is 
(\ref{6.30.2.18}).

Let $(u_1, t_1)\in \I$ be fixed. Applying Proposition \ref{4.29.5.18} to $Z\rp{n}\phi$, by using (\ref{6.9.3.18}), (\ref{6.9.5.18}), (\ref{6.9.9.18}),  (\ref{6.30.2.18}) and the fact (due to Lemma \ref{7.17.2.26}) that
$$E[Z\rp{\le n}\phi](\Sigma_{t_0}^{u_1})\les \ve^2,$$
we derive that
\begin{align*}
 \W_1[Z\rp{n} \phi](\D_{u_1}^{t_1})+ \W_1[Z\rp{n}\phi](\H_{u_1}^{t_1})+\W_1[Z\rp{n}\phi](\Sigma_{t_1}^{u_1})
&\les \dn^2\log(1/\ve)+\ve^2.
\end{align*}
Thus (\ref{6.30.3.18}) is proved.
\end{proof}
Recall the definition of $\hat p_a$ from (\ref{12.30.2.25}). By the property of linear wave, it is straightforward to have 
\begin{lemma}\label{8.25.1.26}
For the approximate solution $\hat p_a$, for $(u,t)\in \I$, we have for $n\ge 3$
\begin{align*}
    E[Z\rp{n}\hat p_a](\Sigma_t^u)+E[Z\rp{n} \hat p_a](\H_u^t)\les \ve^2,\\
    \W_1[Z\rp{n} \hat p_a](\Sigma_t^u)+\W_1[Z\rp{n}\hat p_a](\H_u^t)+\W_1[Z\rp{n} \hat p_a](\D_u^t)\les \ve^2.
    \end{align*}
    We have the decay estimates
    \begin{align}\label{9.5.2.26}
     \p\rp{\le n-1}\hat p_a=O(\ve)\l t\r^{-1}, \|\p\rp{\le 2}Z\rp{\le n-2}\hat p_a \|_{L_\omega^4}\les\ve \l t\r^{-1}.
    \end{align}
    \end{lemma}
\begin{proposition}\label{9.5.7.26}
With $Z=\p, \Omega$, we have for $(u,t)\in \I$
\begin{equation}\label{9.5.10.26}
 \|\fE\|^2_{L^2(\Sigma_t^u)}+\sum_{n=0}^3 E[Z\rp{n} \fE](\Sigma_t^u)\les (\log(1/\ve))^2\ve^4
\end{equation}
\begin{equation}\label{9.5.9.26}
    |r \p\rp{\le 1} Z\rp{\le 1}(\hat p-\hat p_a)|\les \ve^2\log(1/\ve).
\end{equation}
\end{proposition}

\begin{proof}
We first note
\begin{equation*}
\fE(t,u,\omega)=-\int_u^{u_M}\bb \p_r \fE(t, u', \omega) du'
\end{equation*}
and $\bb\approx 1$. 
The lowest order estimates of (\ref{9.5.10.26}) and (\ref{9.5.9.26}) follow  directly from the corresponding higher order estimates. Therefore we focus on proving the higher order estimates.  

Let $(u,t)\in \I$. We first claim 
\begin{align}\label{9.5.3.26}
\|rZ\rp{n}(H^{\a\b}\p_\a \p_\b \hat p_a)\|_{L_t^1 L_u^2 L_\omega^2(\D_u^t)}&\les (\log(1/\ve)\log \l t\r)^\f12  \ve^2, \quad 0\le n\le 3.
\end{align}
For simplicity, we give the calculation for the highest order, i.e. the case when $n=3$.

To see (\ref{9.5.3.26}), we first write
\begin{equation*}
Z\rp{n}(H^{\a\b}\p_\a \p_\b \hat p_a)=\sum_{b=0}^nZ\rp{b} H Z\rp{n-b}\p^2 \hat p_a.
\end{equation*}
 Due to (\ref{6.2.1.18}), (\ref{6.17.2.18}) and (\ref{6.5.7.18}) we have 
\begin{equation}\label{8.24.1.26}
\|r^\f12 Z\rp{\le 2} H\|_{L_t^2 L_u^2 L_\omega^4(\D_u^t)}\les\ve (\log(1/\ve))^\f12, \quad \|r^\f12 Z\rp{\le 3}H\|_{L_t^2 L_u^2 L_\omega^2(\D_u^t)}\les \ve(\log(1/\ve))^\f12. 
\end{equation}
Using (\ref{8.24.1.26}) and (\ref{9.5.2.26}), we have
\begin{align*}
\|r Z\rp{2}H Z\rp{1}\p^2 \hat p_a\|_{L_t^1 L_u^2 L_\omega^2(\D_u^t)}&\les \|r^\f12 Z\rp{2}H\|_{L_t^2 L_u^2 L_\omega^4}\|r^\f12 Z\rp{1}\p^2 \hat p_a\|_{L_t^2 L_u^\infty L_\omega^4(\D_u^t)}\\
&\les \ve^2(\log(1/\ve)\log \l t\r)^\f12; 
\end{align*}
\begin{align*}
\|r Z\rp{3}H \p^2 \hat p_a\|_{L_t^1 L_u^2 L_\omega^2(\D_u^t)}&\les \|r^\f12 Z\rp{3}H\|_{L_t^2 L_u^2 L_\omega^2(\D_u^t)}\|r^\f12 \p^2\hat p_a\|_{L_t^2 L_u^\infty L_\omega^\infty(\D_u^t)}\\
&\les \ve^2 (\log(1/\ve)\log \l t\r)^\f12.
\end{align*}
Using (\ref{4.25.3.18}), (\ref{8.1.1.18}) and Lemma \ref{8.25.1.26}, we derive
\begin{align*}
 \|r Z\rp{1}H Z\rp{2}\p^2 \hat p_a\|_{L_t^1 L_u^2 L_\omega^2(\D_u^t)}&\les \|Z\rp{1}H\|_{L_t^1 L_x^\infty(\D_u^t)} \|r Z\rp{2}\p^2 \hat p_a\|_{L_t^\infty L_u^2 L_\omega^2(\D_u^t)}\les \ve^2 \log \l t\r; \\
    \|r H Z\rp{n}\p^2 \hat p_a\|_{L_t^1 L_u^2 L_\omega^2(\D_u^t)} &\les \log \l t\r \ve^2.
\end{align*}
Summarizing the above four estimates yields (\ref{9.5.3.26}).
Using Proposition \ref{6.17.4.18}, we have
\begin{align}\label{9.5.4.26}
\|Z\rp{n}(\rho (\p v)^2)\|_{L_t^1 L_x^2(\D_u^t)}+\|Z\rp{n}(\bT \hat p \bT \varrho)\|_{L_t^1 L_x^2(\D_u^t)}\les \ve^2\log(1/\ve). 
\end{align}

Next we claim
\begin{align}\label{8.24.1.26+}
\|[\wt\Box_\bg, Z\rp{n}]\fE\|_{L_t^1 L_x^2(\D^t_u)}\les \ve\log(1/\ve) \sup_{t_0\le t'\le t}E^\f12[Z\rp{\le n}\fE](\Sigma_{t'}^u). 
\end{align}
In view of (\ref{7.17.4.26}), assuming (\ref{8.24.1.26+}), and  applying (\ref{9.5.3.26}) and (\ref{9.5.4.26}) to Proposition \ref{4.29.4.18} gives
\begin{align*}
\sup_{t_0\le t\le t_1}E[Z\rp{\le 3} \fE](\Sigma_t^u)\les \ve^4(1+(\log(1/\ve))^2) +\ve^2 \log(1/\ve)^2 \sup_{t_0\le t\le t_1} E[Z\rp{\le 3}\fE] (\Sigma_t^u),
\end{align*}
where we used (\ref{7.17.3.26}) for the bound of $E[Z\rp{n}\fE](\Sigma_{t_0}^u)\les \ve^4$.
This allows us to conclude
\begin{equation*}
\sum_{Z\in \{\Omega, \p\}}E[Z\rp{\le 3} \fE](\Sigma_t^u)
\les (\log(1/\ve))^2\ve^4
\end{equation*}
which gives (\ref{9.5.10.26}). 
 
Now we use Lemma \ref{6.3.1.18} to prove (\ref{8.24.1.26+}). Let $b\le n-2$.
Applying (\ref{6.27.1.18}) to $\psi=\p Z\rp{b}\fE$ and using (\ref{8.1.1.18}), we derive
\begin{align}\label{9.5.5.26}
\|r\p^2 Z\rp{b}\fE\|_{L_\omega^4(S_{t,u})}^2
&\les E[\p\rp{\le 1}\psi]^\f12(\Sigma_t^u)E[\Omega\rp{\le1}\psi]^\f12(\Sigma_t^u)\nn\\
&\les E[\p\rp{1+\le 1}Z\rp{b}\fE]^\f12(\Sigma_t^u)E[ \p\Omega\rp{\le 1}Z\rp{b}\fE]^\f12(\Sigma_t^u),
\end{align}
where we used the fact that $\p^2 Z\rp{b}\fE$ vanishes at $u=u_M$. 

Using the above estimate and (\ref{8.1.1.18}), we bound
\begin{align}\label{9.5.6.26}
\begin{split}
    \|r \p^2 \fE\|_{L_\omega^\infty(S_{t,u})}&\les \|r \Omega\rp{\le 1} \p^2 \fE\|_{L_\omega^4(S_{t,u})}
    \les \|r \p^2\Omega\rp{\le 1}\fE\|_{L_\omega^4(S_{t,u})}\\ &\les E[\p\rp{1+\le 1}\Omega\rp{\le 1} \fE]^\frac{1}{4}(\Sigma_t^u)E[\p\Omega\rp{\le 2}\fE]^\frac{1}{4}(\Sigma_t^u).
    \end{split}
\end{align}
Let $(u_1, t_1)\in \I$ be fixed. Applying Lemma \ref{6.3.1.18} to $\varphi=\fE$, denoting by $I_n[\fE]$ and $II_n[\fE]$ the two terms on the right-hand side of (\ref{7.6.1.18}), and applying (\ref{4.25.3.18}) to $ Z\rp{i} H$ with $i\le 1$, we derive
\begin{align*}
\left\| I_n[\fE]\right\|_{L_t^1 L_x^2(\D_{u_1}^{t_1})}
&\les \|rZ\rp{\le 1} H\|_{L^\infty(\D_{u_1}^{t_1})}
\left\| \p^2 Z\rp{n-1}\fE\right\|_{L_t^1 L_u^2 L_\omega^2(\D_{u_1}^{t_1})}\\
&\les \ve\int_{t_0}^{t_1}\l t'\r^{-1} E[\p Z\rp{n-1}\fE]^\f12(\Sigma_{t'}^{u_1}) dt'.
\end{align*}
Using (\ref{8.24.1.26}), (\ref{9.5.5.26}) and (\ref{9.5.6.26}), we bound
\begin{align*}
 \|II_n[\fE]\|_{L_t^1 L_x^2(\D_{u_1}^{t_1})}&\les \underset{b= n-2}{\sum_{a+b\le n}}  \|r^\f12 Z\rp{a} H\|_{L_t^2 L_u^2  L_\omega^4(\D_{u_1}^{t_1})} \| r^\f12 \p^2 Z\rp{b}\fE\|_{L_t^2 L_u^\infty L_\omega^4(\D_{u_1}^{t_1})}\\
 &+\|r^{-\f12}Z\rp{\le n}H\|_{L^2(\D_{u_1}^{t_1})}\|r^\f12\p^2\fE\|_{L_t^2 L_x^\infty(\D_{u_1}^{t_1})}\\
 &\les \ve(\log(1/\ve))^\f12(\int_{t_0}^{t_1} \l t\r^{-1}E[Z\rp{\le n}\fE](\Sigma_{t}^{u_1}) dt)^\f12.
 \end{align*}
 We conclude
\begin{align*}
 \|r [\wt\Box_\bg, Z\rp{n} ]\fE\|_{L_t^1 L_u^2 L_\omega^2(\D_{u_1}^{t_1})}\les (\log(1/\ve)\log \l t_1\r)^{\frac{1}{2}}\ve\sup_{t_0\le t\le t_1} E[ Z\rp{\le n}\fE]^\f12(\Sigma_t^{u_1}),
\end{align*}
as desired in (\ref{8.24.1.26+}). Here $Z\rp{n}$ on the right-hand side may not be the same vectorfield as the $Z\rp{n}$ on the left-hand side. 
The proof of (\ref{9.5.10.26}) is complete.

Applying (\ref{8.27.1.26}) with $\ga_1=\ga_2=1$ and $\ga_0'=0$ to $f=\p Z\rp{\le 1}(\hat p-\hat p_a)$, using (\ref{9.5.10.26}), we can obtain (\ref{9.5.9.26}).
The proof of Proposition \ref{9.5.7.26} is completed. 
\end{proof}

\section{Geometric control and blow-up in $D^+$}
In this section, we prove Theorem \ref{main_gen}. In Section \ref{acoustic_geo}, we give the set-up of the acoustical geometry in the exterior wave zone $D^+$. In Section \ref{proof}, we complete the proof of the main theorem, Theorem \ref{main_gen}. 

\subsection{Set-up of acoustical geometry in the exterior region $D^+$}\label{acoustic_geo}

At $t=t_0$, with $\tau\in[-1, 1]$ as in (\ref{9.14.1.26}), on the sphere $r=\tau+t_0$, for each  $\omega\in {\mathbb
S}^2$,  define the null vector field $\hat L$  to be the generator of  the null geodesic $\Upsilon_{\omega, \tau}$ in the acoustical spacetime by
\begin{equation}\label{6.29.2.19}
\bd_{\hat L} {\hat L}=0, \quad \frac{d}{d\vs}\Upsilon_{\omega,\tau }(\vs)=\hat L,\quad  \hat L(\vs)=1, 
\end{equation}
where $\vs=0$ as $\Upsilon_{\omega, \tau}$ initiates at $\Sigma_{t_0}^m$, and $\bd$ is the Levi-Civita connection of the acoustical metric $\bg$. Clearly, $\hat L^\a=\bg^{\a\b}\p_\b \tau$.
Let
\begin{equation}\label{bb1}
\kappa^{-1}:=-\l \hat L,\bT\r=-\bT(\tau),\quad e_4:=\kappa \hat L=\bT+\bN, \quad e_3:=\bT-\bN=2\bT-e_4, 
\end{equation}
 where $\bN=\frac{\nab \tau}{|\nab \tau|}$ with $\nab=\nab_e$ the Levi-Civita connection of the induced metric, which is exactly the Euclidean metric, on $\Sigma_t$. Clearly
 \begin{equation*}
 \bT \tau=-\kappa^{-1}=-\bN \tau.
 \end{equation*}

Denote by $\H_\tau$ the level set, contained in $D^+$, of the acoustical function $\tau$ defined in (\ref{optical}) and satisfying the initial condition (\ref{9.14.1.26}). We refer to $\H_\tau$ as an acoustical null cone. 
We define $S_{t,\tau}=\Sigma^m_t\cap \H_\tau$. In $D^+$,
for each $\tau$ the geodesic generators (\ref{6.29.2.19}) define a smooth one-to-one mapping from $S_{t_0,\tau}$ to $S_{t,\tau}$. Moreover, since $S_{t_0,\tau}=\{|x|= \tau+t_0\}$, we can assign to any point $p$ in $S_{t,\tau}$ pullback coordinates $\omega=(\omega_1,\omega_2)\in \mathbb S^2$,  by following the null geodesic $\Upsilon_{\omega, q}$ with $q= \tau$ (see (\ref{6.29.2.19})), from a point  $p_0\in S_{t_0,\tau}$ 
until it intersects the level set of $t$ at $p$.
$\omega$ and $\tau$ are constant along the integral curves of $c e_4$, \begin{footnote}{For fixed $\omega_0\in {\mathbb S}^2$ and $q_0\in[-1,1)$,  values of  $\omega$ and $q$, when expressed in terms of Cartesian coordinates  along $\Upsilon_{\omega_0,q_0}(t)$, vary with $t$. To control these variations, we derive the error estimates in Lemma \ref{4.17.1.26}.}\end{footnote} along which
\begin{equation}\label{11.27.1.23}
c e_4=\frac{\p}{\p t}.
\end{equation}
We may refer to $p$ by its transported pullback coordinates $p=(t,\tau, \omega_1, \omega_2)$. 
Let $\sga$ be the induced metric on $S_{t,\tau}$. We denote by $\sn_\sga$ its Levi-Civita connection, and the area  $|S_{t, \tau}|_\sga=\int_{S_{t, \tau}} 1 d\mu_\sga$.

Define the second fundamental form
 \begin{equation*}
 k_{ij}=-\f12 \Lie_\bT \delta_{ij}, \qquad \Tr k =\delta^{ij} k_{ij},\qquad \hk_{ij}=k_{ij}-\frac{1}{3} \Tr k \delta_{ij}
 \end{equation*}
 where $\Lie_X$ denotes the Lie derivative by the vector field $X$.

Recall the basic geometric set-up defined by using the null tetrad $\{e_4, e_3, e_A, A=1,2\}$, which appeared in \cite{CK}.
Here $\{e_A, e_B\}$ with $A,B=1,2$ is the orthonormal basis of the tangent bundle on $S_{t,\tau}$.
 The null second fundamental forms $\chi$ and $\chib$,
the torsion $\zeta$, and the Ricci coefficient $\zb$ of the foliation $S_{t,\tau}$ are defined by
\begin{equation}\label{ricc_def}
\begin{split}
\chi_{AB}=\bg(\bd_A e_4, e_B), &\qquad \chib_{AB}=\bg (\bd_A e_3, e_B)\\
\zeta_A=\f12 \bg(\bd_3 e_4, e_A), &\qquad \zb_A=\f12 \bg (\bd_4 e_3, e_A).
\end{split}
\end{equation}
It is straightforward to have the following identity from \cite{CK, KR1, Wang2024} under the null tetrad of time foliation
\begin{eqnarray}\label{5.7.1.26}
\chib_{AB}=-\chi_{AB}-2 k_{AB}.
\end{eqnarray}
 We denote by $\tr\chi$ and $\chih$ the trace and traceless part of $\chi$ taken by the metric $\sga$, and apply the same convention to $\chib$.

We adopt the metric induced by the null geodesic flow  for the spacetime in $D^+$
\begin{equation*}
2c\kappa d \tau dt+\kappa^2 d\tau^2+\sga_{AB}(d \omega^A+\b^A d\tau)(d \omega^B+\b^B d\tau). \begin{footnote}{ The indices $A, B=1,2$ and they follow Einstein summation convention.}\end{footnote}
\end{equation*}
Note that $\kappa \bN=\p_\tau-\b^A \frac{\p}{\p\omega^A}$, the shift $\b(t_0)=0$ at $\Sigma_{t_0}^m$ and 
\begin{equation}\label{1.22.4.22}
[c e_4, \b]=c\kappa(\zb-\zeta).
\end{equation}
 
\subsection{Proof of Theorem \ref{main_gen}}\label{proof}
In this subsection, we prove Theorem \ref{main_gen}. Below we outline the steps of the proof. 
\begin{enumerate}
    \item 
We first recast the result in \cite[Theorem 17.1]{Miao_thesis} in Proposition \ref{decay_ricci_coef} and recall its consequence, Lemma \ref{4.17.1.26}. 
\item With the help of Lemma \ref{4.17.1.26}, we prove (\ref{9.29.1.26}) in Lemma \ref{9.5.8.26}, which, together with Proposition \ref{9.5.7.26}, yields the first two estimates in Proposition \ref{7.16.3.26}.  Consequently, we deduce that $\p_q(r \hat p_a)$,  the quantity constructed from the linear solution of the pressure perturbation, is the leading term of $\p_q(r\hat p)$ at $\Sigma_{t_1}^m$. We then establish in Lemma \ref{apx_prop} and Proposition \ref{9.6.2.26} that $\p_q(r \hat p)(\Upsilon_*(t_1))$ is well approximated by $\ve\p_q F_0(\omega_*, q_*)$  where the outgoing null geodesic $\Upsilon_*(t)$ is defined in (\ref{10.13.1.26}), and the definition of the latter is given in Theorem \ref{main_gen}.  On the other hand, in Lemma \ref{9.6.1.26}, we show $\p_q(r\varrho)$ can be approximated by $(\ga\bar p)^{-1}\p_q(r\hat p)$ in $D^+$.  Combining these results, we conclude 
 in Corollary \ref{9.6.5.26} that 
the leading-order term of $\p_q(r\varrho)(\Upsilon_*(t_1))$ is $(\ga\bar p)^{-1}\ve\p_q F_0(\omega_*, q_*)$. The latter is strictly negative whenever $(f, g)$ is non-trivial, thereby confirming the formation of compression at $\Upsilon_*(t_1)$. 

\item Finally, we recall the Riccati equation of the physical radiation field $\ti z$ from \cite[Section 5]{KWYY}, stated in Proposition \ref{Riccati_prop}. Following the approach developed in \cite[Section 5]{KWYY}, we exploit the compression at $\Upsilon_*(t_1)$ established in Corollary \ref{9.6.5.26} and adapt the argument in \cite{KWYY} to prove finite-time blow-up of the solution. In view of Proposition \ref{decay_ricci_coef}, this implies shock formation in $D^+$ as $t\rightarrow T_\ve^e$. We further establish that $\p \Phi$ blows up as the shock is approached and derive the bound on $T_\ve^e$ given in (\ref{9.7.1.26}).

\end{enumerate}

Noting $\tau=q$ at $t=t_0$, using Lemma \ref{7.17.2.26},  $s, \varpi\equiv 0$ on $\Sigma_{t_0}^m$ where $\Sigma_{t_0}^m$ is an annulus with $-1\le \tau\le 1$ and $t=t_0$. 
Meanwhile $q\in [-5, 1]$ on $\Sigma_{t_0}$. Therefore, the annulus $\Sigma_{t_0}^m$ lies at the outer $1/3$ of $\Sigma_{t_0}$ up to the exterior boundary $r=r_M$.  This thin annulus scenario together with irrotational isentropic data therein matches with the setup for the result of \cite[Theorem 17.1]{Miao_thesis}. Hence, due to Lemma \ref{7.17.2.26}, we can apply the result of \cite[Theorem 17.1]{Miao_thesis} to obtain

\begin{proposition}\label{decay_ricci_coef} There exists a sufficiently small $\ve_0>0$ \begin{footnote}{This $\ve_0>0$ is no greater than the one appearing in Proposition \ref{8.20.1.26}. In the subsequent analysis, we may further shrink $\ve_0>0$ so that the required smallness on $\ve>0$ in  comparison or approximation results can be satisfied. Note that those smallness requirement still only depend on universal upper-bounds. We continue to use the notation $\ve_0$.}\end{footnote} such that, for $\ve$ in (\ref{ini}) satisfying $0<\ve\le \ve_0$, the smooth local solution in $D_0$ admits a unique smooth extension to $D^+$, for $t_0\le t< T_\ve^e$,  satisfying the following properties:
\begin{enumerate}
\item  on $\Sigma_t^m$, $s, \varpi\equiv0$, and the following estimates hold for $\Phi=(\varrho, v)$
\begin{align}
&|c\tr\chi-\frac{2}{\tir}, \chih, \chibh|\les\ve \l t\r^{-2}(\log  t+1),\qquad |c-1|\les \ve\l t\r^{-1}\nn\\
&|\kappa e_3 \Phi, \p_\tau \Phi,  \Phi|\les  \ve \l t\r^{-1}, \quad  \l t\r|\sn_\sga\Phi, e_4\Phi|\les\ve  \l t\r^{-1}, \quad |\slashed{\Delta}_\sga\Phi|\les \ve \l t\r^{-3} \label{3.21.1.26}\\
&|\kappa-1|\les \ve (\log t+1), \quad |\sn_\sga\kappa|\les \ve \l t\r^{-1}(\log  t+1)\nn\\
&|\kappa^2 \bp^2\Phi|\les\ve \l t\r^{-1},\nn
\end{align}
\item
 if $T_\ve^e<\infty$, then $\inf_{\Sigma_t^m} \kappa\rightarrow 0$ as $t\rightarrow T_\ve^e$, 
\item the above estimate for $\tr\chi$, together with $\kappa>0$, also justifies the transported pullback coordinates used in the geometric setup. 
 Prior to shock formation, every point of $S_{t,\tau}$ lies on a unique outgoing null geodesic originating from $S_{t_0,\tau}$, while a shock point is reached as a future endpoint of such a null geodesic.
\end{enumerate}
\end{proposition}
We recall the following result which is a consequence of Proposition \ref{decay_ricci_coef}.
\begin{lemma}\label{4.17.1.26}\cite[Corollary 4.4]{KWYY}
Along an outgoing null geodesic $\Upsilon_{\omega_0, q_0}(t)$ starting from $\Sigma_{t_0}^m$ with $\omega_0\in {\mathbb S}^2$ and $q_0\in [-1,1]$, we have in $D^+$ that
\begin{equation}\label{4.17.2.26}
    q-q_0=O(\ve (\log(1/\ve))^2), \quad \omega-\omega_0=O(\ve).
\end{equation}
\end{lemma}
Using the above result, we have the following result.
\begin{lemma}\label{9.5.8.26}
With $M_0\approx \ve$ fixed and $\ve>0$ being sufficiently small, it holds that
$$\{-1\le \tau\le 1, t_0\le t\le t_1\}\subset\I\cap \{r\le t+1\}.$$    
\end{lemma}
\begin{proof}
Note with $M_0\approx \ve$ and $r\le t+1\le t_1+1\les 1/\ve $
\begin{equation*}
2M_0\ln(\frac{r+M_0}{3.5+M_0})=O(\ve \ln(r+M_0))+O(\ve)=O(\ve \log(1/\ve)).
\end{equation*}
Hence with $\ve>0$ sufficiently small 
$$
-1+O(\ve(\log(1/\ve))^2)>-1.5+O(\ve\log(1/\ve)).
$$
Therefore
\begin{equation*}
\{r-t\ge -1+O(\ve (\log(1/\ve))^2)\}\subset\{r-2M_0\ln(\frac{r+M_0}{1+M_0})\ge t-1.5-2M_0\ln(\frac{3.5+M_0}{1+M_0})\}. 
\end{equation*}
Moreover, since $r\le t+1$ in $D^+$, we have
$u\le u_M(t)\le u_M(t_0)=u_M$.
In view of Lemma \ref{4.17.1.26}, this implies
\begin{equation*}
\{-1\le \tau\le 1, t_0\le t\le t_1\}\subset \{u\ge u_0(M_0), t_0\le t\le t_1\}.
\end{equation*}
The proof of Lemma \ref{9.5.8.26} is complete.     
\end{proof}
Combining Lemma \ref{9.5.8.26}, Theorem
\ref{6.30.5.18} and Proposition \ref{9.5.7.26},
the proofs of Propositions \ref{7.17.1.26}
and \ref{7.16.3.26} are complete. 

Recall the following standard result and that $t_1=\frac{1}{C\ve}$.   
\begin{lemma}\label{apx_prop}
For $\f12 t_1<t\le t_1$ and with $|q|\les 1$,
\begin{equation*}
\hat p_a(t,x)=\ve r^{-1} F_0(\omega, q)+\R_\ve(t,x), 
\end{equation*}
with $F_0(\omega, q)$ defined in (\ref{5.5.2.26}) and  the following error estimates  
\begin{equation*}
|\mathcal R_\varepsilon| + |\p^\a \mathcal R_\varepsilon|
\les \varepsilon r^{-2}, |\a|=1, 2.
\end{equation*}
\end{lemma}
Using the above result, we have
\begin{proposition}\label{9.6.2.26}
In $D^+$, at $t=t_1$,
\begin{equation}\label{9.6.4.26}
\p_q(r \hat p)(\omega, q)=\ve \p_q F_0(\omega, q)+O(\ep^2\log (1/\ve))
\end{equation}
where $\ve F_0$ is the radiation field for $\hat p_a$ constructed by using the data (\ref{7.16.2.26}). The outgoing null geodesic $\Upsilon(t)$ starting from the $(\omega_*, q_*)$ which minimizes $\p_q F_0(\omega, q)$  at $t=t_0$ is denoted by $\Upsilon_*(t)$. At $t=t_1$ along $\Upsilon_*$, the compression occurs.  We have 
\begin{equation}\label{9.6.3.26}
    \p_q(r \hat p)(\Upsilon_*(t_1))=\ve \p_q F_0(\omega_*, q_*)+O(\ep^2(\log (1/\ve))^2).
\end{equation} 
If for all $q,\omega$, $\p_q F_0(\omega, q)\ge 0 $, it means $F_0(\omega, \cdot)$ is non-decreasing. Since it vanishes at $q=\pm 1$, it must vanish identically, i.e. $f,g\equiv 0$. Hence $\p_q F_0(\omega_*, q_*)<0$ unless $f, g\equiv 0$.
\end{proposition}
\begin{proof}
Using Lemma \ref{9.5.8.26}, (\ref{9.6.4.26}) follows directly by using Lemma \ref{apx_prop} and (\ref{9.5.9.26}) (alternatively, the first estimate in Proposition \ref{7.16.3.26}). (\ref{9.6.3.26}) is a consequence of (\ref{9.6.4.26}) and Lemma \ref{4.17.1.26}.
\end{proof}

Next we prove the following estimate.
\begin{lemma}\label{9.6.1.26}
In $D^+$, at $t=t_1$ 
\begin{align*}
\p_q(r \varrho)=\frac{1}{ \ga\bar p}(1-\ga\varrho+O(\varrho^2))\p_q(\hat p r)+O(\varrho^2). 
\end{align*}
\end{lemma}
\begin{proof}
Recall from (1) in Proposition \ref{decay_ricci_coef} that $s, \varpi\equiv 0$ in $D^+$. It is direct to check by using definitions and $\p_q=-\f12 \Lb$ that 
\begin{equation*}
    \p_q (r\varrho)=e^{-\ga\varrho}(\ga\bar p)^{-1}
    \p_q(r\hat p)-\f12\ga^{-1}(1-e^{-\ga \varrho})+\f12\varrho.
\end{equation*}
The identity follows by substituting the Taylor expansion $e^{-\ga\varrho}=1-\ga\varrho+O(\varrho^2)$ to the above formula. 
\end{proof}
Using Proposition \ref{9.6.2.26}, Lemma \ref{9.6.1.26}  and Proposition \ref{decay_ricci_coef} (1), we have
\begin{corollary}\label{9.6.5.26}
Along $\Upsilon_*$ at $t=t_1$, we have
    \begin{equation*}
        \p_q(r\varrho)(\Upsilon_*(t_1))=\frac{1}{\ga\bar p}\ve \p_q F_0(\omega_*, q_*)+O(\ve^2(\log(1/\ve))^2).
    \end{equation*}
\end{corollary}

Now we summarize the blow-up result from \cite[Section 5]{KWYY}. 
\begin{proposition}\label{Riccati_prop} In $D^+$, let
\begin{equation}
\label{eq:phys.radfield}
  \ti z=c \tir(e_3\varrho-\f12\tr\chi\varrho),\qquad
  \tir=t+\tau.
\end{equation}
 Along the outgoing null geodesic $\Upsilon_{\omega_0, q_0}$ starting from $\Sigma_{t_0}^m$, we have
\begin{equation}\label{Riccati_ap}
\frac{d}{dt}\ti z(t)=\f12\wp\tir^{-1}\ti z^2+\Er_1(t) \ti z(t)+\Er_0(t), \mbox{ in }D^+
\end{equation}
 with 
\begin{equation*}
 \Er_1(t)=O\left(\ve \l t\r^{-2}(\log t+1)\right),\, \Er_0(t)=O(\l t\r^{-2}\ve),
\end{equation*}
and the constants in the error control are universal. 
And  at $\Sigma^m_{t_1}$
\begin{equation}\label{9.6.6.26}
    \ti z=-2\p_q(r\varrho)+O(\ve^3 (\log (1/\ve))^2).
\end{equation}
Moreover,  we have in $D^+$
\begin{equation}\label{5.6.1.26}
e_4(\kappa c^{-1} \ti z)=O(\ve \log \l t\r\l t\r^{-2}).
\end{equation}
\end{proposition}
Let 
$$
\Y=\int_{t_1}^T |\Er_0(t)| dt \exp\int_{t_1}^T |\Er_1(t)| dt=o(\ve)
$$
with $\Er_0$ and $\Er_1$  the error terms in Proposition \ref{Riccati_prop}, and the integral is along $\Upsilon_*(t)$. 

Using Corollary \ref{9.6.5.26} and (\ref{9.6.6.26}), we can repeat the proof of \cite[Section 5, Proof of Theorem 1.2]{KWYY} to have that 
if $\ti z(t)$ is a solution of (\ref{Riccati_ap}) on $[t_1, T]$, 
  then \begin{footnote}{$2-$ denotes a fixed constant sufficiently close to $2$ from below.}\end{footnote}
 \begin{align}\label{5.12.1.26}
 \f12 \wp\left(\log(T+\tau)-\log (\tau+t_1)\right)&<(\ti z(t_1)-\Y)^{-1} \exp(\int_{t_1}^T |\Er_1(t)|dt)\nn\\
 &\le\big(-2(\ga \bar p)^{-1}\ve \p_q F_0(\omega_*, q_*)+o(\ve)\big)^{-1} \exp(O(\ve^{2-})). 
 \end{align}
This gives the upper bound of lifespan of the smooth exterior solution.
Thus
\begin{equation*}
 \limsup_{\ve\rightarrow 0}  \ve \log T^e_\ve\le -(\wp\bar p^{-1}\ga^{-1} \p_q F_0(\omega_*, q_*))^{-1}
\end{equation*}
as stated in (\ref{9.7.1.26}) in Theorem \ref{main_gen}.

 Using Proposition \ref{decay_ricci_coef} (2), due to $0<T_\ve^e<\infty$, we conclude
\begin{equation*}
\inf_{\Sigma_t^m}\kappa \rightarrow 0, \mbox{ as } t\rightarrow T_{\ve-}^e.
\end{equation*}
Following the same proof as in \cite[Section 5]{KWYY}, using 
(\ref{5.6.1.26}),  along an outgoing null geodesic
$\Upsilon$ initiated at $\Sigma_{t_0}^m$, approaching the first shock in $D^+$, we have
\begin{equation*}
    \limsup_{t\to {T_\ve^e}_-}
    |\bB v(\Upsilon(t))|=\infty,\quad\limsup_{t\to {T_\ve^e}_-}
    |\bB \varrho(\Upsilon(t))|=\infty.
\end{equation*}
 Using (\ref{4.23.1.19}), $c\approx 1$ in (\ref{3.21.1.26}), and the fact that $s$ vanishes identically in $D^+$, this immediately implies $\nab\varrho$  blows up along $\Upsilon(t)$ as $t\rightarrow {T_\ve^e}_-$. 
  Therefore the proof of Theorem \ref{main_gen} is complete.

\section{Appendix}\label{Apd}
\subsection{Simple facts of vector fields}
In this subsection, we give basic facts about the vector fields.

 Let $\sn$ be the Levi-Civita connection of the standard round metric, induced by Euclidean metric, on the sphere $S_{t,u}$. Its component under the Cartesian frame $\p_i, i=1,2,3$  takes the form
 of  $ \sn_i=\p_i-\omega^i \p_r, \, \omega^i=x^i/r.$
 For smooth functions $f$, we have
\begin{enumerate}[leftmargin = 0.8cm]
\item[(1)]
By direct calculation, there hold
\begin{align}
&[\p_\rho, \Omega_{\mu\nu}]=\bm_{\rho \nu}\p^\mu-\bm_{\rho\mu}\p^\nu, \quad  0\le \mu<\nu\le 3,\label{8.1.1.18}\\
&[\Omega_{ij}, \sn_l ]f=\delta_{li} \sn_j f-\delta_{lj} \sn_i f,\label{3.24.3.18}\\
&[L,\Omega_{ij}]=0=[\Lb, \Omega_{ij}]=[\p_r, \Omega_{ij}],\quad [L, \Lb]=0,\label{3.24.1.18}\\
&[L, \sn] f=-r^{-1} \sn f, \quad [\Lb, \sn ]f =r^{-1} \sn f, \quad [\p_r, \sn] f= -r^{-1} \sn f.\label{3.24.5.18}
\end{align}
where $\Omega_{\mu\nu}= (\bm^{\rho\mu}x_\nu-\bm^{\rho\nu} x_\mu)\p_\rho, 0\le\mu<\nu\le 3.$
\item[(2)]
For $X=L, \Lb, L', \Lb'$,  due to $X\omega^i=0$, there hold
\begin{equation}\label{3.24.14.18}
|X(r Lf)|+|X(r\Lb f)|
\les |X(r \p f)|; \qquad |X L f|+|X\Lb f|\les |X \p f|.
\end{equation}
\item[(3)]
\begin{align}
  &|\sn \Lb f|+|\sn L f|+ |\sn \p_r f| \les |\sn \p f|+r^{-1} |\sn f|,\label{3.24.2.18}\\
 &|\p f|^2 +|\Omega \p_\mu f|^2\approx  |\p f|^2+|\p_\mu \Omega f|^2,\, \, \mu=0,\cdots, 3,\label{6.2.9.18}
\end{align}
where  $\Omega$  means one of $\{\Omega_{ij}, 1\le i<j\le 3\}$.
\end{enumerate}
\subsection{Proof of (\ref{7.15.3.26}) and (\ref{7.15.2.26})}\label{9.13.7.26}
Note an alternative way of writing the compressible Euler equations  (\ref{4.23.1.19}) is 
\begin{equation}\label{9.13.3.26}
\left\{
\begin{array}{lll}
\bB p+\rho c^2\div v=0\\
\bB v^i+\frac{1}{\rho}\p_i p=0\\
\bB s=0 
\end{array}
\right.
\end{equation}
Using (\ref{9.13.3.26}) and
\begin{equation*}
    \bB(\p_a v^a)=\p_a \bB v^a-\p_a v^b \p_b v^a
    \end{equation*}
     we have
    \begin{align*}
  \bB(-\frac{1}{\rho c^2}\bB p)  &=\p_a(-\frac{1}{\rho}\p_a p)-\p_a v^b \p_b v^a.
\end{align*}
Then
\begin{align}
-\frac{1}{c^2}\bB^2 p&=\rho\bB(\frac{1}{\rho c^2})\bB p-\rho \nab(\frac{1}{\rho}\nab p)-\rho \p_a v^b \p_b v^a\nn\\
&=-\Delta p+\rho \bB(\frac{1}{\rho c^2}) \bB p+\nab\log \rho\nab p-\rho \p_a v^b \p_b v^a.\label{9.13.4.26}
\end{align}
Now we directly derive
\begin{align*}
\bd^\mu \bd_\mu f&=-\bd_\bT^2 f+\bd^i \bd_i f\nn\\
&=-\bd_\bT (\bd_\bT f)+\bd_{\bd_\bT \bT}f+\Delta f+\Tr k \bd_\bT f,
\end{align*}
where
\begin{equation*}
\bd_\bT \bT^i=\nab^i\log c, \quad \Tr k=-c^{-1}\div v=\frac{1}{c^3 \rho}\bB p.
\end{equation*}
This gives 
\begin{equation}\label{9.13.5.26}
\Box_\bg f=-\bd_\bT(\bd_\bT f)+\Delta f+\nab \log c \nab f+\frac{1}{c^3\rho}\bB p \bd_\bT f.
\end{equation}
Applying (\ref{9.13.5.26}) to $f=p$, we deduce
\begin{align*}
\Box_\bg p&=-c^{-1}\bB(c^{-1}\bB p)+\nab \log c\nab p+\Delta p+\frac{1}{\rho c^3}\bT p \bB p\\
&=c^{-2}\bB\log c \bB p+\frac{1}{\rho c^3}\bT p \bB p-c^{-2}\bB^2p+\Delta p+\nab\log c \nab p\\
&=c^{-2}\bB\log c \bB p+\frac{1}{\rho c^3}\bT p \bB p+\rho \bB(\frac{1}{\rho c^2}) \bB p+(\nab \log \rho+\nab\log c) \nab p-\rho \p_a v^b \p_b v^a.
\end{align*}
Since $\bB \rho=c^{-2}\bB p$, we derive
\begin{equation*}
\Box_\bg p=-c^{-2}\bB\log c \bB p+(\nab \log \rho+\nab\log c)\nab p-\rho \p_a v^b \p_b v^a
\end{equation*}
which implies (\ref{7.15.2.26}).

Next we prove (\ref{7.15.3.26}). 
Note by using (\ref{4.23.1.19})
\begin{align}\label{9.13.6.26}
\begin{split}
\bB \p_i \varrho&=-\p_i \div v-\p_i v^k \p_k \varrho, \\
\bB \p_i s&=-\p_i v^k \p_k s.
\end{split}
\end{align}
Using (\ref{4.23.1.19}), we derive
\begin{align*}
    \bB^2(v^i)&=-\bB(c^2\p_i\varrho+\frac{c^2}{\ga}\p_i s)\\
    &=-\bB(c^2) (\p_i \varrho+\frac{1}{\ga}\p_i s)-c^2 (\bB \p_i \varrho+\frac{1}{\ga} \bB \p_i s)\\
    &=c^2 \p_i \div v-\p_i v^k \bB v_k-\bB(c^2)(\p_i \varrho+\frac{1}{\ga}\p_i s).
\end{align*}
Using $\nab \div v=\Delta v+\curl \varpi$, we deduce
\begin{align*}
\bB^2 v&=c^2(\Delta v+\curl \varpi)-\p_i v^k \bB v_k-\bB(c^2)(\p_i \varrho+\frac{1}{\ga}\p_i s).
    \end{align*}
Next applying (\ref{9.13.5.26}) to $f=v$, by using (\ref{4.23.1.19}) and (\ref{9.13.3.26}) again, we have
\begin{align*}
    \Box_\bg v&=-\bd_\bT(\bd_\bT v)+\Delta v+\nab\log c \nab v+\frac{1}{c^3\rho}\bB p \bd_\bT v\\
    &=-c^{-2}\bB^2 v+c^{-2}\bB\log c \bB v+\frac{1}{c^4 \rho}\bB p \bB v+\nab \log c \nab v+\Delta v\\
    &=-c^{-2}(c^2(\Delta v+\curl \varpi)-\p_i v^k \bB v_k-\bB(c^2)(\p_i \varrho+\frac{1}{\ga}\p_i s))+c^{-2}\bB\log c \bB v\\
    &+\frac{1}{c^4\rho}\bB p\bB v+\nab\log c \nab v+\Delta v\\
    &=-\curl \varpi+c^{-2}\p_i v^k \bB v_k+2\bB \log c(\p_i \varrho+\frac{1}{\ga}\p_i s)+c^{-2}\bB\log c \bB v+\frac{1}{c^4\rho}\bB p\bB v+\nab \log c \nab v\\
    &=-\curl \varpi+c^{-2}\p_i v^k \bB v_k-c^{-2}\bB\log c\bB v-c^{-2}\div v \bB v+\nab\log c \nab v
\end{align*}
as desired in (\ref{7.15.3.26}).

\begin{proposition}\label{12.28.1.26}
We have
    \begin{equation}\label{9.14.2.26}
    \begin{split}
        \hat p(0,x)=\bar p\ve (\ga \varrho^\circ+s^\circ)+O(\ve^2)\\
        \p_t \hat p(0,x)=-\bar p \ga \ve \div v^\circ+O(\ve^2);
        \end{split}
    \end{equation}
    and both $\hat p(0,x)$ and $\p_t\hat p(0,x)$ vanish identically iff 
    \begin{equation}\label{12.17.1.26}
        \ga \varrho^\circ+s^\circ\equiv0, \div v^\circ\equiv0.
    \end{equation}
\end{proposition}
\begin{proof}
Using (\ref{7.16.1.26})
\begin{equation}\label{9.14.3.26}
\hat p(0,x)=\bar p (e^{\ve(\ga\varrho^\circ+s^\circ)}-1)=\bar p \ve(\ga \varrho^\circ+s^\circ)+O(\ve^2). 
\end{equation}
Next we prove the other identity in (\ref{9.14.2.26}). By (\ref{7.16.1.26}) again 
\begin{align*}
    \p_t p&=\bar p e^{\ga \varrho+s}(\ga \p_t \varrho +\p_t s).
\end{align*}
It follows by using (\ref{4.23.1.19}) that
\begin{align*}
    \p_t \varrho(0,x)&=-\ve \div v^\circ-\ve^2 v^\circ\c \nab \varrho^\circ, \quad \p_t s(0,x)=-\ve^2 v^\circ \c \nab s^\circ.
\end{align*}
Combining the above two calculations, we have
\begin{equation*}
\p_t p(0,x)=\bar p e^{\ve(\ga \varrho^\circ+s^\circ)}[\ga(-\ve \div v^\circ-\ve^2 v^\circ\c\nab \varrho^\circ)-\ve^2 v^\circ \c\nab s^\circ]
\end{equation*}
which gives the second identity in (\ref{9.14.2.26}). The equivalence in (\ref{12.17.1.26}) also follows from the above two calculations. 
\end{proof}
\section*{Acknowledgment}
The author would like to thank Pin Yu for sharing his insights on the structure of the compressible Euler equations which were truly enlightening for this project.

\end{document}